\documentclass[10pt]{article}

\usepackage[margin=1in]{geometry}

\usepackage[numbers,sort&compress]{natbib}

\usepackage{authblk}
\usepackage{tabularx}
\usepackage{array}

\usepackage{amsmath, amssymb, amsfonts, mathtools, amsthm}
\mathtoolsset{showonlyrefs=true}
\usepackage{aliascnt}
\usepackage{hyperref}
\usepackage{cleveref}
\usepackage{subcaption}

\usepackage{algorithm}

\usepackage{algpseudocode}
\usepackage{placeins}

\usepackage{graphicx}
\usepackage{booktabs}
\usepackage{xcolor}

\usepackage{multirow}
\usepackage{pifont}

\newtheorem{theorem}{Theorem}[section]

\newaliascnt{lemma}{theorem}
\newtheorem{lemma}[lemma]{Lemma}
\aliascntresetthe{lemma}

\newaliascnt{definition}{theorem}

\aliascntresetthe{definition}

\newaliascnt{assumption}{theorem}
\newtheorem{assumption}[assumption]{Assumption}
\aliascntresetthe{assumption}

\newaliascnt{proposition}{theorem}
\newtheorem{proposition}[proposition]{Proposition}
\aliascntresetthe{proposition}

\newaliascnt{example}{theorem}

\aliascntresetthe{example}

\newaliascnt{corollary}{theorem}
\newtheorem{corollary}[corollary]{Corollary}
\aliascntresetthe{corollary}

\newaliascnt{remark}{theorem}

\aliascntresetthe{remark}

\crefname{corollary}{corollary}{corollaries}
\Crefname{corollary}{Corollary}{Corollaries}

\crefname{theorem}{theorem}{theorems}
\Crefname{theorem}{Theorem}{Theorems}
\crefname{lemma}{lemma}{lemmas}
\Crefname{lemma}{Lemma}{Lemmas}
\crefname{definition}{definition}{definitions}
\Crefname{definition}{Definition}{Definitions}
\crefname{assumption}{assumption}{assumptions}
\Crefname{assumption}{Assumption}{Assumptions}
\crefname{proposition}{proposition}{propositions}
\Crefname{proposition}{Proposition}{Propositions}
\crefname{example}{example}{examples}
\Crefname{example}{Example}{Examples}
\crefname{remark}{remark}{remarks}
\Crefname{remark}{Remark}{Remarks}



\newcommand{\tr}{\operatorname{tr}}
\newcommand{\diag}{\operatorname{diag}}

\newcommand{\E}{\mathbb{E}}
\newcommand{\F}{\mathcal{F}}
\newcommand{\R}{\mathbb{R}}
\newcommand{\ip}[2]{\left\langle #1,#2\right\rangle}
\newcommand{\norm}[1]{\left\|#1\right\|}

\newcommand{\Lmat}{\mathbb{L}} 

\newcommand{\argmin}{\operatorname*{argmin}}

\begin{document}

\title{Randomized Subspace Gradient Descent without Smoothness Information:
Adapting to Matrix Smoothness}

\author[1,2]{Gaku Omiya}
\author[2]{Pierre-Louis Poirion}
\author[1,2]{Akiko Takeda}

\affil[1]{Department of Mathematical Informatics, The University of Tokyo, Tokyo, Japan}
\affil[2]{Center for Advanced Intelligence Project, RIKEN, Tokyo, Japan}

\date{}
\maketitle

\begin{abstract}
Randomized subspace gradient descent (RS--GD) uses
low-dimensional projected gradients, offering potential
savings in directional-derivative queries and communication
volume.
Under matrix smoothness, RS--GD can yield sharper
oracle-complexity bounds than full-dimensional gradient
descent.
However, the stepsizes used to establish these guarantees
require smoothness information, which may be difficult
or costly to obtain.

We show that line search and Polyak-type stepsizes enable
RS--GD to exploit the structure of the smoothness matrix
without prior knowledge of it.
In both approaches, the stepsize depends on the random
sketch, so existing analyses of smoothness-informed RS--GD
do not directly apply.
We overcome this difficulty by deriving pathwise decrease
bounds for line search and exploiting orthogonal invariance
to control the random ratios arising in Polyak updates.
Under both convexity and strong convexity, we recover the
matrix-dependent oracle-complexity orders of
smoothness-informed RS--GD for exact line search,
two-way Armijo line search, and exact Polyak stepsizes.
We extend the Polyak guarantees to the case where only
a lower bound on the optimal value is available, with
the same logarithmic overhead as in the full-dimensional
adaptive Polyak method.
Our oracle-complexity bounds can be sharper than those
of the corresponding full-dimensional methods.
\end{abstract}


\section{Introduction}
\label{sec:introduction}

We consider the optimization problem
\begin{equation}
    \min_{x\in\R^d} f(x),
    \label{eq:main-problem}
\end{equation}
where \(f:\R^d\to\R\) is differentiable, and focus on both the convex and
strongly convex settings.
Whenever a minimizer exists, we denote by \(x^\star\) an optimal solution and set
\(f^\star:=f(x^\star)\).

When \(d\) is large, accessing full-dimensional gradient information
can be costly, motivating methods that use lower-dimensional
information at each iteration.
Randomized coordinate and block-coordinate descent methods reduce
per-iteration costs by updating selected coordinates
\citep{nesterov2012,richtarik2014,luxiao2015,wright2015}.
Randomized subspace methods extend this idea to randomly selected
low-dimensional subspaces. In particular, randomized subspace gradient
descent (RS--GD) \citep{kozak2021} performs the update
\[
    x_{k+1}
    =
    x_k-\alpha_kP_kP_k^\top\nabla f(x_k),
\]
where \(P_k\in\R^{d\times r}\), \(1\le r\le d\), is a random sketch
matrix, and \(r\) is the subspace dimension.
This framework includes randomized coordinate and block-coordinate
updates as special cases, and recovers ordinary gradient descent when
\(P_kP_k^\top=I_d\).
Moreover, for \(r=1\), Gaussian RS--GD yields a random-direction gradient
estimator based on directional derivatives, closely related to those
studied in \citep{nesterovspokoiny2017,baydin2022gradients}.
Randomized subspace methods have also been studied in constrained
and stochastic settings
\citep{nozawa2023rsg_constrained,flynn2024,omiya2026rsnsgd}.

RS--GD requires only the \(r\)-dimensional projected gradient
\(P_k^\top\nabla f(x_k)\), without forming the full gradient.
Under a directional-derivative oracle model, where each query
returns \(u^\top\nabla f(x)\) for a given direction \(u\in\R^d\),
obtaining the projected gradient requires \(r\) queries,
corresponding to the columns of \(P_k\), whereas obtaining
the full gradient requires \(d\) queries.
The resulting per-iteration query cost is \(r/d\) of
the full-gradient cost.
This reduction is useful, for example, when the \(r\) directional
derivatives required by RS--GD are evaluated using forward-mode
automatic differentiation (AD).
Although reverse-mode AD is computationally attractive for scalar-valued
objectives, its memory footprint can become a limiting factor in
large-scale differentiable optimization when evaluating the objective
involves large intermediate states or iterative nonlinear computations
\citep{song2024ancient,scalia2026structural}.
Techniques such as checkpointing, selective recording, and problem-specific adjoint
or implicit-differentiation rules can mitigate this overhead,
but typically introduce additional computation or rely on
problem- and implementation-specific structure
\citep{song2024ancient,sanu2026leveraging,scalia2026structural}.
Forward-mode AD computes directional derivatives without storing
the intermediate quantities typically required by reverse-mode AD
\citep{kozak2021,fournier2023forward,
panchal2024thinking,yu2024secondorder}.
Importantly, the reduction from \(d\) to \(r\) directional-derivative queries
is also useful in distributed optimization,
where transmitting the projected gradient can reduce the number
of communicated scalars from \(d\) to \(r\) \citep{flynn2024}.
For \(f=\frac1n\sum_{i=1}^n f_i\), workers using a shared sketch
\(P_k\) can transmit \(P_k^\top\nabla f_i(x_k)\in\R^r\).
Averaging these vectors yields \(P_k^\top\nabla f(x_k)\),
which can then be used to perform the RS--GD update.

However, evaluating the total oracle complexity also requires
accounting for the number of iterations needed for convergence.
Under standard \(L\)-smoothness, the iteration-complexity bound
increases by a factor of \(d/r\) \citep{kozak2021},
offsetting the \(d/r\)-fold reduction in per-iteration cost.
In contrast, exploiting matrix smoothness can avoid this cancellation.
Suppose that a nonzero positive semidefinite matrix \(\Lmat\)
satisfies
\[
    f(y)\le f(x)+\ip{\nabla f(x)}{y-x}
    +\frac12(y-x)^\top\Lmat(y-x),
    \qquad \forall x,y\in\R^d.
\]
This condition includes ordinary \(L\)-smoothness and captures
anisotropic curvature.
Matrix smoothness has been widely used in optimization
\citep{hanzely2019,safaryan2021smoothness,
wang2022smoothnessaware,li2023detCGD,maranjyan2025gradskip}.
It has also been exploited in randomized-subspace gradient methods
to obtain sharper convergence bounds
\citep{flynn2024,omiya2026rsnag}.
In particular, for sketches satisfying suitable moment conditions,
the RS--GD bound of \citet{omiya2026rsnag} has the
oracle-complexity factor \(r\nu_r^{\Lmat}\), where
\[
    \E[PP^\top\Lmat PP^\top]
    \preceq \nu_r^{\Lmat}\norm{\Lmat}I_d.
\]
This factor can be smaller than the corresponding factor \(d\)
for full-gradient methods, leading to sharper oracle-complexity bounds.
However, the stepsizes used to obtain these bounds require
matrix-smoothness information, which may be difficult or costly
to obtain in practice.

This leads to the central question of this paper:
\emph{Can randomized subspace gradient descent automatically exploit
the structure of an unknown smoothness matrix?}

We answer this question affirmatively through two distinct
approaches: line search and Polyak-type stepsizes.
Both select stepsizes using information about the objective function
rather than prescribed curvature parameters.

The first is line search, which determines the stepsize from the
behavior of the objective function along the search direction.
Exact line search provides an ideal benchmark, while two-way Armijo
line search offers a practical alternative based on sufficient decrease.
These approaches have been extensively studied for full-gradient
methods \citep{luenberger2008,deklerk2017exact,
nemirovski1999optimization,fridovichkeil2019}
and random-direction methods
\citep{stich2013randompursuit,fridovichkeil2022aels}.
The second is the Polyak stepsize, which instead uses the optimality
gap \(f(x_k)-f^\star\) to determine the step length without line search
\citep{polyak1969}. Adaptive variants further relax the requirement
of knowing \(f^\star\) by using only
a lower bound on \(f^\star\) \citep{hazan2019polyak}.
These two approaches thus differ in the information and
procedures used to select stepsizes, while neither requires
smoothness information.
However, in both approaches, the stepsize depends on the random
sketch, so the convergence analysis of conventional fixed-stepsize
RS--GD cannot be applied directly.
Moreover, the two approaches lead to different analytical challenges.
For line search, the stepsize is determined implicitly by the
behavior of the objective function along the sketched direction,
making its dependence on the sketch difficult to analyze directly.
For Polyak-type stepsizes, the dependence is explicit,
but the random denominator complicates the analysis.
Thus, for each approach, we need to establish convergence
guarantees while appropriately handling the sketch dependence
of its stepsize.

\paragraph{Our contributions.}
We show that both approaches retain the matrix dependence of
smoothness-informed RS--GD in their oracle-complexity bounds
and \emph{automatically} benefit from favorable
smoothness-matrix structure, without requiring
smoothness information.

\begin{enumerate}

\item
\textbf{Line-search RS--GD.}
For exact and two-way Armijo line search, we establish convex and
strongly convex convergence guarantees under general sketch moment
conditions, attaining the matrix-dependent directional-derivative
complexity orders of smoothness-informed RS--GD without using
smoothness information; see
\Cref{cor:ls-convex-oracle,cor:ls-sc-oracle}.
We also bound the additional function-value evaluations required
by Armijo search; see
\Cref{prop:armijo-function-eval-convex-nonuniform,prop:armijo-function-eval}.

\item
\textbf{RS--Polyak methods.}
For Haar and Gaussian sketches with \(3\le r\le d\), we establish
moment identities and bounds for random ratios in RS--Polyak updates.
We prove convex and strongly convex convergence guarantees matching
the matrix-dependent directional-derivative complexity orders of
smoothness-informed RS--GD, without using smoothness information; see
\Cref{prop:inverse-moments,cor:convex-oracle,cor:sc-oracle}.
We also analyze an adaptive variant requiring only a
lower bound on \(f^\star\), retaining these complexity orders
up to an additional logarithmic factor (the same overhead
as in the full-gradient lower-bound Polyak method
\citep{hazan2019polyak}); see
\Cref{cor:add-adaptive-oracle}.
\end{enumerate}

\paragraph{Comparison with existing methods.}
As shown in \Cref{tab:baseline-comparison}, our line-search and
exact RS--Polyak methods attain the same matrix-dependent
directional-derivative oracle-complexity orders as
smoothness-informed RS--GD \citep{kozak2021,omiya2026rsnag},
without requiring smoothness information.
Compared with the corresponding full-gradient line-search and Polyak
methods \citep{luenberger2008,deklerk2017exact,nemirovski1999optimization,
fridovichkeil2019,polyak1969,hazan2019polyak},
these bounds replace the factor \(d\) by \(r\nu_r^{\Lmat}\)
under both convexity and strong convexity, although the convex
bounds may involve different initial-condition quantities.
The proposed methods require no additional types of
stepsize-selection procedures or problem information
compared with their full-gradient counterparts.
The additional logarithmic factor for lower-bound RS--Polyak
also appears in its full-gradient counterpart \citep{hazan2019polyak}.
For line-search RS--GD,
\citet[Theorems~B.2 and~B.4]{cheng2025stochastic}
derived iteration bounds involving factors of \(d/r\)
for exact line search under strong convexity and
at least \((d/r)^2\) for backtracking under both
convexity and strong convexity.
For the same sketches, our exact and two-way Armijo
bounds admit a factor of \(\nu_r^{\Lmat}\le d/r\)
in both settings.
For coordinate sketches with \(r=1\), our line-search methods
recover the convex and strongly convex complexity orders of
uniformly sampled coordinate descent using exact line search
\citep{wright2015}, with the coordinate-wise Lipschitz constants
\(L_i\) chosen as \(\Lmat_{ii}\).
Turning to other sketch distributions,
\Cref{prop:ls-optimized-sketch-comparison} shows that Haar and
Gaussian sketches can yield more favorable line-search
oracle-complexity bounds than uniform coordinate sketches.
For these two sketch distributions, choosing \(r=1\) for line
search and \(r=3\) for exact Polyak 
yields the same
oracle-complexity orders as importance-sampled coordinate descent
\citep{nesterov2012},
without requiring coordinate-wise smoothness constants;
see \Cref{sec:sketch-comparison}.
These bounds can improve upon the corresponding full-gradient
bounds by a factor of order \(d\).
For one-dimensional Haar sketches, exact line-search RS--GD
can generate the same iterates as Random Pursuit
\citep{stich2013randompursuit}, a zeroth-order method.
Our line-search bounds replace the factor \(d\) by
\(\nu_{1,\mathrm H}^{\Lmat}\) in the original convex and
strongly convex bounds for Random Pursuit and in the
strongly convex bound for random-direction Armijo
\citep{fridovichkeil2022aels}.
\citet{stich2016variable} also studied matrix-dependent
convergence bounds for Random Pursuit.
For one-dimensional Haar sketches, our exact line-search
bounds recover the trace dependence reported in an
earlier version of their work
\citep[Theorems~13 and~14]{stich2013variablev2}.
For one-dimensional Haar sketches, we also establish
trace-dependent bounds for two-way Armijo line search
under both convexity and strong convexity.
More generally, our convergence guarantees for both
exact line search and two-way Armijo line search hold
for arbitrary subspace dimensions under common sketch
moment conditions.

In addition to the expectation-based guarantees compared above,
we establish high-probability and almost-sure convergence
guarantees under both convexity and strong convexity; see
\Cref{thm:add-ls-convex-hp-as,thm:add-ls-sc-hp-as,thm:convex-hp-as,thm:sc-hp-as}.

\begin{table}[p]
\centering
\caption[Comparison with full-gradient and low-dimensional baselines.]{
Comparison with full-gradient baselines, existing low-dimensional methods,
and the proposed RS--GD methods that do not require smoothness information.
A bullet indicates that the corresponding access or information is required,
whereas --- indicates that it is not required.
``Full grad.'' means that access to the full \(d\)-dimensional gradient
is required by the algorithm.
``Sm.'' means that smoothness information is required by the algorithm,
and ``LS'' means access to an exact line-search oracle.
A bullet in the \(+f\) column indicates additional function-value evaluations
required by a line-search procedure within an iteration.
A bullet in the \(f^\star\) column indicates that the exact value of \(f^\star\)
is required, whereas a bullet in the ``LB'' column indicates that a lower bound
on \(f^\star\) is required.
See \eqref{eq:Dlev} and \Cref{sec:baseline-comparison-details}
for the definitions of \(D_{\rm lev}, B_0, \kappa, R,\) and \(R_N(x_0)\),
and for the details indicated by
\(\dagger,\triangle,\S,\diamond,\star,\) and \(\ddagger\).
}
\label{tab:baseline-comparison}

\small
\renewcommand{\arraystretch}{1.12}
\setlength{\tabcolsep}{5pt}

\begin{tabularx}{\textwidth}{
@{}
>{\raggedright\arraybackslash}p{3cm}
c
c c c c c
>{\raggedright\arraybackslash}X
>{\raggedright\arraybackslash}X
@{}
}
\toprule

Method
&
\shortstack{Full\\grad.}
&
Sm.
&
LS
&
\(+f\)
&
\(f^\star\)
&
LB
&
Convex \(Q_\varepsilon\)
&
\(\mu\)-SC \(Q_\varepsilon\)
\\

\midrule

GD with exact LS
\newline
\citep{luenberger2008,deklerk2017exact}
&
\(\bullet\)
&
---
&
\(\bullet\)
&
---
&
---
&
---
&
\(\displaystyle
\mathcal{O}\!\left(
    \frac{
        d\norm{\Lmat}D_{\rm lev}
    }{
        \varepsilon
    }
\right)^{\dagger}\)
&
\(\displaystyle
\mathcal{O}\!\left(
    d\kappa
    \log\frac{1}{\varepsilon}
\right)^{\dagger}\)
\\

\addlinespace[1pt]

Two-way Armijo GD
\newline
\citep{nemirovski1999optimization,fridovichkeil2019}
&
\(\bullet\)
&
---
&
---
&
\(\bullet\)
&
---
&
---
&
\(\displaystyle
\mathcal{O}\!\left(
    \frac{
        dB_0
    }{
        \varepsilon
    }
\right)^{\triangle}\)
&
\(\displaystyle
\mathcal{O}\!\left(
    d\kappa
    \log\frac{1}{\varepsilon}
\right)^{\triangle}\)
\\

\addlinespace[1pt]

GD with exact Polyak
\newline
\citep{polyak1969,hazan2019polyak}
&
\(\bullet\)
&
---
&
---
&
---
&
\(\bullet\)
&
---
&
\(\displaystyle
\mathcal{O}\!\left(
    \frac{
        dB_0
    }{
        \varepsilon
    }
\right)\)
&
\(\displaystyle
\mathcal{O}\!\left(
    d\kappa
    \log\frac{1}{\varepsilon}
\right)\)
\\

\addlinespace[1pt]

Lower-bound Polyak GD
\newline
\citep{hazan2019polyak}
&
\(\bullet\)
&
---
&
---
&
---
&
---
&
\(\bullet\)
&
\(\displaystyle
\mathcal{O}\!\left(
    \frac{
        dB_0
    }{
        \varepsilon
    }
    \log\frac{1}{\varepsilon}
\right)\)
&
\(\displaystyle
\mathcal{O}\!\left(
    d\kappa
    \log^2\frac{1}{\varepsilon}
\right)\)
\\

\midrule

Random Pursuit
\newline
\citep{stich2013randompursuit}
&
---
&
---
&
\(\bullet^{\S}\)
&
---
&
---
&
---
&
\(\displaystyle
\mathcal{O}\!\left(
    \frac{
        d\norm{\Lmat}R^2
    }{
        \varepsilon
    }
\right)^{\S}\)
&
\(\displaystyle
\mathcal{O}\!\left(
    d\kappa
    \log\frac{1}{\varepsilon}
\right)^{\S}\)
\\

\addlinespace[1pt]

Random-direction Armijo
\newline
\citep{fridovichkeil2022aels}
&
---
&
---
&
---
&
\(\bullet\)
&
---
&
---
&
&
\(\displaystyle
\mathcal{O}\!\left(
    d\kappa
    \log\frac{1}{\varepsilon}
\right)^{\diamond}\)
\\

Importance RCD
\newline
\citep{nesterov2012}
&
---
&
\(\bullet\)
&
---
&
---
&
---
&
---
&
\(\displaystyle
\mathcal{O}\!\left(
    \frac{
        \tr(\Lmat)R_N^2(x_0)
    }{
        \varepsilon
    }
\right)^{\star}\)
&
\(\displaystyle
\mathcal{O}\!\left(
    \frac{
        \tr(\Lmat)
    }{
        \mu
    }
    \log\frac{1}{\varepsilon}
\right)^{\star}\)
\\

RS--GD
\newline
\citep{kozak2021}
&
---
&
\(\bullet\)
&
---
&
---
&
---
&
---
&
\(\displaystyle
\mathcal{O}\!\left(
    \frac{
        r\nu_r^{\Lmat}
        \norm{\Lmat}D_{\rm lev}
    }{
        \varepsilon
    }
\right)^{\ddagger}\)
&
\(\displaystyle
\mathcal{O}\!\left(
    r\nu_r^{\Lmat}\kappa
    \log\frac{1}{\varepsilon}
\right)^{\ddagger}\)
\\

\midrule

\textbf{Exact-LS RS--GD}
&
---
&
---
&
\(\bullet\)
&
---
&
---
&
---
&
\(\displaystyle
\mathcal{O}\!\left(
    \frac{
        r\nu_r^{\Lmat}
        \norm{\Lmat}D_{\rm lev}
    }{
        \varepsilon
    }
\right)\)
\par
{\footnotesize
\Cref{cor:ls-convex-oracle}}
&
\(\displaystyle
\mathcal{O}\!\left(
    r\nu_r^{\Lmat}\kappa
    \log\frac{1}{\varepsilon}
\right)\)
\par
{\footnotesize
\Cref{cor:ls-sc-oracle}}
\\

\addlinespace[1pt]

\textbf{Two-way Armijo RS--GD}
&
---
&
---
&
---
&
\(\bullet\)
&
---
&
---
&
\(\displaystyle
\mathcal{O}\!\left(
    \frac{
        r\nu_r^{\Lmat}
        \norm{\Lmat}D_{\rm lev}
    }{
        \varepsilon
    }
\right)\)
\par
{\footnotesize
\Cref{cor:ls-convex-oracle}}
&
\(\displaystyle
\mathcal{O}\!\left(
    r\nu_r^{\Lmat}\kappa
    \log\frac{1}{\varepsilon}
\right)\)
\par
{\footnotesize
\Cref{cor:ls-sc-oracle}}
\\

\addlinespace[1pt]

\textbf{Exact RS--Polyak}
&
---
&
---
&
---
&
---
&
\(\bullet\)
&
---
&
\(\displaystyle
\mathcal{O}\!\left(
    \frac{
        r\nu_r^{\Lmat}
        \norm{\Lmat}D_{\rm lev}
    }{
        \varepsilon
    }
\right)\)
\par
{\footnotesize
\Cref{cor:convex-oracle}}
&
\(\displaystyle
\mathcal{O}\!\left(
    r\nu_r^{\Lmat}\kappa
    \log\frac{1}{\varepsilon}
\right)\)
\par
{\footnotesize
\Cref{cor:sc-oracle}}
\\

\addlinespace[1pt]

\textbf{Lower-bound RS--Polyak}
&
---
&
---
&
---
&
---
&
---
&
\(\bullet\)
&
\(\displaystyle
\mathcal{O}\!\left(
    \frac{
        r\nu_r^{\Lmat}
        \norm{\Lmat}D_{\rm lev}
    }{
        \varepsilon
    }
    \log\frac{1}{\varepsilon}
\right)\)
\par
{\footnotesize
\Cref{cor:add-adaptive-oracle}}
&
\(\displaystyle
\mathcal{O}\!\left(
    r\nu_r^{\Lmat}\kappa
    \log^2\frac{1}{\varepsilon}
\right)\)
\par
{\footnotesize
\Cref{cor:add-adaptive-oracle}}
\\

\bottomrule
\end{tabularx}

\vspace{2pt}

\begin{minipage}{\textwidth}
\footnotesize
Except where noted by \(\S\),  \(Q_\varepsilon\) denotes the number of directional-derivative
oracle calls sufficient to obtain an expected optimality gap at most
\(\varepsilon\).
Function-value and exact line-search-oracle calls are not included in these
oracle counts.
\end{minipage}
\end{table}

\paragraph{Notation: }
\label{sec:notation}
Unless stated otherwise, \(\norm{\cdot}\) denotes the Euclidean norm for vectors
and the corresponding operator norm for matrices induced by the Euclidean norm.
Let \(I_d\) denote the \(d\times d\) identity matrix.
For a matrix \(A\in\R^{d\times d}\), \(\tr(A)\) denotes its trace and
\(\diag(A)\) denotes the diagonal matrix whose diagonal entries coincide with
those of \(A\).
For symmetric matrices \(A,B\in\R^{d\times d}\), we write
\(A\preceq B\) if \(B-A\) is positive semidefinite.
We write \(X\stackrel{d}{=}Y\) if \(X\) and \(Y\) have the same distribution,
and denote by \(e_i\) the \(i\)-th standard basis vector in \(\R^d\).
We write \(\Delta(x):=f(x)-f^\star\) and use
\(\Delta_i:=\Delta(x_i)\) for any iterate \(x_i\).

\section{Preliminaries}

\subsection{Assumptions on the objective function}

\begin{assumption}[Matrix smoothness]
\label{ass:smooth}
The function \(f:\R^d\to\R\) is differentiable. Assume that there exists a fixed
matrix \(\Lmat\in\R^{d\times d}\) with
$ \Lmat\succeq0,
    \Lmat\ne0,
$
such that, for all \(x,y\in\R^d\),
\begin{equation}
\label{eq:matrix-smooth}
    f(y)
    \le
    f(x)+\ip{\nabla f(x)}{y-x}
    +\frac12 (y-x)^\top\Lmat(y-x).
\end{equation}
\end{assumption}

For \(z\in\R^d\), define the
\(\Lmat\)-seminorm by
\[
    \norm{z}_{\Lmat}^2:=z^\top\Lmat z.
\]

Matrix smoothness has been widely used in optimization
\citep{hanzely2019,safaryan2021smoothness,wang2022smoothnessaware,
li2023detCGD,maranjyan2025gradskip}.
However, exploiting this structure in these methods requires
smoothness information to define their updates or select
algorithmic parameters, 
and such information may be difficult or costly to obtain in practice.

\begin{assumption}[Convexity]
\label{ass:convex}
The function \(f\) is convex, and
\(X^\star:=\argmin_x f(x)\) is nonempty.
\end{assumption}

\begin{assumption}[Strong convexity]
\label{ass:strong-convex}
The function \(f\) is \(\mu\)-strongly convex:
\begin{equation}
\label{eq:strong-convexity}
    f(y)\ge f(x)+\ip{\nabla f(x)}{y-x}+\frac\mu2\norm{y-x}^2
    \qquad \forall x,y\in\R^d .
\end{equation}
\end{assumption}

We record the following standard consequences of the assumptions for later use.
\begin{lemma}[Standard consequences of the assumptions]
\label{lem:standard-ineq}
Suppose \Cref{ass:smooth,ass:convex} hold and let
\(x^\star\in X^\star\). Then
\begin{equation}
\label{eq:upper-distance}
    \Delta(x)
    \le
    \frac12\norm{x-x^\star}_{\Lmat}^2
    \le
    \frac{\norm{\Lmat}}2\norm{x-x^\star}^2,
\end{equation}
and
\begin{equation}
\label{eq:self-bounding}
    \norm{\nabla f(x)}^2
    \le
    2\norm{\Lmat}\Delta(x).
\end{equation}
If, in addition, \Cref{ass:strong-convex} holds, then
\begin{equation}
\label{eq:sc-distance-pl}
    \Delta(x)
    \ge
    \frac{\mu}{2}\norm{x-x^\star}^2,
    \qquad
    \norm{\nabla f(x)}^2
    \ge
    2\mu\Delta(x).
\end{equation}
The second inequality in \eqref{eq:sc-distance-pl} is the
Polyak--\L{}ojasiewicz (PL) inequality.
\end{lemma}
The proof of \Cref{lem:standard-ineq} is given in
\Cref{app:preliminaries}.

\subsection{Sketch distributions and stochastic notation}
\label{subsec:sketches}

\begin{assumption}[Sketch moment conditions for line search]
\label{ass:ls-sketch-moments}
Let \(P\in\R^{d\times r}\) be a random sketch matrix. The sketch
distribution satisfies the following moment conditions:
\begin{align}
\label{eq:ls-unbiasedness}
    \E[PP^\top]
    &=
    I_d,
    \\
\label{eq:ls-matrix-moment}
    \E[PP^\top\Lmat PP^\top]
    &\preceq
    \nu_r^{\Lmat}\norm{\Lmat}I_d
\end{align}
for some \(\nu_r^{\Lmat}>0\).
\end{assumption}
Intuitively, averaging \(PP^\top\Lmat PP^\top\) over random sketches
can exploit average curvature rather than only the maximum curvature,
yielding sharper bounds than those based on scalar smoothness alone.
For example, for the Haar sketch (defined below) with $r=1$,
the smallest admissible value of $\nu_1^{\Lmat}$ is $d$
in the worst case (attained when $\Lmat=LI_d$),
whereas it ranges from $3.14$ to $8.73$
on the six real-data logistic-regression problems considered in
\Cref{tab:numerical-logreg-datasets},
whose dimensions $d$ range from $1617$ to $7129$.

The following are representative examples of sketch distributions.

\paragraph{\emph{Haar sketch.}}
Let \(U\) be Haar-distributed on \(O(d)\), let
\(R\in\R^{d\times r}\) be the matrix formed by the first \(r\) columns
of \(U\), and set
    $P:=\sqrt{\frac dr}\,R.$
See \citet{kozak2021} for a construction of this sketch.

\paragraph{\emph{Coordinate sketch.}}
Let \(S\in\R^{d\times r}\) consist of \(r\) distinct columns sampled
uniformly from the identity matrix \(I_d\), and set
    $P:=\sqrt{\frac dr}\,S.$

\paragraph{\emph{Gaussian sketch.}}
Let \(P\in\R^{d\times r}\) have i.i.d.\ entries
    $P_{ij}\sim N(0,1/r).$

The line-search analysis is formulated for a general sketch
distribution satisfying \Cref{ass:ls-sketch-moments}.
In particular, all three sketch distributions above satisfy this assumption.
For each of these distributions, \eqref{eq:sketch-constants}
gives an explicit expression for the smallest admissible
value of \(\nu_r^{\Lmat}\).
The RS--Polyak analysis is developed for Haar and Gaussian
sketches with \(3\le r\le d\).
For coordinate sketches with \(r<d\), the natural Polyak update does not admit the
uniform one-step squared-distance bound used in our analysis,
even for smooth strongly convex objectives; see
\Cref{prop:coordinate-instability}.

Unless otherwise stated, \(\{P_k\}_{k\ge0}\) is an i.i.d.\ sequence with the
same distribution as \(P\). We use the natural filtration
\begin{equation}
\label{eq:ls-filtration}
    \F_k:=\sigma(P_0,\ldots,P_{k-1}).
\end{equation}

\subsection{Oracle complexity}
\label{subsec:oracle-model}

We measure oracle complexity by the number of
directional-derivative queries. Each evaluation of
\(u^\top\nabla f(x)\) counts as one oracle call.
Thus, computing the full gradient requires \(d\)
calls, whereas computing \(P^\top\nabla f(x)\)
requires \(r\) calls. 
Importantly, the same \(d\)-versus-\(r\)
counting also 
applies to transmitted gradient scalars
in distributed optimization.\footnote{
\citet{li2020acgd} likewise count random-\(r\)
sparsification as \(32r\) bits per iteration.
}
Here, \(Q_\varepsilon\) denotes the number of
directional-derivative queries sufficient to achieve
an expected optimality gap at most \(\varepsilon\).
Function-value evaluations and exact line-search
oracle calls are excluded from this count.
This convention is particularly appropriate for Polyak-type
methods, which require only one function evaluation per
iteration to determine the stepsize.
Forward-mode AD can compute the function value together
with directional derivatives, and in distributed optimization,
each worker can transmit it using only one additional scalar.
In contrast, Armijo line search may require multiple
additional function-value evaluations per iteration.
Consequently, even with forward-mode AD, their combined
cost per iteration may amount to a non-negligible
fraction of the cost of a single directional-derivative
evaluation.
In distributed optimization, Armijo line search likewise
requires only one scalar per worker per function-value
evaluation, but may entail multiple such evaluations
and associated communication rounds per iteration.
We therefore also establish bounds on the number of
function-value evaluations required by Armijo line search
under both convexity and strong convexity
(see \Cref{prop:armijo-function-eval-convex-nonuniform,prop:armijo-function-eval}).

\section{Algorithms}
For any iteration index \(i\), write
\[
    g_i:=\nabla f(x_i),
    \qquad
    M_i:=P_iP_i^\top.
\]
\subsection{RS-GD with line search and exact Polyak stepsizes}
The exact line-search, Armijo line-search, and exact Polyak variants use
the common RS--GD update
\begin{equation}
\label{eq:common-rs-gd-update}
    x_{k+1}
    =
    x_k-\alpha_kM_kg_k,
\end{equation}
and differ only in the choice of \(\alpha_k\).
If \(P_k^\top g_k=0\) (equivalently \(M_k g_k=0\)), we set \(x_{k+1}:=x_k\).

\phantomsection
\label{rule:exact-line-search}
\begin{center}
\fbox{
\begin{minipage}{0.94\textwidth}
\textbf{Stepsize rule 1: Exact line-search}

Choose
\begin{equation}
\label{eq:alg-exact-ls-stepsize}
    \alpha_k
    \in
    \argmin_{\alpha\ge0}
    f(x_k-\alpha M_kg_k).
\end{equation}
\end{minipage}
}
\end{center}

\phantomsection
\label{rule:armijo-line-search}
\begin{center}
\fbox{
\begin{minipage}{0.94\textwidth}
\textbf{Stepsize rule 2: Two-way Armijo line search}

Fix $c\in(0,1), \tau\in(0,1)$, and let \(\beta_k>0\) be an initial trial stepsize. Define $\mathcal G_k:=\{\beta_k\tau^j:j\in\mathbb Z\}$.
A stepsize \(\alpha\ge0\) satisfies the Armijo condition if
\begin{equation}
\label{eq:armijo-condition}
    f(x_k-\alpha M_kg_k)
    \le
    f(x_k)-c\alpha g_k^\top M_kg_k .
\end{equation}
If \(g_k^\top M_kg_k=0\), set \(\alpha_k:=\beta_k\) without evaluating the Armijo condition. Otherwise, choose
\begin{equation}
\label{eq:two-way-armijo-alpha}
    \alpha_k
    :=
    \max\left\{
        \alpha\in\mathcal G_k:
        f(x_k-\alpha M_kg_k)
        \le
        f(x_k)-c\alpha ~ g_k^\top M_kg_k
    \right\}.
\end{equation}
To find this maximum, we start with $\alpha=\beta_k$ and
multiply $\alpha$ by $\tau$ until the Armijo condition holds
or, if it holds initially, by $1/\tau$ as long as it remains
satisfied.

\end{minipage}
}
\end{center}

For the Polyak-type methods below, \(P_k\) is either a Haar or Gaussian
sketch, \(3\le r\le d\), and \(C_r\) denotes the sketch-dependent constant
defined in \eqref{eq:Cr-ellr}.

\phantomsection
\label{rule:exact-polyak}
\begin{center}
\fbox{
\begin{minipage}{0.94\textwidth}
\textbf{Stepsize rule 3: Exact Polyak stepsize}

When the exact optimal value \(f^\star\) is available, choose
\begin{equation}
\label{eq:alg-exact-polyak-stepsize}
    \alpha_k
    :=
    \frac{1}{C_r}
    \frac{f(x_k)-f^\star}
    {\norm{P_k^\top g_k}^2}.
\end{equation}
\end{minipage}
}
\end{center}
We refer to RS--GD with this stepsize as exact RS--Polyak.
After \(T\) iterations, exact RS--Polyak returns
\[
    x_{\rm out}
    \in
    \argmin_{x\in\{x_0,\ldots,x_T\}} f(x).
\]
\subsection{Adaptive lower-bound RS-Polyak}
\label{subsec:adaptive-rs-polyak}
\paragraph{Adaptive RS--Polyak.}
Given \(\tilde f\in\R\), the iterates of a \(T\)-step RS--Polyak run
starting from \(x_0\) are generated by
\begin{equation}
\label{eq:adaptive-polyak-trajectory}
    x_{t+1}
    :=
    \begin{cases}
    \displaystyle
    x_t
    -
    \frac{1}{2C_r}
    \frac{f(x_t)-\tilde f}
    {\norm{P_t^\top g_t}^2}
    M_t g_t,
    &
    P_t^\top g_t\ne0,
    \\[1.2em]
    x_t,
    &
    P_t^\top g_t=0.
    \end{cases}
\end{equation}
As described in \Cref{alg:adaptive-rs-polyak},
the lower estimate is updated at the end of each epoch using
the smallest function value attained during that epoch.
Although the updated estimates \(\tilde f_j\) need not remain
lower bounds on \(f^\star\), this does not affect our convergence
guarantees, which require only \(\tilde f_0\le f^\star\).

\begin{algorithm}[t]
\caption{
Adaptive lower-bound RS--Polyak}
\label{alg:adaptive-rs-polyak}
\begin{algorithmic}[1]
\State \textbf{Input:}
\(x_0\in\R^d\), \(\tilde f_0\in\R\), epoch length \(T\),
and number of epochs \(N\).
\For{\(j=0,\ldots,N-1\)}
    \State 
    Run \(T\) iterations from \(x_0\) using fresh i.i.d. sketches according to
    \eqref{eq:adaptive-polyak-trajectory}, with
    \(\tilde f=\tilde f_j\).
    \State Let \(\bar x_j\) be an iterate with the smallest function value
    among \(x_0,\ldots,x_T\).
    \State Set
    \[
        \tilde f_{j+1}
        :=
        \frac{f(\bar x_j)+\tilde f_j}{2}.
    \]
\EndFor
\State \textbf{return}
\[
    x_{\rm out}
    \in
    \argmin_{x\in\{\bar x_0,\ldots,\bar x_{N-1}\}} f(x).
\]
\end{algorithmic}
\end{algorithm}

\paragraph{Choice of the smoothness matrix.}
The line-search and Polyak algorithms themselves use neither \(\Lmat\)
nor any quantity derived from it. Consequently, their guarantees hold
for every matrix satisfying \eqref{eq:matrix-smooth}, so favorable
smoothness matrices can be exploited in the analysis.

\section{Convergence analysis of line-search RS-GD}
\label{sec:rs-gd-linesearch}
In this section, we analyze the convergence of RS--GD
with either exact line search or two-way Armijo line search.
Proofs for this section are deferred to \Cref{app:line-search}.

\subsection{Exact line-search}
\label{subsec:exact-linesearch}

We consider the common RS--GD update \eqref{eq:common-rs-gd-update}
with \hyperref[rule:exact-line-search]{Stepsize rule 1}. 
Under \Cref{ass:smooth}, the exact line-search problem
\eqref{eq:alg-exact-ls-stepsize} is well-defined whenever
\Cref{ass:bounded-initial-sublevel} holds.
In particular, this condition is automatically satisfied under
\Cref{ass:strong-convex}.

\begin{assumption}[Bounded initial sublevel set]
\label{ass:bounded-initial-sublevel}
The initial sublevel set
\[
    \mathcal L_0
    :=
    \left\{
        x\in\R^d:
        f(x)\le f(x_0)
    \right\}
\]
is bounded.
\end{assumption}

Define the squared initial level-set radius
\begin{equation}
\label{eq:Dlev}
    D_{\rm lev}
    :=
    \sup\left\{
        \operatorname{dist}(x,X^\star)^2:
        f(x)\le f(x_0)
    \right\}.
\end{equation}
Under \Cref{ass:convex,ass:bounded-initial-sublevel},
$D_{\rm lev}<\infty$.

\paragraph{Idea behind the exact line search analysis.}
The exact line-search stepsize \(\alpha_k\) depends on the random sketch
\(P_k\), which makes it difficult to analyze the method in the same way
as in the fixed-step case. Instead, we exploit the minimizing property of
exact line search. For every deterministic candidate stepsize
\(\eta\ge0\), exact line search gives the pathwise bound
\[
    f(x_{k+1})
    \le
    f\!\left(
        x_k-\eta P_kP_k^\top\nabla f(x_k)
    \right).
\]
The stepsize on the right-hand side is independent of the sketch.
Applying matrix smoothness to this fixed-step candidate and taking
expectation with respect to \(P_k\) reduces the analysis to the moment
conditions in \Cref{ass:ls-sketch-moments}. The choice
\[
    \eta
    =
    \frac{1}{\nu_r^{\Lmat}\norm{\Lmat}}
\]
then gives the desired expected one-step decrease.

\begin{lemma}[Expected one-step decrease for exact line search]
\label{lem:exact-ls-expected-decrease}
Suppose that \Cref{ass:smooth,ass:convex} hold and let $\alpha_k$ be chosen according to the exact line-search rule \eqref{eq:alg-exact-ls-stepsize}.
Assume that \(P_k\) are independent copies of \(P\), and that
\Cref{ass:ls-sketch-moments} holds for this distribution. Then, for every
\(k\ge0\), 
\begin{equation}
\label{eq:exact-ls-expected-decrease}
    \E\left[
        f(x_{k+1})
        \mid
        \F_k
    \right]
    \le
    f(x_k)
    -
    \frac{
        \norm{g_k}^2
    }{
        2\nu_r^{\Lmat}\norm{\Lmat}
    }.
\end{equation}
\end{lemma}
This lemma establishes a sufficient one-step decrease, which yields the convergence guarantees under convexity and strong convexity.
\subsubsection{Convex case}
\label{subsubsec:convex-exact-linesearch}

\begin{theorem}[Exact line-search RS--GD under convexity]
\label{thm:exact-ls-convex}
Suppose \Cref{ass:smooth,ass:convex,ass:bounded-initial-sublevel} hold and that
\(P_k\) are independent copies
of \(P\) satisfying \Cref{ass:ls-sketch-moments}. Then, for every \(N\ge1\),
\begin{equation}
\label{eq:exact-ls-convex-rate}
    \E[\Delta_N]
    \le
    \frac{2\nu_r^{\Lmat}\norm{\Lmat}D_{\rm lev}}{N}.
\end{equation}
\end{theorem}
Thus, under convexity, exact line search attains, without using \(\Lmat\) in the algorithm, a guarantee of the same order as RS--GD with known \(\Lmat\).

\subsubsection{Strongly convex case}
\label{subsubsec:strong-convex-exact-linesearch}

\begin{theorem}[Exact line-search RS--GD under strong convexity]
\label{thm:exact-ls-sc}
Suppose \Cref{ass:smooth,ass:strong-convex} hold. Assume that
\(P_k\) are independent copies of \(P\), and that \Cref{ass:ls-sketch-moments}
holds for this distribution. Then, for every \(N\ge0\),
\begin{equation}
\label{eq:exact-ls-sc-rate-explicit}
    \E[f(x_N)-f^\star]
    \le
    \left(1-\frac{\mu}{\nu_r^{\Lmat}\norm{\Lmat}}\right)^N
    (f(x_0)-f^\star).
\end{equation}
\end{theorem}
Similarly, under strong convexity, exact line search attains, without using \(\Lmat\) in the algorithm, a guarantee of the same order as RS--GD with known \(\Lmat\).

Exact line search therefore yields guarantees of the same order as RS--GD with known \(\Lmat\). However, an exact line-search oracle is generally impractical. We next replace it with the Armijo condition.
\subsection{Two-way Armijo line-search}
\label{subsec:armijo-linesearch}

We now replace exact line-search by a two-way Armijo line-search. We consider the common RS--GD update \eqref{eq:common-rs-gd-update}
with \hyperref[rule:armijo-line-search]{Stepsize rule 2}.

We first characterize the set of stepsizes satisfying the Armijo condition.
\begin{lemma}[Structure of the Armijo acceptance set]
\label{lem:armijo-acceptance-set}
Fix \(c\in(0,1)\), \(x\in\R^d\) and \(P\in\R^{d\times r}\), and let
\(
    g:=\nabla f(x),
    M:=PP^\top.
\)
Suppose \(a:=g^\top Mg>0\). 
Define
\[
    \phi(\alpha)
    :=
    f(x-\alpha Mg)-f(x)+c\alpha a,
    \qquad
    \alpha\ge0 .
\]
Suppose that \Cref{ass:smooth,ass:convex} hold. Then the
Armijo acceptance set
\[
    \mathcal A:=\{\alpha\ge0:\phi(\alpha)\le0\}
\]
is a bounded interval of the form
    $\mathcal A=[0,A]$
for some \(A>0\).
\end{lemma}
Thus, \(\alpha_k\) exists and can be found by the procedure in
\hyperref[rule:armijo-line-search]{Stepsize rule 2}.

\paragraph{Idea behind the Armijo analysis.}
Unlike exact line search, the Armijo rule does not require
minimizing the objective along the sketched direction.
We first bound the decrease in \(f\) pathwise and then use
the sketch moments to bound its conditional expectation.
For a fixed sketch, define
\[
    a_k:=g_k^\top M_kg_k,
    \qquad
    b_k:=g_k^\top M_k\Lmat M_kg_k.
\]
The largest decrease certified by the corresponding
matrix-smooth quadratic upper bound is \(R_{P_k}(g_k)/2\),
where \(R_{P_k}(g_k):=a_k^2/b_k\) if \(a_k>0\) and
\(R_{P_k}(g_k):=0\) otherwise.
Using the interval structure of the Armijo acceptance set
and the choice of the stepsize in the two-way search,
we obtain the pathwise bound
\[
f(x_{k+1})\le f(x_k)-2c(1-c)\tau R_{P_k}(g_k).
\]
Since the sketch moment bounds do not apply directly to
\(R_{P_k}(g_k)\), we use
\(R_{P_k}(g_k)\ge 2\eta a_k-\eta^2b_k\) for any fixed
\(\eta\ge0\) and apply \Cref{ass:ls-sketch-moments} to
\(a_k\) and \(b_k\) separately.
Choosing
\[
    \eta
    =
    \frac{1}{\nu_r^{\Lmat}\norm{\Lmat}}
\]
then gives the desired expected one-step decrease.

\begin{lemma}[Expected one-step decrease for two-way Armijo line search]
\label{lem:two-way-armijo-expected-decrease}
Suppose that \Cref{ass:smooth,ass:convex} hold. Assume that \(P_k\) are independent copies of \(P\), and that
\Cref{ass:ls-sketch-moments} holds for this distribution. Then the two-way
Armijo step satisfies, for every \(k\ge0\),
\begin{equation}
\label{eq:two-way-armijo-expected-decrease}
    \E\left[
        f(x_{k+1})
        \mid
        \F_k
    \right]
    \le
    f(x_k)
    -
    \frac{
        2c(1-c)\tau
    }{
        \nu_r^{\Lmat}\norm{\Lmat}
    }
    \norm{g_k}^2.
\end{equation}
\end{lemma}
Thus, the Armijo rule recovers the exact-line-search one-step decrease up to the factor \(4c(1-c)\tau\). This estimate yields the corresponding convergence guarantees.

\subsubsection{Convex case}
\label{subsubsec:two-way-armijo-convex}

\begin{theorem}[Two-way Armijo RS--GD under convexity]
\label{thm:two-way-armijo-convex}
Suppose that
\Cref{ass:smooth,ass:convex,ass:bounded-initial-sublevel}
hold.
Assume that
\(P_k\) are independent copies of \(P\), and that \Cref{ass:ls-sketch-moments}
holds for this distribution.
Then, for every
\(N\ge1\),
\begin{equation}
\label{eq:two-way-armijo-convex-rate-explicit}
    \E[\Delta_N]
    \le
    \frac{
        \nu_r^{\Lmat}\norm{\Lmat}D_{\rm lev}
    }{
        2c(1-c)\tau N
    }.
\end{equation}
\end{theorem}
Thus, under convexity, the Armijo bound is the exact-line-search bound multiplied by \(\frac{1}{4c(1-c)\tau}\).

\begin{proposition}[Non-uniform function-evaluation bound under convexity]
\label{prop:armijo-function-eval-convex-nonuniform}
 Suppose \Cref{ass:smooth,ass:convex} hold. 
At any iteration \(k\) such that \(a_k>0\), let
\(\beta_k>0\) be the initial trial stepsize.
Then the number
 \(N_{f,k}\) of trial function evaluations in the two-way Armijo search 
 satisfies
 \begin{equation}
 \label{eq:armijo-convex-nonuniform-eval-explicit}
     N_{f,k}
     \le
     2+
     \left\lfloor
         \log_{1/\tau}
         \left(
             \max\left\{
                 \frac{\beta_k b_k}{2(1-c)a_k},
                 \frac{\Delta_k}{c\,a_k\beta_k}
             \right\}
         \right)
     \right\rfloor .
 \end{equation}
\end{proposition}
Thus, an Armijo-acceptable stepsize is found after finitely many trial evaluations.

\subsubsection{Strongly convex case}
\label{subsubsec:two-way-armijo-sc}

\begin{theorem}[Two-way Armijo RS--GD under strong convexity]
\label{thm:two-way-armijo-sc}
Suppose \Cref{ass:smooth,ass:strong-convex} hold, and that
\(P_k\) are independent copies of \(P\) satisfying
\Cref{ass:ls-sketch-moments}.
Then, for every \(N\ge0\),
\begin{equation}
\label{eq:two-way-armijo-sc-rate-explicit}
    \E[f(x_N)-f^\star]
    \le
    \left(
        1-
        \frac{4c(1-c)\tau\mu}{\nu_r^{\Lmat}\norm{\Lmat}}
    \right)^N
    (f(x_0)-f^\star).
\end{equation}
\end{theorem}
Thus, under strong convexity, the term subtracted from \(1\) in the Armijo contraction factor is \(4c(1-c)\tau\) times that for exact line search.

Let \(P\in\R^{d\times r}\) be a random matrix whose distribution
satisfies \Cref{ass:ls-sketch-moments}, and set \(M:=PP^\top\).
We now additionally assume that there exists a constant \(\omega>0\) such that
\begin{equation}
\label{eq:projection-type-sketch}
    M^2=\omega M.
\end{equation}
For the Haar and coordinate sketches, this condition holds with
\(
    \omega=\frac dr.
\)

For the function-evaluation complexity analysis, define
\begin{equation}
\label{eq:ls-kappa}
    \kappa
    :=
    \frac{\norm{\Lmat}}{\mu},
\end{equation}
and
\begin{equation}
\label{eq:Smin-Smax}
    S_{\min}
    :=
    \frac{2(1-c)}{\omega\norm{\Lmat}},
    \qquad
    S_{\max}
    :=
    \frac{2(1-c)}{\omega\mu}.
\end{equation}
For the first iteration \(k\) with \(a_k>0\), let \(\beta_0>0\) denote the initial
trial step and define
\begin{equation}
\label{eq:C0-armijo}
    C_0
    :=
    2+
    \left\lceil
        \log_{1/\tau}
        \left(
            \max\left\{
                \frac{\beta_0}{S_{\min}},
                \frac{S_{\max}}{\beta_0}
            \right\}
        \right)
    \right\rceil.
\end{equation}

\begin{proposition}[Function-evaluation complexity of two-way Armijo]
\label{prop:armijo-function-eval}
Suppose \Cref{ass:smooth,ass:strong-convex} hold and that
\eqref{eq:projection-type-sketch} holds. Assume that, after the first iteration,
the two-way search starts from the previous step-size parameter:
\begin{equation}
\label{eq:beta-previous-alpha}
    \beta_k:=\alpha_{k-1},
    \qquad
    k\ge1.
\end{equation}
At every iteration \(k\) with \(a_k>0\), except for the first such iteration,
the number \(N_{f,k}\) of trial function evaluations satisfies
\begin{equation}
\label{eq:armijo-per-iteration-eval}
    N_{f,k}
    \le
    2+
    \left\lceil
        \log_{1/\tau}
        \left(
            \frac{\kappa}{\tau}
        \right)
    \right\rceil.
\end{equation}
At the first iteration \(k\) with \(a_k>0\),
\begin{equation}
\label{eq:armijo-first-iteration-eval}
    N_{f,k}
    \le
    C_0.
\end{equation}
\end{proposition}
Unlike the non-uniform convex bound in
\Cref{prop:armijo-function-eval-convex-nonuniform}, this result gives the
uniform bound
\[
    2+
    \left\lceil
        \log_{1/\tau}\left(\frac{\kappa}{\tau}\right)
    \right\rceil
\]
for all but the first iteration \(k\) with \(a_k>0\).
In particular, the bound depends logarithmically on \(\kappa\), as does the
full-dimensional gradient Armijo line search of \citet{fridovichkeil2019}.

\subsection{Oracle complexities of line-search RS--GD}
\label{subsec:ls-oracle-complexities}

Under the oracle accounting adopted in this paper, each iteration of a
line-search RS--GD method uses \(r\) oracle calls. The convergence guarantees
above therefore yield the following common oracle-complexity bounds.

\begin{corollary}[Convex oracle complexity of line-search RS--GD]
\label{cor:ls-convex-oracle}
Consider either exact line-search RS--GD under the assumptions of
\Cref{thm:exact-ls-convex}, or two-way Armijo RS--GD under the assumptions of
\Cref{thm:two-way-armijo-convex}. Then
\[
    \mathcal{O}\left(
        r\,
        \frac{
            \nu_r^{\Lmat}\norm{\Lmat}D_{\rm lev}
        }{
            \varepsilon
        }
    \right)
\]
oracle calls are sufficient to obtain
\[
    \E[\Delta_N]\le\varepsilon.
\]
\end{corollary}

\begin{corollary}
[Strongly convex oracle complexity of line-search RS--GD]
\label{cor:ls-sc-oracle}
Consider either exact line-search RS--GD under the assumptions of
\Cref{thm:exact-ls-sc}, or two-way Armijo RS--GD under the assumptions of
\Cref{thm:two-way-armijo-sc}. Then
\[
    \mathcal{O}\left(
        r\nu_r^{\Lmat}
        \frac{\norm{\Lmat}}{\mu}
        \log\frac{1}{\varepsilon}
    \right)
\]
oracle calls are sufficient to obtain
\[
    \E[\Delta_N]\le\varepsilon.
\]
\end{corollary}

For two-way Armijo RS--GD, the constants hidden in the
\(\mathcal{O}\)-notation may depend on the fixed line-search parameters
\(c\) and \(\tau\).

In both the convex and strongly convex cases, the \(r\)-dependent factor
in the oracle complexity is \(r\nu_r^{\Lmat}\). We minimize this
factor for the specific sketch distributions considered in \Cref{sec:sketch-comparison}.

\subsection{Beyond expectation: high-probability and almost-sure guarantees}
\label{subsec:add-ls-hp-as}
Combining the estimates used in the expectation analysis with the
supermartingale property yields the following high-probability and
almost-sure guarantees.

\begin{theorem}[Convex high-probability and almost-sure guarantees for line search]
\label{thm:add-ls-convex-hp-as}
Suppose that the line-search RS--GD method is
monotone and satisfies, for some \(a>0\),
\begin{equation}
\label{eq:add-ls-convex-recursion}
    \E[\Delta_{k+1}\mid\F_k]
    \le
    \Delta_k-a\Delta_k^2
    \qquad
    (k\ge0).
\end{equation}
Then the following statements hold.

\begin{enumerate}
\item[(1)]
\emph{High-probability bound.}
For every \(\delta\in(0,1)\), with probability at least \(1-\delta\),
\begin{equation}
\label{eq:add-ls-convex-hp}
    \Delta_k
    \le
    \frac{2}{ak}
    \log\left(
        1+\frac{ak\Delta_0}{2\delta}
    \right)
     \qquad
    \text{for all }k\ge1.
\end{equation}

\item[(2)]
\emph{Almost-sure bound.}
Almost surely, there exists a finite random integer \(K_0\) such that
for all integers \(k\ge K_0\),
\begin{equation}
\label{eq:add-ls-convex-as}
    \Delta_k
    \le
    \frac{\log k}{ak}.
\end{equation}
\end{enumerate}
\end{theorem}
In particular, in the nontrivial case \(\Delta_0>0\), under the assumptions
of the convex exact line-search theorem \ref{thm:exact-ls-convex}, one may take
\begin{equation}
\label{eq:add-ls-convex-exact-a}
    a
    =
    \frac1{2\nu_r^{\Lmat}\norm{\Lmat}D_{\rm lev}}.
\end{equation}
In the same nontrivial case, under the assumptions of the convex two-way Armijo theorem \ref{thm:two-way-armijo-convex}, one may take
\begin{equation}
\label{eq:add-ls-convex-armijo-a}
    a
    =
    \frac{2c(1-c)\tau}{\nu_r^{\Lmat}\norm{\Lmat}D_{\rm lev}}.
\end{equation}
The exact line-search specialization then  follows by substituting the corresponding
constant from the convex exact line-search. The two-way Armijo specialization follows
similarly.

\begin{theorem}[Strongly convex high-probability and almost-sure guarantees for line search]
\label{thm:add-ls-sc-hp-as}
Suppose that, for some \(\theta\in[0,1)\),
the line-search RS--GD analysis gives
\begin{equation}
\label{eq:add-ls-sc-recursion}
    \E[\Delta_{k+1}\mid\F_k]
    \le
    \theta\Delta_k
    \qquad
    (k\ge0).
\end{equation}
Then the following statements hold.

\begin{enumerate}
\item[(1)]
\emph{High-probability bound.}
For every \(\delta\in(0,1)\), with probability at least \(1-\delta\),
\begin{equation}
\label{eq:add-ls-sc-hp}
    \Delta_k
    \le
    \frac{\Delta_0}{\delta}\theta^k
    \qquad
    \text{for all }k\ge0 ,
\end{equation}
where \(0^0:=1\).

\item[(2)] 
\emph{Almost-sure bound.}
For every \(\bar\theta\in(\theta,1)\), almost surely there exists a finite
random integer \(K_{\bar\theta}\) such that, for all integers
\(k\ge K_{\bar\theta}\),
\begin{equation}
\label{eq:add-ls-sc-as}
    \Delta_k
    \le
    \Delta_0\bar\theta^k .
\end{equation}
\end{enumerate}
\end{theorem}
For exact line-search RS--GD under the assumptions of the strongly convex exact
line-search theorem \ref{thm:exact-ls-sc}, one may take
\begin{equation}
\label{eq:add-ls-sc-exact-theta}
    \theta
    =
    1-\frac{\mu}{\nu_r^{\Lmat}\norm{\Lmat}}.
\end{equation}
For two-way Armijo RS--GD under the assumptions of the strongly convex two-way
Armijo theorem \ref{thm:two-way-armijo-sc}, one may take
\begin{equation}
\label{eq:add-ls-sc-armijo-theta}
    \theta
    =
    1-\frac{4c(1-c)\tau\mu}{\nu_r^{\Lmat}\norm{\Lmat}}.
\end{equation}
The exact and two-way Armijo specializations then follow
by substituting the corresponding factors.

\paragraph{Comparison with the bounds in expectation.}
Under convexity, the preceding expectation bound is
\(\E[\Delta_k]\le \frac{1}{ak}\). With probability at least
\(1-\delta\),
\(\Delta_k\le \frac{2}{ak}\log\left(1+\frac{ak\Delta_0}{2\delta}\right)\)
simultaneously for all \(k\ge1\), adding a logarithmic term and changing
the coefficient from \(1/a\) to \(2/a\). Moreover,
\(\Delta_k\le \frac{\log k}{ak}\) eventually almost surely, retaining
the coefficient \(1/a\) with an additional factor \(\log k\).

Under strong convexity, the preceding expectation bound is
\(\E[\Delta_k]\le\Delta_0\theta^k\). With probability at least
\(1-\delta\), \(\Delta_k\le\frac{\Delta_0}{\delta}\theta^k\)
simultaneously for all \(k\ge0\), so the factor \(1/\delta\) is
added. Moreover, for every \(\bar\theta\in(\theta,1)\),
\(\Delta_k\le\Delta_0\bar\theta^k\) eventually almost surely, retaining
the coefficient \(\Delta_0\) while replacing \(\theta\) by
\(\bar\theta\).

\section{Convergence analysis of RS-Polyak methods}
\label{sec:rs-polyak}
In \Cref{sec:rs-gd-linesearch}, exact line search required exact
minimization along each search direction, whereas the Armijo variant
required additional function-value evaluations. When the optimal value
\(f^\star\), or a lower bound \(\tilde f\) on it, is available, the
Polyak stepsize provides an alternative that does not use smoothness
information. In this section, we develop its randomized-subspace
counterpart.
Proofs for this section are deferred to \Cref{app:polyak}.

Throughout this section, \(P_k\) is either a Haar or Gaussian sketch and
\(3\le r\le d\). For both sketches, \(P_k^\top\nabla f(x_k)=0\) has probability zero whenever
\(\nabla f(x_k)\ne0\).

\subsection{Sketch-dependent constants and moments}
All sketch-dependent quantities are summarized by the following constants. Define
\begin{equation}
\label{eq:ar}
    a_r:=
    \begin{cases}
    \displaystyle \frac{d-r}{(r-2)(d-1)}, & \text{Haar sketch},\\[0.9em]
    \displaystyle \frac1{r-2}, & \text{Gaussian sketch}.
    \end{cases}
\end{equation}
For a nonzero positive semidefinite matrix \(\Lmat\), set
\(\rho:=\tr(\Lmat)/\norm{\Lmat}\), so that \(1\le\rho\le d\).
With this notation, we define
\begin{equation}
\label{eq:Cr-ellr}
    C_r:=1+a_r(d-1),
    \qquad
    \ell_r^{\Lmat}:=\norm{\Lmat}(1+a_r(\rho-1)).
\end{equation}
In particular,
\[
    C_r=
    \begin{cases}
    \displaystyle \frac{d-2}{r-2}, & \text{Haar sketch},\\[0.9em]
    \displaystyle \frac{d+r-3}{r-2}, & \text{Gaussian sketch}.
    \end{cases}
\]
Thus the algorithm uses \(d\) and \(r\), not \(\Lmat\), \(\norm{\Lmat}\),
or \(\ell_r^{\Lmat}\).

For the Haar sketch with \(r=d\), \(P_k\) is orthogonal
and \(C_d=1\). Thus, the exact RS--Polyak update reduces
to the full-dimensional Polyak step, and
\eqref{eq:adaptive-polyak-trajectory} reduces to the
full-dimensional step in the adaptive lower-bound Polyak
method of \citet{hazan2019polyak}.

\paragraph{Moment identities for the randomized-subspace Polyak step.}
The deterministic Polyak step uses the normalization
\(\norm{\nabla f(x_k)}^2\), whereas the randomized-subspace step uses the
available projected quantity
\(\norm{P_k^\top\nabla f(x_k)}^2\). Consequently, the analysis involves
random ratios in which the same sketch appears in both the numerator and
the denominator, such as
\[
    \frac{P_kP_k^\top g}{\norm{P_k^\top g}^2},
    \qquad
    \frac{\norm{P_kP_k^\top g}^2}{\norm{P_k^\top g}^4},
    \qquad
    \frac{
        (P_kP_k^\top g)^\top\Lmat(P_kP_k^\top g)
    }{
        \norm{P_k^\top g}^4
    }.
\]
The usual sketch-unbiasedness identity alone makes these quantities
difficult to control. 
For the Haar and Gaussian sketches considered here, however, we derive
the required
moments by exploiting
orthogonal invariance together with inverse-moment formulas for the Beta
and chi-square distributions.
This gives \eqref{eq:first-moment} below 
together with \eqref{eq:C-ell-moments}.
The first identity \eqref{eq:first-moment} recovers the normalized full-gradient direction
\(g/\norm{g}^2\) in expectation, while the latter two bounds \eqref{eq:C-ell-moments} control the
quadratic terms in the distance and matrix-smooth function-value
analyses, respectively. The required inverse moments are finite for
\(r>2\), which leads to the standing condition \(r\ge3\).

\begin{proposition}[Moments of the RS--Polyak direction]
\label{prop:inverse-moments}
Fix \(g\in\R^d\setminus\{0\}\). For either sketch,
\begin{equation}
\label{eq:first-moment}
    \E\left[
        \frac{PP^\top g}{\norm{P^\top g}^2}
    \right]
    =\frac{g}{\norm{g}^2}.
\end{equation}
Moreover, 
\begin{equation}
\label{eq:C-ell-moments}
    \E\left[
        \frac{\norm{PP^\top g}^2}{\norm{P^\top g}^4}
    \right]
    \le \frac{C_r}{\norm{g}^2},
    \qquad
    \E\left[
        \frac{(PP^\top g)^\top \Lmat(PP^\top g)}
        {\norm{P^\top g}^4}
    \right]
    \le \frac{\ell_r^{\Lmat}}{\norm{g}^2}.
\end{equation}
\end{proposition}

\subsection{Exact RS--Polyak}
\label{subsubsec:exact-polyak}
We consider the common RS--GD update
\eqref{eq:common-rs-gd-update} with
\hyperref[rule:exact-polyak]{Stepsize rule 3}.

\paragraph{Consequence for exact RS--Polyak.}
Temporarily replace the prefactor \(1/C_r\) in the exact RS--Polyak
update by a generic \(\eta>0\).
Using the inverse-moment identities above, the one-step bound for the
expected squared distance contains the coefficient
    $2\eta-\eta^2C_r$.
Choosing
    $\eta=\frac1{C_r}$
balances the linear and quadratic terms and yields the desired expected
decrease in squared distance. In the function-value analysis, the
quadratic term arising from matrix smoothness is controlled by
\(\ell_r^{\Lmat}\). Combining these estimates yields the convergence rates below. 

\subsubsection{Convex case}

Fix \(x^\star\in X^\star\), and write \(D_0:=\norm{x_0-x^\star}\).

The following estimate follows by expanding the squared distance after one
exact RS--Polyak step. The first-moment identity
\eqref{eq:first-moment} controls the cross term, while the \(C_r\)-bound in
\eqref{eq:C-ell-moments} controls the quadratic term.
\begin{lemma}[One-step distance decrease]
\label{lem:fejer}
Suppose \Cref{ass:smooth,ass:convex} hold, and run exact RS--Polyak.
Then, for every \(k\),
\begin{equation}
\label{eq:fejer-one-step}
    \E\left[\norm{x_{k+1}-x^\star}^2\mid \F_k\right]
    \le
    \norm{x_k-x^\star}^2
    -\frac1{C_r}
    \frac{\Delta(x_k)^2}{\norm{\nabla f(x_k)}^2},
\end{equation}
where the last fraction is interpreted as zero when \(\nabla f(x_k)=0\).
\end{lemma}
Thus, for both Haar and Gaussian sketches, the squared distance
to \(x^\star\) decreases in expectation whenever \(x_k\notin X^\star\).
\Cref{prop:coordinate-instability} rules out an analogue of
this estimate for coordinate sketches with \(r<d\).
We use \eqref{eq:fejer-one-step} in both the convex and strongly
convex analyses below.

\begin{theorem}[Convex rate]
\label{thm:convex}
Suppose \Cref{ass:smooth,ass:convex} hold, and run exact RS--Polyak.
Then, for every \(T\ge1\),
\begin{equation}
\label{eq:convex-rate}
    \min_{0\le k<T}\E[\Delta(x_k)]
    \le
    \frac{C_r\Delta(x_0)+\frac12\ell_r^{\Lmat}D_0^2}{T}.
\end{equation}
\end{theorem}
Under \Cref{ass:bounded-initial-sublevel}, this rate yields
the same matrix-dependent oracle-complexity order as
smoothness-informed RS--GD (see \Cref{cor:convex-oracle}).

\subsubsection{Strongly convex case}
We first note that
\begin{equation}
\label{eq:sc-Cr-ell}
    \mu C_r
    \le
    \ell_r^{\Lmat}
    \le
    C_r\norm{\Lmat}.
\end{equation}
Indeed, matrix smoothness and strong convexity imply
\(\Lmat\succeq\mu I_d\), and hence
\[
    \mu\bigl(1+a_r(d-1)\bigr)
    \le
    \norm{\Lmat}
    +a_r\bigl(\tr(\Lmat)-\norm{\Lmat}\bigr)
    =
    \ell_r^{\Lmat}
    \le
    \norm{\Lmat}\bigl(1+a_r(d-1)\bigr).
\]

\begin{theorem}[Strongly convex rate]
\label{thm:strong-convex}
Suppose \Cref{ass:smooth,ass:strong-convex} hold, and run
exact RS--Polyak. Define
\begin{equation}
\label{eq:q-sc-polyak}
    q_{\rm sc}
    :=
    1-\frac{\mu}{2\ell_r^{\Lmat}}.
\end{equation}
Then, for every \(k\ge0\),
\begin{equation}
\label{eq:sc-polyak-rate}
    \E[\Delta(x_k)]
    \le
    \norm{\Lmat}\norm{x_0-x^\star}^2
    q_{\rm sc}^k.
\end{equation}
\end{theorem}
Similarly, under strong convexity, exact RS--Polyak matches
the matrix-dependent oracle-complexity order of
smoothness-informed RS--GD (see \Cref{cor:sc-oracle}).

\subsubsection{Oracle complexity }
The following two lemmas connect the constants in the RS--Polyak rates
with the sketch-dependent quantities appearing in the oracle complexity
of \(\Lmat\)-known RS--GD.
\begin{lemma}[Comparison of sketch factors]
\label{lem:polyak-rsgd-factor-comparison}
Suppose that the sketch is Haar or Gaussian and that \(3\le r\le d\).
Then
\begin{equation}
\label{eq:ell-nu-comparison}
    \ell_r^{\Lmat}
    \le
    3\nu_r^{\Lmat}\norm{\Lmat}.
\end{equation}
\end{lemma}

\begin{lemma}[Consequences of a bounded initial sublevel set]
\label{lem:initial-gap-Dlev}
Suppose \Cref{ass:smooth,ass:convex,ass:bounded-initial-sublevel} hold.
Then \(\Lmat\succ0\), and
\begin{equation}
\label{eq:initial-gap-Dlev}
    \Delta(x_0)
    \le
    \frac{
        \lambda_{\min}(\Lmat)
    }{2}
    D_{\rm lev}.
\end{equation}
Moreover, for the Haar and Gaussian sketches with \(3\le r\le d\),
\begin{equation}
\label{eq:Cr-lambda-min-ell}
    C_r\lambda_{\min}(\Lmat)
    \le
    \ell_r^{\Lmat}.
\end{equation}
\end{lemma}

With these estimates, \Cref{thm:convex,thm:strong-convex}
yield the following oracle-complexity bounds.
\begin{corollary}[Convex oracle complexity]
\label{cor:convex-oracle}
Suppose \Cref{ass:smooth,ass:convex,ass:bounded-initial-sublevel} hold.
The number of oracle calls needed by exact RS--Polyak to obtain
\[
    \min_{0\le k<T}\E[\Delta(x_k)]
    \le
    \varepsilon
\]
satisfies
\begin{equation}
\label{eq:convex-oracle}
    Q_\varepsilon
    =
    \mathcal{O}\left(
        \frac{
            r\nu_r^{\Lmat}\norm{\Lmat}D_{\rm lev}
        }{\varepsilon}
    \right).
\end{equation}
\end{corollary}

\begin{corollary}[Strongly convex oracle complexity]
\label{cor:sc-oracle}
Under \Cref{ass:smooth,ass:strong-convex}, the number of oracle calls needed by
exact RS--Polyak to obtain
\[
    \E[\Delta(x_k)]
    \le
    \varepsilon
\]
satisfies
\begin{equation}
\label{eq:sc-oracle}
    Q_\varepsilon
    =
    \mathcal{O}\left(
        r\nu_r^{\Lmat}\kappa
        \log
        \frac{1}{\varepsilon}
    \right).
\end{equation}
\end{corollary}
In both cases, exact RS--Polyak matches the oracle-complexity
order of \(\Lmat\)-known RS--GD.

\subsubsection{Beyond expectation: high-probability and almost-sure guarantees}
\label{app:hp-as}
Combining the estimates used in the expectation analysis with
supermartingale arguments yields the following high-probability and
almost-sure guarantees.

\begin{theorem}[Convex high-probability and almost-sure guarantees]
\label{thm:convex-hp-as}
Suppose \Cref{ass:smooth,ass:convex} hold, and run exact RS--Polyak. Then the following statements hold.

\begin{enumerate}
\item[(1)]
\emph{High-probability bound.}
For every \(\delta\in(0,1)\), with probability at least \(1-\delta\),
\[
    \min_{0\le k<T}\Delta(x_k)
    \le
    \frac{
        C_r\Delta(x_0)+\frac12\ell_r^{\Lmat}D_0^2
    }{\delta T}
      \qquad
    \text{for all }T\ge1.
\]

\item[(2)]
\emph{Almost-sure bound.}
Almost surely, there exists a finite random integer \(T_0\) such that
for all integers \(T\ge T_0\),
\[
    \min_{0\le k<T}\Delta(x_k)
    \le
    \frac{
        \left(
            C_r\Delta(x_0)
            +
            \frac12\ell_r^{\Lmat}D_0^2
        \right)
        \log T
    }{T}.
\]
\end{enumerate}
\end{theorem}

\begin{theorem}[Strongly convex high-probability and almost-sure guarantees]
\label{thm:sc-hp-as}
Suppose \Cref{ass:smooth,ass:strong-convex} hold, and run
exact RS--Polyak. Let \(q_{\rm sc}\) be defined by
\eqref{eq:q-sc-polyak}. Then the following statements hold.

\begin{enumerate}

\item[(1)]
\emph{High-probability bound.}
For every \(\delta\in(0,1)\), with probability at least \(1-\delta\),
\[
    \Delta(x_k)
    \le
    \frac{
        \norm{\Lmat}\norm{x_0-x^\star}^2
    }{\delta}
    q_{\rm sc}^k
    \qquad
    \text{for all }k\ge0.
\]

\item[(2)]
\emph{Almost-sure bound.}
For every \(\bar q_{\rm sc}\in(q_{\rm sc},1)\), almost surely there
exists a finite random integer \(K_{\bar q_{\rm sc}}\) such that,
for all integers \(k\ge K_{\bar q_{\rm sc}}\),
\[
    \Delta(x_k)
    \le
    \norm{\Lmat}\norm{x_0-x^\star}^2
    \bar q_{\rm sc}^k.
\]

\end{enumerate}
\end{theorem}

\paragraph{Comparison with the bounds in expectation.}
Under convexity, define
\(A:=C_r\Delta(x_0)+\frac12\ell_r^{\Lmat}D_0^2\). The preceding
expectation bound is
\(\min_{0\le k<T}\E[\Delta(x_k)]\le\frac{A}{T}\). With probability at
least \(1-\delta\),
\(\min_{0\le k<T}\Delta(x_k)\le\frac{A}{\delta T}\) simultaneously for
all \(T\ge1\), so the factor \(1/\delta\) is added. Moreover,
\(\min_{0\le k<T}\Delta(x_k)\le\frac{A\log T}{T}\) eventually almost
surely, retaining \(A\) with an additional factor \(\log T\).

Under strong convexity, the expectation bound is
\(\E[\Delta(x_k)]
\le
\norm{\Lmat}\norm{x_0-x^\star}^2 q_{\rm sc}^k\). With probability at least \(1-\delta\), the same bound holds
simultaneously for all \(k\ge0\) with an additional factor \(1/\delta\),
while replacing \(q_{\rm sc}\) by
\(\bar q_{\rm sc}\in(q_{\rm sc},1)\) yields the corresponding bound
eventually almost surely.

\subsection{Adaptive lower-bound RS--Polyak}
\label{subsec:adaptive-exp-hp}
We now consider the case where only a lower bound on
\(f^\star\) is available.
\paragraph{A stopping-time argument for an inexact target value.}
Hazan and Kakade \citep{hazan2019polyak} study Polyak stepsizes when the
optimal value \(f^\star\) is unavailable and only a lower estimate
\(\tilde f\le f^\star\) is given. A key idea in their analysis is to
distinguish between the case where the current lower estimate can be
tightened while remaining a valid lower bound and the case where it
cannot.
Adapting this argument to the randomized setting introduces a
measurability issue.
Following the argument of Hazan and Kakade, we consider whether
\(\Delta(x_t)<f^\star-\tilde f\) holds at some point during the epoch.
The event that this inequality never holds during the epoch may depend
on future sketches, so the usual conditional expectation estimates
with respect to the sketch cannot be applied unchanged.
We avoid this issue by considering the first time \(\tau\) at which
this inequality holds. Although \(\tau\) itself need not be
\(\F_t\)-measurable, the key point is that the event
\(\{t<\tau\}\) is \(\F_t\)-measurable by the stopping-time property.
This allows us to analyze the randomized epoch without conditioning
on future iterates.

We first analyze a single epoch of \Cref{alg:adaptive-rs-polyak}.
\begin{lemma}[One-epoch truncated expectation]
\label{lem:add-adaptive-one-epoch-truncated}
Fix \(T\ge1\) and a lower bound \(\tilde f\le f^\star\). Let
\((x_t)_{t=0}^T\) be the iterates of a \(T\)-step run starting from \(x_0\)
according to \eqref{eq:adaptive-polyak-trajectory} with \(\tilde f\). Let
\[
    \tau
    :=
    \inf\left\{
        0\le t\le T:
        \Delta(x_t)<f^\star-\tilde f
    \right\},
\]
with the convention \(\tau=T+1\) if the set is empty, and let
\[
    \bar x
    \in
    \argmin_{x\in\{x_0,\ldots,x_T\}} f(x).
\]
This is the same best-iterate selection used to define
\(\bar x_j\) in \Cref{alg:adaptive-rs-polyak}.

Under \Cref{ass:smooth,ass:convex}, define
\[
    R_T^{\rm conv}
    :=
    \frac{
        2C_r\Delta(x_0)
        +
        \ell_r^{\Lmat}\norm{x_0-x^\star}^2
    }{T}.
\]

Under \Cref{ass:smooth,ass:strong-convex}, define
\begin{equation}
\label{eq:q-sc-lb}
    q_{\rm sc}^{\rm lb}
    :=
    1-\frac{\mu}{4\ell_r^{\Lmat}},
    \qquad
    R_T^{\rm sc}
    :=
    \norm{\Lmat}\norm{x_0-x^\star}^2
    \left(q_{\rm sc}^{\rm lb}\right)^T.
\end{equation}

Let \(R_T\) denote \(R_T^{\rm conv}\) or \(R_T^{\rm sc}\) under the
corresponding assumptions above. Then
\begin{equation}
\label{eq:add-one-epoch}
    \E\!\left[
        \mathbf 1_{\{\tau=T+1\}}\Delta(\bar x)
    \right]
    \le
    R_T.
\end{equation}
\end{lemma}

If \(\tau\le T\), the midpoint \((\tilde f+f(\bar x))/2\)
is also a lower bound on \(f^\star\),
and its gap to \(f^\star\) is at most half the
current gap. If \(\tau=T+1\),
\(\mathbb E\!\left[\mathbf 1_{\{\tau=T+1\}}\Delta(\bar x)\right]\)
is bounded by the small quantity \(R_T\). Thus, either case provides the
control needed for the subsequent analysis.

A direct summation of the one-epoch bounds for a single execution 
would yield an \(NR_T\) term in the expected optimality-gap bound.
Instead, we establish a tail bound for the output of a single execution
by focusing on the first epoch satisfying a suitable condition
and using the one-epoch bound in
\Cref{lem:add-adaptive-one-epoch-truncated}.
Applying this tail bound to the parameter-free epoch schedule below
yields an expectation bound without the \(NR_T\) term.
Consequently, the order of the resulting oracle-complexity bounds is that of exact RS--Polyak with only an additional logarithmic factor in \(1/\varepsilon\), as in the lower-bound Polyak method \citep{hazan2019polyak}.

\begin{theorem}[Tail bound for adaptive lower-bound RS--Polyak]
\label{lem:add-adaptive-stage-tail}
Run \Cref{alg:adaptive-rs-polyak} with \(N,T\ge1\) and
\(\tilde f_0\le f^\star\).
Let \(R_T\) denote \(R_T^{\rm conv}\) or \(R_T^{\rm sc}\)
under the corresponding assumptions of
\Cref{lem:add-adaptive-one-epoch-truncated}, and set
\[
    \bar\gamma_N:=\frac{f^\star-\tilde f_0}{2^{N-1}}.
\]
Then, for every \(t\ge\bar\gamma_N\) with \(t>0\),
\begin{equation}
\label{eq:add-adaptive-stage-tail}
    \mathbb P\bigl(\Delta(x_{\rm out})>t\bigr)
    \le
    \min\left\{1,\frac{3R_T}{t}\right\}.
\end{equation}
\end{theorem}

This theorem provides an optimality-gap guarantee
using only an initial lower bound on \(f^\star\).
Importantly, the threshold \(\bar\gamma_N\) decreases geometrically
with \(N\), while the tail bound incurs no multiplicative factor
depending on \(N\).

We next introduce a parameter-free epoch schedule that chooses
\(N\) and \(T\) without smoothness information, and use this
tail bound to derive the resulting oracle-complexity bounds.

\paragraph{Parameter-free epoch schedule.}
For a target accuracy \(\varepsilon>0\), define
\[
    G_0:=f(x_0)-\tilde f_0.
\]
If \(G_0\le\varepsilon\), output \(x_0\). Otherwise, set
\[
    N_\varepsilon
    :=
    \left\lceil
        \log_2\frac{2G_0}{\varepsilon}
    \right\rceil+1
\]
and use the doubling schedule
\[
    T_m:=2^m,
    \qquad
    m=0,1,2,\ldots.
\]
At stage \(m\), run
\Cref{alg:adaptive-rs-polyak}
from the same initial pair \((x_0,\tilde f_0)\), with
\(N=N_\varepsilon\) and \(T=T_m\).
We use i.i.d.\ sketches throughout the schedule.
Let \(x_{\rm best}\) denote a point with the smallest function value
among \(x_0\) and all stage outputs obtained so far.

\begin{corollary}
[Oracle complexity of adaptive lower-bound RS--Polyak
]
\label{cor:add-adaptive-oracle}
Suppose that \(\tilde f_0\le f^\star\), and apply the
parameter-free epoch schedule above.

Under \Cref{ass:smooth,ass:convex,ass:bounded-initial-sublevel}, to obtain
\[
    \E[\Delta(x_{\rm best})]\le\varepsilon,
\]
it suffices to use
\[
    \mathcal{O}\left(
        \frac{
            r\nu_r^{\Lmat}\norm{\Lmat}D_{\rm lev}
        }{\varepsilon}
        \log\frac{1}{\varepsilon}
    \right)
\]
oracle calls.

Under \Cref{ass:smooth,ass:strong-convex}, to obtain the same guarantee,
it suffices to use
\[
    \mathcal{O}\left(
        r\nu_r^{\Lmat}\kappa
        \log^2\frac{1}{\varepsilon}
    \right)
\]
oracle calls.

\end{corollary}

Thus, compared with exact RS--Polyak, which requires the optimal value
\(f^\star\), the lower-bound method attains \(\varepsilon\)-accuracy
using only a lower bound on \(f^\star\), at the cost of the additional
factor \(\log\frac{1}{\varepsilon}\) in the oracle complexity.

The tail bound in \Cref{lem:add-adaptive-stage-tail}
also yields the following high-probability guarantee.
\begin{corollary}
[Adaptive lower-bound RS--Polyak with high probability]
\label{cor:add-adaptive-hp}
Under the assumptions and notation of
\Cref{lem:add-adaptive-stage-tail},
for every \(\delta\in(0,1)\),
\[
    \mathbb P\left(
        \Delta(x_{\rm out})
        \le
        \frac{3R_T}{\delta}
        +
        \bar\gamma_N
    \right)
    \ge
    1-\delta.
\]
\end{corollary}
Unlike the line-search and exact-Polyak settings, the supermartingale
argument used for the adaptive lower-bound method is epochwise and does
not provide a single nonnegative supermartingale over the full procedure. Consequently, the time-uniform high-probability and eventual
almost-sure guarantees obtained above via Ville's inequality do not
follow here by the same argument.

\section{Effect of sketch dimension and distribution on oracle complexity}
\label{sec:sketch-comparison}
\label{subsec:ls-sketch-comparison}

The oracle-complexity bounds in
\Cref{sec:rs-gd-linesearch,sec:rs-polyak} depend on the
sketch dimension and distribution through the factor
\(r\nu_r^{\Lmat}\).
In this section, we minimize this factor over the admissible
sketch dimensions for each distribution and use the resulting
minima to compare distributions and methods.
Proofs for this section are deferred to \Cref{app:sketch-comparison}.

Let \(\nu_{r,\mathrm H}^{\Lmat}\),
\(\nu_{r,\mathrm C}^{\Lmat}\), and
\(\nu_{r,\mathrm G}^{\Lmat}\) denote the smallest admissible
values of \(\nu_r^{\Lmat}\) in
\Cref{ass:ls-sketch-moments} for the Haar, coordinate,
and Gaussian sketches, respectively.

\paragraph{Line-search methods.}
For line-search RS--GD, we consider \(1\le r\le d\).

\begin{proposition}[Optimal sketch dimension for line search]
\label{prop:ls-sketch-optimal-r}
Let \(d\ge2\). Then
\begin{equation}
\label{eq:ls-optimized-sketch-factors}
\begin{aligned}
    \min_{1\le r\le d}r\nu_{r,\mathrm H}^{\Lmat}
    &=
    \frac{d(\rho+2)}{d+2},
    \\
    \min_{1\le r\le d}r\nu_{r,\mathrm C}^{\Lmat}
    &=
    \frac{d\norm{\diag(\Lmat)}}{\norm{\Lmat}},
    \\
    \min_{1\le r\le d}r\nu_{r,\mathrm G}^{\Lmat}
    &=
    \rho+2.
\end{aligned}
\end{equation}
In all three cases, the minimum is attained at \(r=1\).
\end{proposition}

For each sketch distribution, this proposition identifies the subspace
dimension that is optimal in terms of oracle complexity in our bounds and the corresponding
oracle factor.
The corresponding factor for full GD is \(d\).
Thus, even in the worst case, the oracle factor for RS--GD with
\(r=1\) is of the same order as that for full GD.
For favorable instances, it can be smaller by a factor of order \(d\).

\begin{proposition}[Comparison of the sketch factors]
\label{prop:ls-optimized-sketch-comparison}
The Haar and Gaussian factors satisfy
\begin{equation}
\label{eq:ls-haar-gaussian-comparison}
    \nu_{1,\mathrm G}^{\Lmat}
    =
    \left(1+\frac2d\right)
    \nu_{1,\mathrm H}^{\Lmat}.
\end{equation}
Moreover, the Haar and coordinate factors satisfy
\begin{equation}
\label{eq:ls-haar-coordinate-comparison}
    \nu_{1,\mathrm H}^{\Lmat}
    <
    3\nu_{1,\mathrm C}^{\Lmat}.
\end{equation}
On the other hand, for
\[
    \Lmat=e_1e_1^\top,
\]
the two factors satisfy
\begin{equation}
\label{eq:ls-haar-coordinate-separation}
    \nu_{1,\mathrm H}^{\Lmat}
    =
    \frac{3}{d+2}
    \nu_{1,\mathrm C}^{\Lmat}.
\end{equation}
\end{proposition}

Thus the Haar factor is always smaller than the Gaussian
factor, although the two are nearly identical for large \(d\). Compared with
coordinate, Haar is never worse by a factor of \(3\), while it can be better
by a factor of roughly \(1/d\).

\paragraph{Comparison with importance-sampled RCD.}
For both the Haar and Gaussian sketches, the optimal choice \(r=1\) satisfies
\[
    r\nu_r^{\Lmat}\norm{\Lmat}
    \le
    3\tr(\Lmat).
\]
Hence, the line-search bounds in \Cref{tab:baseline-comparison} reduce to
\[
    \mathcal{O}\!\left(
        \frac{\tr(\Lmat)D_{\rm lev}}{\varepsilon}
    \right)
    \quad\text{and}\quad
    \mathcal{O}\!\left(
        \frac{\tr(\Lmat)}{\mu}
        \log\frac{1}{\varepsilon}
    \right)
\]
under convexity and strong convexity, respectively.
Since \(D_{\rm lev}\le R_N^2(x_0)\), where \(R_N(x_0)\) is defined in
\Cref{sec:baseline-comparison-details}, 
these bounds yield the
importance-sampled RCD rates of \citet{nesterov2012} reported in
\Cref{tab:baseline-comparison}. In contrast, importance-sampled RCD requires
knowledge of the coordinate-wise smoothness constants \(L_i=\Lmat_{ii}\) to
define its coordinate-sampling distribution, whereas the proposed RS--GD
methods with Haar or Gaussian sketches attain these rates without any
knowledge of the smoothness parameters.

\paragraph{Polyak methods.}

For RS--Polyak, we consider \(3\le r\le d\).

\begin{proposition}[Optimal sketch dimension for RS--Polyak]
\label{prop:polyak-sketch-optimal-r}
For the Haar and Gaussian sketches,
\begin{equation}
\label{eq:polyak-r3-optimal}
    \min_{3\le r\le d}
    r\nu_{r,\mathrm H}^{\Lmat}
    =
    3\nu_{3,\mathrm H}^{\Lmat},
    \qquad
    \min_{3\le r\le d}
    r\nu_{r,\mathrm G}^{\Lmat}
    =
    3\nu_{3,\mathrm G}^{\Lmat}.
\end{equation}
Moreover, for
\(\mathrm S\in\{\mathrm H,\mathrm G\}\),
\begin{equation}
\label{eq:polyak-r3-vs-r1}
    \nu_{1,\mathrm S}^{\Lmat}
    \le
    3\nu_{3,\mathrm S}^{\Lmat}
    \le
    \frac53\nu_{1,\mathrm S}^{\Lmat}.
\end{equation}
Finally,
\begin{equation}
\label{eq:polyak-r3-haar-gaussian}
    3\nu_{3,\mathrm H}^{\Lmat}
    \le
    3\nu_{3,\mathrm G}^{\Lmat}
    \le
    \left(1+\frac4d\right)
    3\nu_{3,\mathrm H}^{\Lmat}.
\end{equation}
\end{proposition}

The choice \(r=3\) minimizes the RS--Polyak oracle-complexity factor in our bounds, while its oracle factor remains within a constant factor of 
the optimal \(r=1\) line-search factor.
It follows, for example, that the comparison with importance-sampled
RCD is preserved up to constants for exact RS--Polyak.
The Haar factor is smaller than the Gaussian factor, although
the two are nearly identical for large \(d\).

\section{Numerical experiments}
\label{sec:numerical-experiments}

We evaluate the proposed methods on quadratic objectives and regularized
logistic regression. 
Following \Cref{subsec:oracle-model}, we count $r$ oracle calls
for each projected gradient and $d$ for each full gradient.
All curves are averaged over three random seeds.

\paragraph{Quadratic objectives.}
We consider $f(x)=\tfrac12 x^\top\Lmat x$ with $d=1000$ and four matrices:
\[
\begin{aligned}
\Lmat_{\mathrm{c,diag}}
&=\operatorname{diag}\left(1,\frac{1}{d-2}I_{d-2},0\right),
\\
\Lmat_{\mathrm{c,dense}}
&=\frac{1}{d-2}\left(I_d-\frac{\mathbf{1}\mathbf{1}^\top}{d}\right)
  +\frac{d-3}{d(d-2)}ss^\top,
\\
\Lmat_{\mathrm{sc,diag}}
&=\operatorname{diag}\left(1,\frac{1}{d-1}I_{d-1}\right),
\\
\Lmat_{\mathrm{sc,dense}}
&=\frac{1}{d-1}I_d
  +\frac{d-2}{d(d-1)}\mathbf{1}\mathbf{1}^\top,
\end{aligned}
\]
where $\mathbf{1}=(1,\ldots,1)^\top$ and
$s=(1,-1,\ldots,1,-1)^\top$.
The two convex matrices have the same eigenvalues $1$,
$1/(d-2)$ (with multiplicity $d-2$), and $0$.%
\footnote{Although the general convex oracle-complexity results
assume bounded initial sublevel sets for simplicity, the two
convex quadratic instances considered here have unbounded initial
sublevel sets. Nevertheless,
exact line-search
minimizers exist, and 
$D_{\rm lev}=2(d-2)f(x_0)<\infty$. Moreover,
$C_r \Delta(x_0)\le \ell_r^{\Lmat}D_{\rm lev}/2$
for Haar and Gaussian sketches with $r\ge3$.
Thus, the same convex oracle-complexity bounds hold for
exact line-search RS--GD and exact RS--Polyak on these instances.
The bound for smoothness-informed RS--GD also holds,
since the proof of \Cref{thm:fixed-reject-convex} uses the
boundedness of the initial sublevel set only to ensure
$D_{\rm lev}<\infty$.}
The two strongly
convex matrices have the same eigenvalues $1$ and $1/(d-1)$
(with multiplicity $d-1$).

All four matrices satisfy $\|\Lmat\|=1$ and $\tr(\Lmat)=2$.
Consequently, by \Cref{prop:ls-sketch-optimal-r}, the
oracle-complexity factors for Haar and Gaussian sketches
with $r=1$ are, for all four instances,
\[
\nu_{1,\mathrm H}^{\Lmat}=\frac{4d}{d+2},
\qquad
\nu_{1,\mathrm G}^{\Lmat}=4,
\]
whereas the coordinate-sketch factor is
\[
\nu_{1,\mathrm C}^{\Lmat}=
\begin{cases}
d, & \text{diagonal instances},\\
2, & \text{dense instances}.
\end{cases}
\]
These factors are compared with $d$ for full-gradient methods.

We compare exact line-search RS--GD with $r=1$ using Haar, coordinate,
and Gaussian sketches with the corresponding smoothness-informed RS--GD, importance-sampled RCD, and full-gradient exact
line search. Exact line search is computed analytically.
For the smoothness-informed RS--GD baselines, we use
stepsize rules attaining the corresponding oracle-complexity orders
in \Cref{tab:baseline-comparison}.
We also compare exact RS--Polyak with $r=3$ against full-gradient Polyak.
Both methods use the optimal value $f^\star=0$.
Consistent with the theory, we report the best gap so far for both methods.

\begin{figure}[!htbp]
  \centering
  \includegraphics[width=\linewidth]{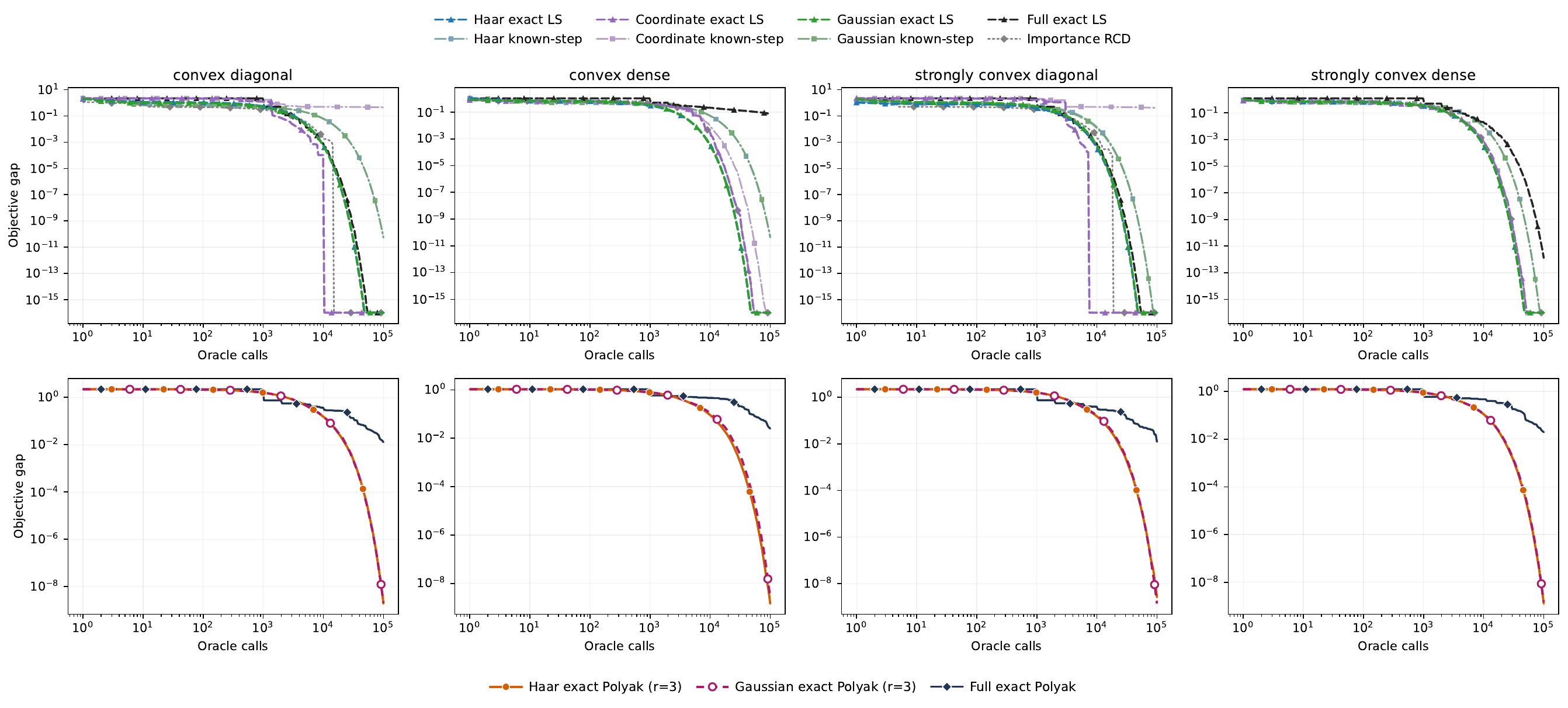}
  \caption{Convex and strongly convex diagonal and dense quadratics
  ($d=1000$).
  Columns correspond to convex diagonal, convex dense,
  strongly convex diagonal, and strongly convex dense instances.
  The upper panels compare exact line-search and smoothness-informed RS--GD (both with $r=1$), importance-sampled RCD, and full-gradient exact line search.
  The lower panels compare exact RS--Polyak ($r=3$) with full-gradient Polyak.}
  \label{fig:numerical-quadratic}
\end{figure}

As shown in \Cref{fig:numerical-quadratic}, exact line-search RS--GD
performs well across all four instances.
For smoothness-informed RS--GD, coordinate sketches are competitive
with Haar and Gaussian sketches on the dense instances but yield
much slower convergence on the diagonal instances, consistent with
the increase in $\nu_{1,\mathrm C}^{\Lmat}$ from $2$ to $d$.
With exact line search, coordinate sketches are likewise competitive
on the dense instances and even achieve the fastest convergence
on the diagonal instances.
The latter result reflects the special structure of the diagonal
quadratics considered here. If $\Lmat_{ii}>0$, exact line search sets the $i$th coordinate
to zero the first time it is selected, and it remains zero thereafter.
Thus, the expected objective gap contracts by a factor of $1-1/d$
per iteration in both the convex and strongly convex cases.
For both Haar and Gaussian sketches, exact RS--Polyak with $r=3$
achieves a smaller mean final objective gap than full-gradient
Polyak on all four instances.

\paragraph{Regularized logistic regression.}
Given binary classification data $\{(a_i,y_i)\}_{i=1}^n$,
where $a_i\in\R^d$ and $y_i\in\{-1,+1\}$, we consider
\[
f(x)=\frac1n\sum_{i=1}^n
\log\!\left(1+\exp(-y_i a_i^\top x)\right)
+\frac{\mu}{2}\|x\|_2^2,
\qquad \mu>0.
\]
The objective is $\mu$-strongly convex.
For the smoothness matrix, we use
\[
\Lmat=\frac{1}{4n}A^\top A+\mu I_d,
\]
where $A\in\R^{n\times d}$ is the data matrix with
$i$th row $a_i^\top$.

We use the datasets
\texttt{colon-cancer}~\citep{alon1999colon},
\texttt{hiva\_agnostic}~\citep{guyon2007agnostic},
\texttt{bioresponse}~\citep{hamner2012bioresponse},
\texttt{DLBCL}~\citep{shipp2002dlbcl},
\texttt{leukemia}~\citep{golub1999leukemia}, and
\texttt{duke} (duke breast-cancer)~\citep{west2001duke}.%
\footnote{The datasets \texttt{hiva\_agnostic},
\texttt{bioresponse}, and \texttt{DLBCL} were obtained from
OpenML~\citep{vanschoren2013openml} with dataset IDs 1039,
46912, and 45088, respectively.
The remaining datasets were obtained from the LIBSVM
binary-classification dataset page~\citep{chang2011libsvm}.}
For each dataset, we set $\mu=1/n$.
Each seed uses the same Gaussian initialization $x_0\sim N(0,I_d)$
across methods.
We report $f(x)-f_{\rm ref}$, where $f_{\rm ref}$ is computed
by L-BFGS-B~\citep{byrd1995limited,zhu1997algorithm}.
Two-way Armijo uses $c=\tau=1/2$.
To account for the scaling of the sketch matrices, we use
initial trial stepsizes of $1/d$ for sketches with $r=1$
and $1$ for the full-gradient method.
Each subsequent line search starts from the
previously accepted stepsize.
For numerical stability, we allow a small floating-point
tolerance in the Armijo condition.

\begin{table}[!htbp]
  \centering
  \caption{Dataset sizes $(n,d)$ and oracle-complexity factors
for Haar, Gaussian, and coordinate sketches with $r=1$.}
  \label{tab:numerical-logreg-datasets}
  \small
  \setlength{\tabcolsep}{5pt}
  \begin{tabular}{lrrrrr}
    \toprule
    Dataset & $n$ & $d$ &
    $\nu_{1,\mathrm H}^{\Lmat}$ &
    $\nu_{1,\mathrm G}^{\Lmat}$ &
    $\nu_{1,\mathrm C}^{\Lmat}$ \\
    \midrule
    \texttt{colon-cancer} & 62 & 2000 & 8.73 & 8.74 & 6.74 \\
    \texttt{hiva\_agnostic} & 4229 & 1617 & 5.27 & 5.28 & 31.63 \\
    \texttt{bioresponse} & 3751 & 1776 & 4.37 & 4.37 & 30.13 \\
    \texttt{DLBCL} & 77 & 5469 & 3.14 & 3.14 & 102.07 \\
    \texttt{leukemia} & 38 & 7129 & 6.53 & 6.53 & 7.90 \\
    \texttt{duke} & 44 & 7129 & 5.02 & 5.02 & 3.02 \\
    \bottomrule
  \end{tabular}
\end{table}

\begin{figure}[!htbp]
  \centering
  \includegraphics[width=\linewidth]{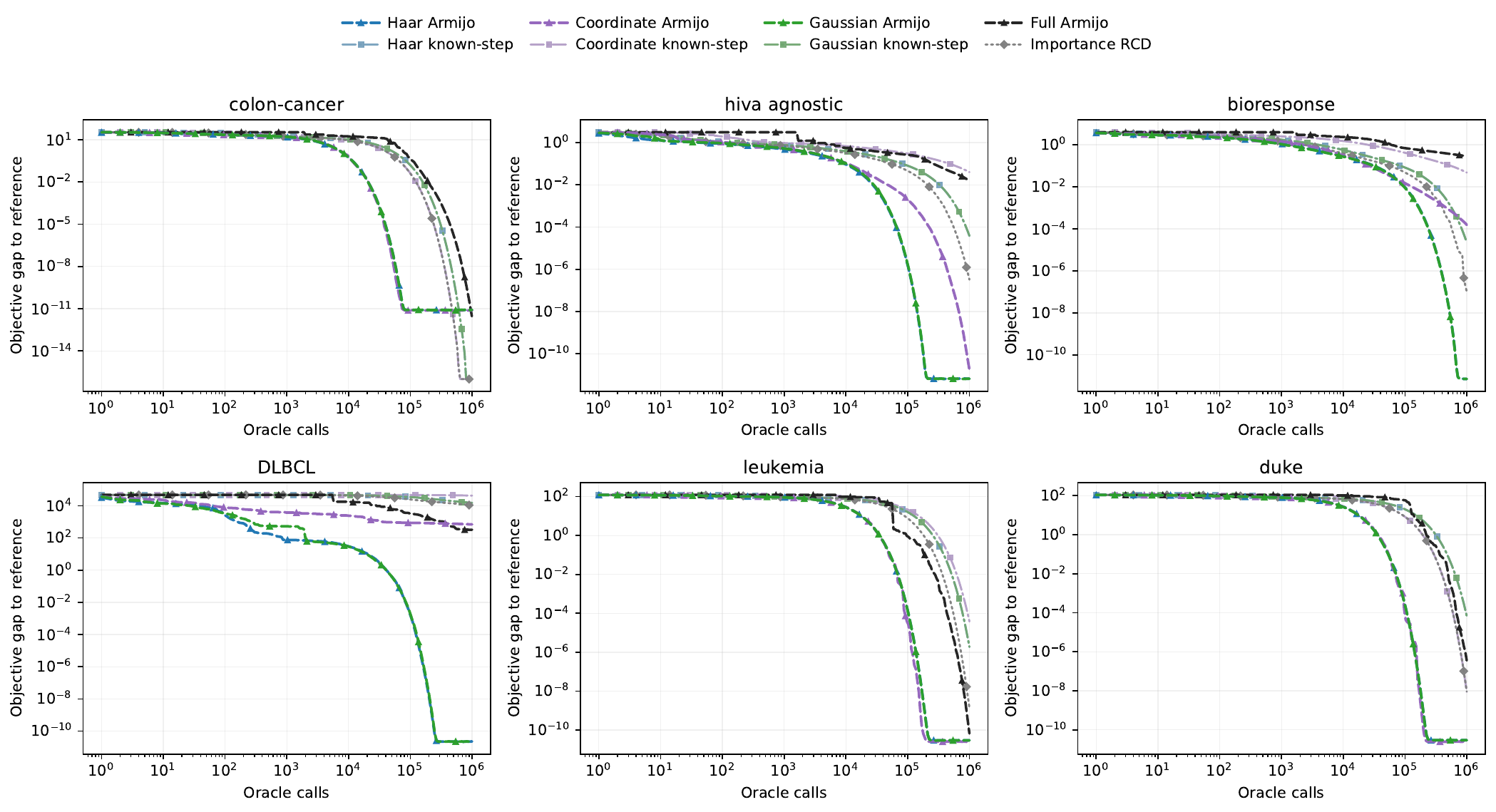}
  \caption{Regularized logistic regression on six datasets.
We compare Armijo RS--GD with $r=1$ using Haar, coordinate, and
Gaussian sketches against the corresponding smoothness-informed
RS--GD baselines, importance-sampled RCD, and full-gradient Armijo.}
  \label{fig:numerical-logreg-armijo}
\end{figure}

\begin{figure}[!htbp]
  \centering
  \includegraphics[width=\linewidth]{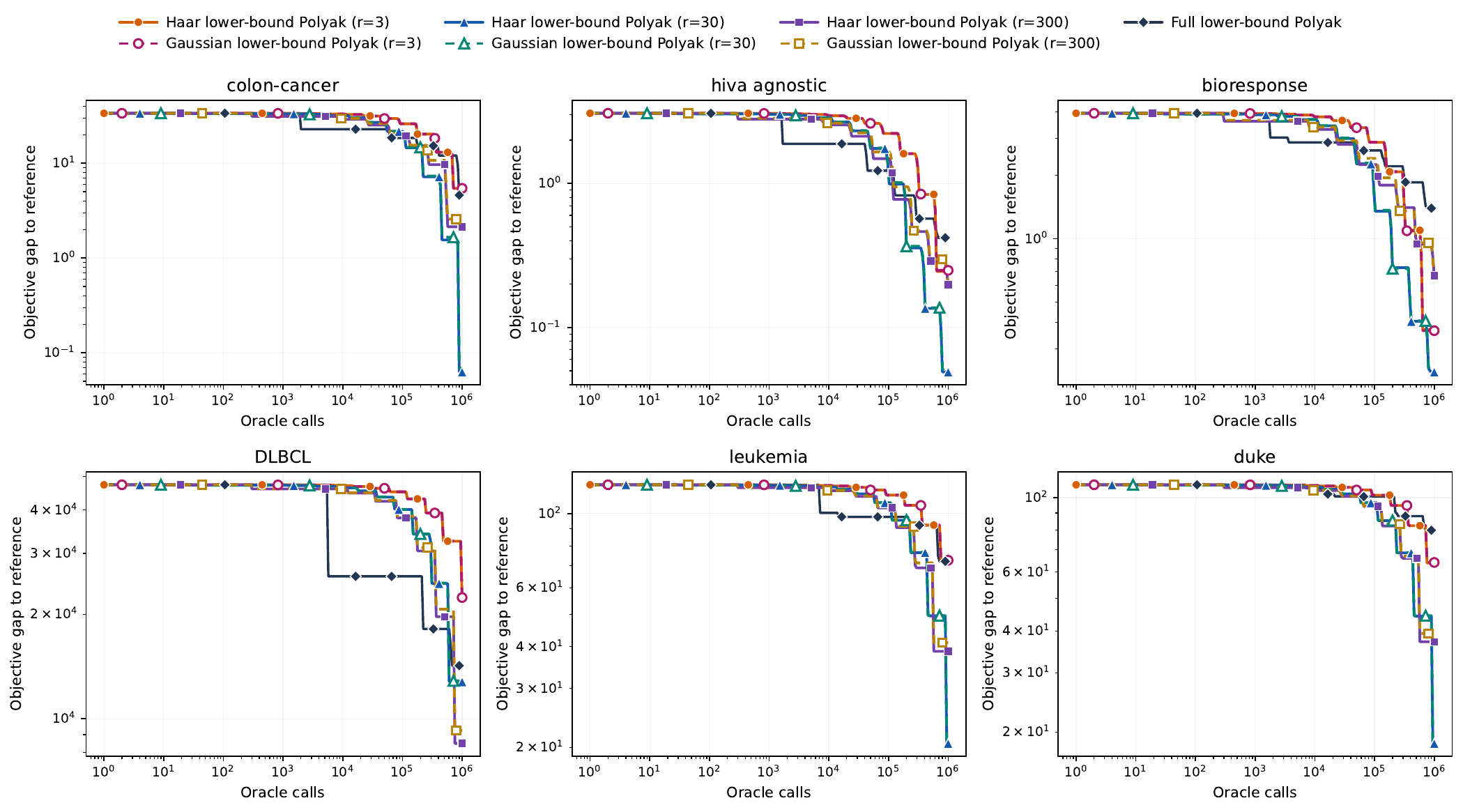}
  \caption{Lower-bound Polyak on six logistic regression datasets.
We compare lower-bound RS--Polyak using Haar and Gaussian sketches
with $r=3,30,300$ against full-gradient lower-bound Polyak.
Each curve shows the best objective gap observed up to each
oracle budget, averaged over three seeds.}
  \label{fig:numerical-polyak-ranks}
\end{figure}

As shown in \Cref{fig:numerical-logreg-armijo}, Armijo RS--GD generally performs well across the six datasets
without requiring smoothness information.
The relative performance of the three variants is consistent with
the sketch-dependent factors in \Cref{tab:numerical-logreg-datasets}.
On \texttt{colon-cancer}, \texttt{leukemia}, and \texttt{duke},
the three factors are relatively close, and the three variants
exhibit similar convergence behavior.
On \texttt{hiva\_agnostic}, \texttt{bioresponse}, and \texttt{DLBCL},
Haar and Gaussian sketches have substantially smaller factors
than coordinate sketches and yield faster convergence.
On all six datasets, the factors for all three sketch distributions
are far below the full-gradient factor $d$, indicating that
$\nu_1^{\Lmat}$ can also be small in logistic-regression problems
with real data.

We next compare lower-bound RS--Polyak with full-gradient
lower-bound Polyak.
The full-gradient
baseline can also be viewed as lower-bound RS--Polyak with
a Haar sketch of dimension $r=d$.
For both Haar and Gaussian sketches, we consider $r=3$, which
minimizes the theoretical oracle-complexity factor by
\Cref{prop:polyak-sketch-optimal-r}, as well as larger sketch
dimensions $r=30$ and $300$.
All methods use the same initial points, random seeds, and oracle
budget.
They also follow the parameter-free epoch
schedule in \Cref{subsec:adaptive-exp-hp} with
$\tilde f_0=0$ and $\varepsilon=10^{-6}$.
For each run and each oracle budget, we take the smallest value of
$f(x)-f_{\rm ref}$ observed so far, including iterates from unfinished
epochs or stages. We then average these values over the three seeds.

Although $r=3$ minimizes the theoretical oracle-complexity factor,
\Cref{fig:numerical-polyak-ranks} shows that $r=30$ yields a
smaller mean final objective gap than $r=3$ on all six datasets
for both Haar and Gaussian sketches.
With $r=30$, both variants also outperform the full-gradient
baseline on all six datasets.

\section{Conclusion}
\label{sec:conclusion}

We established convergence guarantees for randomized
subspace gradient descent with line search and Polyak-type
stepsizes under convexity and strong convexity.
Both approaches exploit the structure of the smoothness
matrix without requiring smoothness information.

An interesting direction for future work is to develop
accelerated randomized subspace methods that exploit
the structure of the smoothness matrix without requiring
smoothness information.

\section*{AI Usage}
The authors used ChatGPT to assist with conducting literature
searches, exploring and refining mathematical arguments,
designing and implementing numerical experiments, and drafting
and revising the manuscript.
The authors verified the mathematical arguments,
experimental results, and references and take responsibility for the paper as a whole.

\section*{Acknowledgments}
This work was partially supported by JSPS Grant-in-Aid for Scientific Research(B) JP23K28041 and JST CREST Grant Number JPMJCR26Q2.

\bibliographystyle{plainnat}
\bibliography{references}

\appendix
\crefalias{section}{appendix}

\section{Details for the baseline comparison}
\label{sec:baseline-comparison-details}

The notations used in \Cref{tab:baseline-comparison} are listed below.
\[
B_0:=\norm{\Lmat}\norm{x_0-x^\star}^2,
\qquad
\kappa:=\frac{\norm{\Lmat}}{\mu}.
\]

Details for the symbols
\(\dagger,\triangle,\S,\diamond,\star,\) and \(\ddagger\)
in \Cref{tab:baseline-comparison} are given below.

\(\dagger\):
The displayed full-gradient bounds are obtained by specializing the
corresponding RS bounds to \(r=d\).
For exact-LS GD, the displayed strongly convex rate agrees with the
classical bound of \citet{luenberger2008}, while
\citet{deklerk2017exact} give the tighter rate, with contraction factor
\(\bigl((\kappa-1)/(\kappa+1)\bigr)^2\).

\(\triangle\):
A similar Armijo rule was already used by
\citet{nemirovski1999optimization}.
Both displayed bounds follow from \citet{fridovichkeil2019}.

\(\S\): The displayed \(Q_\varepsilon\) bounds are obtained from the
iteration-complexity guarantees for the exact-line-search case \(RP_0\)
of Random Pursuit. For Haar \(r=1\), Exact-LS RS--GD can produce the same
iterates as \(RP_0\), so these iteration guarantees apply. Since each such
RS--GD iteration uses one scalar directional-derivative query, they give
the \(Q_\varepsilon\) bounds reported in the table.
For the convex bound, \(R\) is such that
\(
    \|x-x^\star\|<R
    \qquad
    \text{for all }x\text{ with }f(x)\le f(x_0),
\)
for a fixed \(x^\star\in X^\star\); hence \(D_{\rm lev}\le R^2\).

\(\diamond\):
A similar random-direction Armijo scheme with forward tracking is analyzed by
\citet{fridovichkeil2022aels}; in their notation, the exact-directional-derivative case corresponds to \(\sigma=0\) and yields the displayed bound.
Their uniformly random unit direction is the same as the Haar \(r=1\) direction.

\(\star\): 
We use the scalar-coordinate Euclidean specialization of
\citet{nesterov2012}. Here \(L_i>0\) denotes the coordinate-wise smoothness constant. Under \(\Lmat\)-smoothness, we take
\(L_i=\Lmat_{ii}\), so that the importance sampling, with \(p_i\) denoting
the probability of selecting coordinate \(i\), becomes
\(
    p_i=\frac{L_i}{\sum_j L_j}
       =\frac{\Lmat_{ii}}{\tr(\Lmat)},
\)
consistent with the importance-sampling choice in \citet{hanzely2018sega}.
We denote by
\[
    R_N(x_0)
    :=
    \max_{\{x:\,f(x)\le f(x_0)\}}
    \max_{x^\star\in X^\star}
    \|x-x^\star\|_2
\]
the quantity denoted by \(R_0(x_0)\) in \citet{nesterov2012}.
Moreover, \(D_{\rm lev}\le R_N^2(x_0)\).

\(\ddagger\): for RS--GD, the convex bound is given by
\Cref{thm:fixed-reject-convex}, while the strongly convex bound follows
from the \(\Lmat\)-known RS--GD result of \citet{omiya2026rsnag}.

\section{Proofs of preliminary results}
\label{app:preliminaries}
\subsection{\texorpdfstring{Proof of \Cref{lem:standard-ineq}}{Proof of the standard inequalities lemma}}
\begin{proof}
Since \(x^\star\in X^\star\) and \(f\) is differentiable,
\(\nabla f(x^\star)=0\). Thus, \eqref{eq:matrix-smooth} with
\(x=x^\star\) and \(y=x\), together with
\(\Lmat\preceq\norm{\Lmat}I_d\), yields
\eqref{eq:upper-distance}.

Next, applying \eqref{eq:matrix-smooth} with
\[
    y=x-\frac1{\norm{\Lmat}}\nabla f(x)
\]
and again using \(\Lmat\preceq\norm{\Lmat}I_d\), we obtain
\[
    f^\star
    \le
    f(y)
    \le
    f(x)-\frac1{2\norm{\Lmat}}\norm{\nabla f(x)}^2,
\]
which proves \eqref{eq:self-bounding}.

Suppose now that \Cref{ass:strong-convex} holds.
Applying \eqref{eq:strong-convexity} with
\((x,y)=(x^\star,x)\) gives the first inequality in
\eqref{eq:sc-distance-pl}. Applying the same inequality with
\((x,y)=(x,x^\star)\) gives
\[
    \Delta(x)
    \le
    \ip{\nabla f(x)}{x-x^\star}
    -\frac\mu2\norm{x-x^\star}^2
    \le
    \frac1{2\mu}\norm{\nabla f(x)}^2,
\]
where the last inequality follows by completing the square. This proves
the second inequality in \eqref{eq:sc-distance-pl}.
\end{proof}

\section{Proofs for randomized subspace gradient descent with line-search}
\label{app:line-search}

\subsection{Proof of \Cref{lem:exact-ls-expected-decrease}}

\begin{proof}
Set
\[
    \eta
    :=
    \frac{1}{\nu_r^{\Lmat}\norm{\Lmat}}.
\]
Since exact line search is no worse than the fixed candidate \(\eta\),
matrix smoothness gives
\[
\begin{aligned}
    f(x_{k+1})
    &\le
    f(x_k-\eta M_kg_k)
    \\
    &\le
    f(x_k)
    -
    \eta g_k^\top M_kg_k
    +
    \frac{\eta^2}{2}
    g_k^\top M_k\Lmat M_kg_k.
\end{aligned}
\]
Taking conditional expectation and using
\Cref{ass:ls-sketch-moments}, we obtain
\[
\begin{aligned}
    \E\left[
        f(x_{k+1})
        \mid
        \F_k
    \right]
    &\le
    f(x_k)
    -
    \eta\norm{g_k}^2
    +
    \frac{\eta^2}{2}
    \nu_r^{\Lmat}\norm{\Lmat}\norm{g_k}^2
    \\
    &=
    f(x_k)
    -
    \frac{
        \norm{g_k}^2
    }{
        2\nu_r^{\Lmat}\norm{\Lmat}
    }.
\end{aligned}
\]
\end{proof}

\subsection{Proof of \Cref{thm:exact-ls-convex}}

\begin{proof}
If \(\Delta_0=0\), then \(x_0\in X^\star\). Since \(\alpha=0\) is feasible,
exact line-search gives \(f(x_{k+1})\le f(x_k)\) for every \(k\). Hence
\(f(x_k)=f^\star\) for all \(k\), and the claim is trivial. Thus assume
\(\Delta_0>0\). Then \(D_{\rm lev}>0\), because \(x_0\) belongs to the initial
level set.
By \Cref{lem:exact-ls-expected-decrease},
\begin{equation}
\label{eq:exact-ls-convex-one-step}
    \E[\Delta_{k+1}\mid\F_k]
    \le
    \Delta_k
    -
    \frac{
        \norm{g_k}^2
    }{
        2\nu_r^{\Lmat}\norm{\Lmat}
    }.
\end{equation}
Exact line-search also implies pathwise monotonicity:
\[
    f(x_{k+1})\le f(x_k),
\]
since \(\alpha=0\) is feasible. Hence \(f(x_k)\le f(x_0)\) for all \(k\), and
by definition of \(D_{\rm lev}\),
\[
    \operatorname{dist}(x_k,X^\star)^2\le D_{\rm lev} .
\]
Since \(f\) is convex, for every \(x^\star\in X^\star\),
\[
    \Delta_k
    =
    f(x_k)-f(x^\star)
    \le
    \ip{\nabla f(x_k)}{x_k-x^\star}
    \le
    \norm{\nabla f(x_k)}\norm{x_k-x^\star}.
\]
Taking the infimum over \(x^\star\in X^\star\) and using
\(\operatorname{dist}(x_k,X^\star)^2\le D_{\rm lev}\), we obtain
\[
    \Delta_k
    \le
    \norm{\nabla f(x_k)}
    \operatorname{dist}(x_k,X^\star)
    \le
    \norm{\nabla f(x_k)}\sqrt{D_{\rm lev}}.
\]
Thus, since \(D_{\rm lev}>0\),
\[
    \norm{\nabla f(x_k)}^2
    \ge
    \frac{\Delta_k^2}{D_{\rm lev}} .
\]
Therefore,
\[
    \E[\Delta_{k+1}\mid\F_k]
    \le
    \Delta_k
    -
    \frac{1}{2\nu_r^{\Lmat}\norm{\Lmat}D_{\rm lev}}\Delta_k^2 .
\]
Taking total expectation and using Jensen's inequality, with
\(m_k:=\E[\Delta_k]\), we get
\[
    m_{k+1}
    \le
    m_k
    -
    \frac1{2\nu_r^{\Lmat}\norm{\Lmat}D_{\rm lev}}m_k^2 .
\]
Set
\[
    a
    :=
    \frac1{
        2\nu_r^{\Lmat}\norm{\Lmat}D_{\rm lev}
    }>0.
\]
If \(m_k=0\) for some \(0\le k\le N\), then the recursion and
\(m_j\ge0\) imply \(m_j=0\) for all \(j\ge k\), so the desired bound is
immediate. Thus, suppose that
\[
    m_k>0
    \qquad
    \text{for all }0\le k\le N.
\]
For every \(0\le k\le N-1\), the recursion gives
\[
    m_{k+1}
    \le
    m_k(1-am_k).
\]
Since \(m_k>0\) and \(m_{k+1}>0\), we have
\[
    0<1-am_k\le1.
\]
Hence
\[
\begin{aligned}
    \frac1{m_{k+1}}
    &\ge
    \frac1{m_k(1-am_k)}
    =
    \frac1{m_k}
    +
    \frac{a}{1-am_k}
    \ge
    \frac1{m_k}+a.
\end{aligned}
\]
Summing from \(k=0\) to \(N-1\), we obtain
\[
    \frac1{m_N}
    \ge
    \frac1{m_0}+aN.
\]
Therefore, since \(m_0=\Delta_0\),
\[
    m_N
    \le
    \frac{1}{
        \Delta_0^{-1}
        +
        \dfrac{N}{
            2\nu_r^{\Lmat}\norm{\Lmat}D_{\rm lev}
        }
    }.
\]
The result follows.
\end{proof}

\subsection{Proof of \Cref{thm:exact-ls-sc}}

\begin{proof}
By \Cref{lem:exact-ls-expected-decrease},
\begin{equation}
\label{eq:exact-ls-sc-one-step}
    \E[\Delta_{k+1}\mid\F_k]
    \le
    \Delta_k
    -
    \frac{
        \norm{g_k}^2
    }{
        2\nu_r^{\Lmat}\norm{\Lmat}
    }.
\end{equation}
By the PL inequality in \eqref{eq:sc-distance-pl},
\[
    \norm{g_k}^2
    \ge
    2\mu\Delta_k.
\]
Substituting this into \eqref{eq:exact-ls-sc-one-step} gives
\[
\begin{aligned}
    \E[\Delta_{k+1}\mid\F_k]
    &\le
    \Delta_k
    -
    \frac{
        \mu
    }{
        \nu_r^{\Lmat}\norm{\Lmat}
    }
    \Delta_k
    \\
    &=
    \left(
        1-
        \frac{
            \mu
        }{
            \nu_r^{\Lmat}\norm{\Lmat}
        }
    \right)
    \Delta_k.
\end{aligned}
\]

We next verify that the coefficient on the right-hand side is a valid
contraction factor. Combining matrix smoothness and strong convexity gives,
for every \(x,y\in\R^d\),
\[
    \mu\norm{y-x}^2
    \le
    (y-x)^\top\Lmat(y-x).
\]
Hence
\[
    \Lmat\succeq\mu I_d.
\]
Therefore, for every \(v\in\R^d\),
\[
\begin{aligned}
    \nu_r^{\Lmat}\norm{\Lmat}\norm{v}^2
    &\ge
    \E\left[
        v^\top M\Lmat Mv
    \right]
    \ge
    \mu\E\left[
        \norm{Mv}^2
    \right]
    \ge
    \mu\norm{\E[M]v}^2
    =
    \mu\norm{v}^2,
\end{aligned}
\]
where the third inequality follows from Jensen's inequality, and the last
equality uses \(\E[M]=I_d\). Thus
\[
    \nu_r^{\Lmat}\norm{\Lmat}\ge\mu,
\]
and consequently
\[
    0
    \le
    1-
    \frac{\mu}{\nu_r^{\Lmat}\norm{\Lmat}}
    <
    1.
\]

Taking total expectation in the one-step contraction and iterating yields
\[
    \E[\Delta_N]
    \le
    \left(
        1-
        \frac{\mu}{\nu_r^{\Lmat}\norm{\Lmat}}
    \right)^N
    \Delta_0,
\]
which is \eqref{eq:exact-ls-sc-rate-explicit}.
\end{proof}

\subsection{Proof of \Cref{lem:armijo-acceptance-set}}

\begin{proof}
Since \(\phi\) is convex on \([0,\infty)\), its sublevel
set \(\mathcal A\) is a convex set of \(\mathbb{R}\), hence an interval.
Moreover,
\[
    \phi(0)=0,
\]
and
\[
    \phi'(0)
    =
    -\ip{\nabla f(x)}{Mg}+ca
    =
    -(1-c)a<0 .
\]
Thus all sufficiently small positive \(\alpha\) are accepted, and so
\(\mathcal A\) contains a right neighborhood of \(0\).

Next, if \(\alpha\in\mathcal A\), then
\[
    f^\star
    \le
    f(x-\alpha Mg)
    \le
    f(x)-c\alpha a .
\]
Therefore
\[
    \alpha
    \le
    \frac{f(x)-f^\star}{c\,a}.
\]
Thus \(\mathcal A\) is bounded above. Since  \(\phi\)
is continuous, \(\mathcal A\) is closed. Therefore
\[
    \mathcal A=[0,A]
\]
for some \(A>0\). 
\end{proof}

\subsection{Proof of \Cref{lem:two-way-armijo-expected-decrease}}

\begin{proof}
Fix \(k\), and write
\[
    a_k:=g_k^\top M_kg_k,
    \qquad
    b_k:=g_k^\top M_k\Lmat M_kg_k.
\]
Recall that
\[
    R_{P_k}(g_k)
    :=
    \begin{cases}
    \displaystyle \frac{a_k^2}{b_k},
    & a_k>0,\\[0.8em]
    0,
    & a_k=0.
    \end{cases}
\]

We first establish the pathwise bound
\begin{equation}
\label{eq:two-way-armijo-pathwise-intermediate}
    f(x_{k+1})
    \le
    f(x_k)
    -
    2c(1-c)\tau R_{P_k}(g_k).
\end{equation}
If \(a_k=0\), then
\[
    a_k=\norm{P_k^\top g_k}^2=0,
\]
so \(M_kg_k=0\), \(x_{k+1}=x_k\), and
\(R_{P_k}(g_k)=0\). Hence
\eqref{eq:two-way-armijo-pathwise-intermediate} is immediate.
Suppose now that \(a_k>0\). We first note that \(b_k>0\).
Indeed, if \(b_k=0\), matrix smoothness would give, for every
\(\alpha\ge0\),
\[
    f(x_k-\alpha M_kg_k)
    \le
    f(x_k)-\alpha a_k,
\]
which tends to \(-\infty\) as \(\alpha\to\infty\), contradicting the
existence of a minimizer of \(f\). Thus \(b_k>0\).
Set
\[
    S_k:=\frac{2(1-c)a_k}{b_k}.
\]
For every \(0\le\alpha\le S_k\), matrix smoothness gives
\[
\begin{aligned}
    f(x_k-\alpha M_kg_k)
    &\le
    f(x_k)-\alpha a_k+\frac{\alpha^2}{2}b_k \\
    &\le
    f(x_k)-c\alpha a_k,
\end{aligned}
\]
so every \(\alpha\in[0,S_k]\) satisfies the Armijo condition.
By \Cref{lem:armijo-acceptance-set}, the acceptance set is
\([0,A_k]\) for some \(A_k\ge S_k\).
Since \(\alpha_k\) is the largest accepted point of the geometric grid
\(\mathcal G_k\), the next larger grid point \(\alpha_k/\tau\) is not
accepted. Hence
\[
    \frac{\alpha_k}{\tau}>A_k\ge S_k,
    \qquad\text{so}\qquad
    \alpha_k>\tau S_k.
\]
Applying the Armijo condition at \(\alpha_k\), we obtain
\[
\begin{aligned}
    f(x_{k+1})
    &\le
    f(x_k)-c\alpha_k a_k \\
    &\le
    f(x_k)
    -
    2c(1-c)\tau\frac{a_k^2}{b_k},
\end{aligned}
\]
which proves \eqref{eq:two-way-armijo-pathwise-intermediate}.

It remains to control \(R_{P_k}(g_k)\) in expectation. For any
\(\eta\ge0\), if \(a_k=0\), then \(M_kg_k=0\) and hence \(b_k=0\).
If \(a_k>0\), then \(b_k>0\) and completing the square gives
\[
    \frac{a_k^2}{b_k}
    -
    2\eta a_k
    +
    \eta^2b_k
    =
    \frac{(a_k-\eta b_k)^2}{b_k}
    \ge0.
\]
Therefore, in both cases,
\[
    R_{P_k}(g_k)
    \ge
    2\eta a_k-\eta^2b_k.
\]
Taking conditional expectation and using
\Cref{ass:ls-sketch-moments},
\[
\begin{aligned}
    \E\left[
        R_{P_k}(g_k)
        \mid\F_k
    \right]
    &\ge
    2\eta\,
    g_k^\top\E[M_k\mid\F_k]g_k
    -
    \eta^2
    g_k^\top
    \E[M_k\Lmat M_k\mid\F_k]
    g_k \\
    &\ge
    \left(
        2\eta
        -
        \eta^2\nu_r^{\Lmat}\norm{\Lmat}
    \right)
    \norm{g_k}^2.
\end{aligned}
\]
Choosing
\[
    \eta
    =
    \frac{1}{\nu_r^{\Lmat}\norm{\Lmat}}
\]
yields
\[
    \E\left[
        R_{P_k}(g_k)
        \mid\F_k
    \right]
    \ge
    \frac{\norm{g_k}^2}
         {\nu_r^{\Lmat}\norm{\Lmat}}.
\]
Finally, taking conditional expectation in
\eqref{eq:two-way-armijo-pathwise-intermediate} gives
\[
\begin{aligned}
    \E[f(x_{k+1})\mid\F_k]
    &\le
    f(x_k)
    -
    2c(1-c)\tau
    \E\left[
        R_{P_k}(g_k)
        \mid\F_k
    \right] \\
    &\le
    f(x_k)
    -
    \frac{
        2c(1-c)\tau
    }{
        \nu_r^{\Lmat}\norm{\Lmat}
    }
    \norm{g_k}^2,
\end{aligned}
\]
which is \eqref{eq:two-way-armijo-expected-decrease}.
\end{proof}

\subsection{Proof of \Cref{thm:two-way-armijo-convex}}
\begin{proof}
If \(\Delta_0=0\), then \(x_0\in X^\star\), hence
\(\nabla f(x_0)=0\). Thus the algorithm remains at \(x_0\), and the claim
is immediate. Suppose \(\Delta_0>0\). Then \(D_{\rm lev}>0\).
By \Cref{lem:two-way-armijo-expected-decrease},
\[
    \E[\Delta_{k+1}\mid\F_k]
    \le
    \Delta_k
    -
    \frac{2c(1-c)\tau}{
        \nu_r^{\Lmat}\norm{\Lmat}
    }
    \norm{g_k}^2.
\]
Moreover, the Armijo condition gives \(f(x_{k+1})\le f(x_k)\).
The remainder of the proof proceeds as in the proof of
\Cref{thm:exact-ls-convex}, with
\[
    \frac{1}{2\nu_r^{\Lmat}\norm{\Lmat}}
    \quad\text{replaced by}\quad
    \frac{2c(1-c)\tau}{
        \nu_r^{\Lmat}\norm{\Lmat}
    }.
\]
This yields \eqref{eq:two-way-armijo-convex-rate-explicit}.
\end{proof}

\subsection{Proof of \Cref{prop:armijo-function-eval-convex-nonuniform}}

\begin{proof}
Fix an iteration \(k\) with \(a_k>0\). The argument
in the proof of \Cref{lem:two-way-armijo-expected-decrease} gives \(b_k>0\).
Convexity implies that the Armijo acceptance set is an interval of
the form \([0,A_k]\).
Moreover, by the same smoothness
argument as in the proof of \Cref{lem:two-way-armijo-expected-decrease}, every
\(\alpha\in[0,S_k]\) is accepted.

If the initial trial step \(\beta_k\) is rejected, the search shrinks the trial
step. Since every step at most \(S_k\) is accepted, the number of trial function
evaluations, including the first trial \(\beta_k\), is bounded by
\[
    1+
    \left\lceil
        \log_{1/\tau}\left(\frac{\beta_k}{S_k}\right)
    \right\rceil .
\]

If \(\beta_k\) is accepted, the search expands the trial step until the first
rejected trial. Since no step larger than \(A_k\) is accepted, the number of
expansion trials, including the first trial \(\beta_k\), is bounded by
\[
    2+
    \left\lfloor
        \log_{1/\tau}\left(\frac{A_k}{\beta_k}\right)
    \right\rfloor .
\]
Combining the two cases gives 
\begin{equation}
\label{eq:armijo-convex-nonuniform-eval}
    N_{f,k}
    \le
    2+
    \left\lfloor
        \log_{1/\tau}
        \left(
            \max\left\{
                \frac{\beta_k}{S_k},
                \frac{A_k}{\beta_k}
            \right\}
        \right)
    \right\rfloor .
\end{equation} 
Now we show an upper bound for $A_k$.
By the proof of \Cref{lem:armijo-acceptance-set}, any accepted
stepsize \(\alpha\) satisfies
\[
    \alpha
    \le
    \frac{\Delta_k}{c a_k}.
\]
Since \(A_k\) is accepted, it follows that
\begin{equation}
\label{eq:armijo-convex-Ak-upper}
    A_k
    \le
    \frac{\Delta_k}{c\,a_k}.
\end{equation}
Substituting
\(S_k=2(1-c)a_k/b_k\) and \eqref{eq:armijo-convex-Ak-upper} into
\eqref{eq:armijo-convex-nonuniform-eval} gives
\eqref{eq:armijo-convex-nonuniform-eval-explicit}.
\end{proof}

\subsection{Proof of \Cref{thm:two-way-armijo-sc}}
\begin{proof}
Since strong convexity implies convexity,
\Cref{lem:two-way-armijo-expected-decrease} gives
\[
    \E[\Delta_{k+1}\mid\F_k]
    \le
    \Delta_k
    -
    \frac{
        2c(1-c)\tau
    }{
        \nu_r^{\Lmat}\norm{\Lmat}
    }
    \norm{g_k}^2.
\]
The remainder of the proof proceeds as in the proof of
\Cref{thm:exact-ls-sc}, with
\[
    \frac{1}{2\nu_r^{\Lmat}\norm{\Lmat}}
    \quad\text{replaced by}\quad
    \frac{2c(1-c)\tau}{
        \nu_r^{\Lmat}\norm{\Lmat}
    },
\]
using also
\[
    0<4c(1-c)\tau<1.
\]
This yields \eqref{eq:two-way-armijo-sc-rate-explicit}.
\end{proof}

\subsection{Proof of \Cref{prop:armijo-function-eval}}

\begin{proof}
Fix an iteration \(k\) with \(a_k>0\) and
define
\[
    S_k:=\frac{2(1-c)a_k}{b_k}.
\]
Under \Cref{ass:smooth,ass:strong-convex}, we have
\(\mu I_d\preceq\Lmat\preceq\norm{\Lmat}I_d\). Hence, using \(M_k^2=\omega M_k\),
\[
    b_k
    \le
    \norm{\Lmat}g_k^\top M_k^2g_k
    =
    \omega\norm{\Lmat}a_k,
\]
and
\[
    b_k
    \ge
    \mu g_k^\top M_k^2g_k
    =
    \omega\mu a_k .
\]
Therefore
\[
    S_{\min}
    :=
    \frac{2(1-c)}{\omega\norm{\Lmat}}
    \le
    S_k
    \le
    \frac{2(1-c)}{\omega\mu}
    =:
    S_{\max} .
\]
In addition, if \([0,A_k]\) denotes the Armijo acceptance interval, then
\[
    S_{\min}\le A_k\le S_{\max} .
\]
Indeed, \(A_k\ge S_k\ge S_{\min}\) follows from the sufficient decrease threshold.
For the upper bound, if \(\alpha\) is accepted, strong convexity and Armijo give
\[
    f(x_k)-\alpha a_k+\frac\mu2\alpha^2\norm{M_kg_k}^2
    \le
    f(x_k)-c\alpha a_k .
\]
Since \(M_k^2=\omega M_k\), we have
\[
    \norm{M_kg_k}^2
    =
    g_k^\top M_k^2g_k
    =
    \omega g_k^\top M_kg_k
    =
    \omega a_k .
\]
Thus
\[
    \alpha
    \le
    \frac{2(1-c)a_k}{\mu\norm{M_kg_k}^2}
    =
    \frac{2(1-c)}{\omega\mu}
    =
    S_{\max} .
\]
Hence \(A_k\le S_{\max}\).
Since \(S_{\max}/S_{\min}=\kappa\), and two-way Armijo returns the largest
accepted grid point, if \(k\) is not the first iteration with \(a_k>0\), then
\[
    \alpha_{k-1}\in(\tau S_{\min},S_{\max}].
\]
Thus
\[
    \beta_k\in(\tau S_{\min},S_{\max}].
\]
At the current iteration, the current acceptance endpoint \(A_k\) also satisfies
\[
    A_k\in[S_{\min},S_{\max}] .
\]
Therefore, the distance on the multiplicative grid from the starting trial
\(\beta_k\) to the current acceptance endpoint \(A_k\) is at most
\[
    \frac{S_{\max}}{\tau S_{\min}}
    =
    \frac{\kappa}{\tau} .
\]
Consequently, every iteration \(k\) with \(a_k>0\), except for the first
such iteration, requires at most \eqref{eq:armijo-per-iteration-eval} trial function evaluations.
The additional constant \(2\)
accounts for the initial trial and the final failure test in the increasing
phase.

The first iteration \(k\) with \(a_k>0\) is handled in the same way, except that 
the initial trial \(\beta_0\) may be outside \((\tau S_{\min},S_{\max}]\). 
This gives
\[
    N_{f,k}\le C_0
\]
at the first iteration \(k\) with \(a_k>0\).
\end{proof}

\subsection{Proof of \Cref{thm:add-ls-convex-hp-as}}

\begin{proof}
If \(\Delta_0=0\), pathwise monotonicity and nonnegativity imply
\(\Delta_k=0\) for every \(k\). Suppose \(\Delta_0>0\).
Nonnegativity and \eqref{eq:add-ls-convex-recursion} imply
\[
    0
    \le
    \E[\Delta_{k+1}\mid\F_k]
    \le
    \Delta_k(1-a\Delta_k),
\]
and hence \(0\le a\Delta_k\le1\) almost surely, simultaneously for all
\(k\). Define
\[
    H_0:=1,
    \qquad
    H_{k+1}:=H_k(1+a\Delta_k),
    \qquad
    Z_k:=H_k\Delta_k.
\]
Then
\[
\begin{aligned}
    \E[Z_{k+1}\mid\F_k]
    &\le
    H_k(1+a\Delta_k)(\Delta_k-a\Delta_k^2) \\
    &=
    Z_k(1-a^2\Delta_k^2)
    \le
    Z_k,
\end{aligned}
\]
so \((Z_k)\) is a nonnegative supermartingale.

By Ville's inequality, with probability at least \(1-\delta\),
\[
    Z_k\le\frac{\Delta_0}{\delta}
    \qquad\text{for all }k\ge0.
\]
Since pathwise monotonicity gives
\[
    H_k
    =
    \prod_{i=0}^{k-1}(1+a\Delta_i)
    \ge
    (1+a\Delta_k)^k,
\]
we obtain, on this event,
\[
    y_k(1+y_k)^k\le B
    \quad\text{for all }k\ge0,
\]
where $y_k:=a\Delta_k,
    B:=\frac{a\Delta_0}{\delta}$.
Fix an arbitrary integer \(k \ge 1\). Let
\[
    L_k:=\log\left(1+\frac{kB}{2}\right).
\]
Since \(\log(1+y)\ge y/2\) for \(0\le y\le1\), if \(y_k>2L_k/k\), then
\[
\begin{aligned}
    y_k(1+y_k)^k
    &\ge
    y_k\exp\left(\frac{k y_k}{2}\right) \\
    &>
    \frac{2L_k}{k}e^{L_k} \\
    &=
    \frac2k
    \left(1+\frac{kB}{2}\right)
    \log\left(1+\frac{kB}{2}\right) \\
    &>
    B,
\end{aligned}
\]
where the last inequality follows from
\(
    (1+s)\log(1+s)>s\quad(s>0).
\)
This is a contradiction. Thus \eqref{eq:add-ls-convex-hp} holds
and the high-probability bound follows.

Ville's inequality also gives
\[
    C:=\sup_{k\ge0}Z_k<\infty
    \qquad\text{almost surely}.
\]
Consequently, with \(y_k=a\Delta_k\),
\[
    y_k(1+y_k)^k\le aC
    \qquad (k\ge0).
\]
Suppose that \eqref{eq:add-ls-convex-as} fails. Then
\[
    y_k>\frac{\log k}{k}
\]
for arbitrarily large \(k\). Since \(y\mapsto y(1+y)^k\) is
increasing on \([0,\infty)\), for such large \(k\),
\[
    aC
    >
    \frac{\log k}{k}
    \left(1+\frac{\log k}{k}\right)^k.
\]
On the other hand, using
\(\log(1+t)\ge t-t^2/2\) for \(t\ge0\),
\[
\begin{aligned}
    \log\left[
        \frac{\log k}{k}
        \left(1+\frac{\log k}{k}\right)^k
    \right]
    &=
    \log\log k-\log k
    +
    k\log\left(1+\frac{\log k}{k}\right) \\
    &\ge
    \log\log k
    -
    \frac{(\log k)^2}{2k}
    \longrightarrow\infty,
\end{aligned}
\]
a contradiction. Thus \eqref{eq:add-ls-convex-as} holds.

\end{proof}

\subsection{Proof of \Cref{thm:add-ls-sc-hp-as}}

\begin{proof}
If \(\Delta_0=0\), then \eqref{eq:add-ls-sc-recursion} and \(\Delta_k\ge0\)
imply \(\Delta_k=0\) for all \(k\ge0\) almost surely. Hence all claims are
trivial. Thus assume \(\Delta_0>0\).
If \(\theta=0\), then \eqref{eq:add-ls-sc-recursion} gives
\(
    \E[\Delta_{k+1}\mid\F_k]\le0 .
\)
Since \(\Delta_{k+1}\ge0\), this implies \(\Delta_{k+1}=0\) almost surely for
every \(k\ge0\). Hence \(\Delta_k=0\) for all \(k\ge1\) almost surely. The
high-probability bound follows because the case \(k=0\) gives
\(
    \Delta_0\le \frac{\Delta_0}{\delta},
\)
while for \(k\ge1\) both sides of \eqref{eq:add-ls-sc-hp} are zero. The
almost-sure bound follows by taking, for instance, \(K_{\bar\theta}=1\).
Thus assume \(\theta\in(0,1)\).

Then
\[
    Z_k:=\theta^{-k}\Delta_k
\]
is a nonnegative supermartingale. Ville's inequality gives, with
probability at least \(1-\delta\),
\[
    Z_k\le\frac{\Delta_0}{\delta}
    \qquad
    \text{for all }k\ge0 
\]
which proves \eqref{eq:add-ls-sc-hp}.

Moreover,
\[
    C:=\sup_{k\ge0}Z_k<\infty
    \qquad\text{almost surely}.
\]
Hence \(\Delta_k\le C\theta^k\). For every
\(\bar\theta\in(\theta,1)\),
\[
    \frac{C\theta^k}{\Delta_0\bar\theta^k}
    =
    \frac{C}{\Delta_0}
    \left(\frac{\theta}{\bar\theta}\right)^k
    \longrightarrow0,
\]
which proves \eqref{eq:add-ls-sc-as}.
\end{proof}

\section{Proofs for randomized subspace gradient descent with Polyak stepsize}
\label{app:polyak}

\subsection{Two elementary invariance facts}

We use the following elementary consequence of rotational invariance.

\begin{lemma}[Stabilizer invariance]
\label{lem:stabilizer}
Let \(u\in\R^d\) be a unit vector.
\begin{enumerate}
\item If \(v\in\R^d\) satisfies \(Rv=v\) for every \(R\in O(d)\) with
\(Ru=u\), then \(v\) is parallel to \(u\).
\item If a symmetric matrix \(M\in\R^{d\times d}\) satisfies
\(RMR^\top=M\) for every \(R\in O(d)\) with \(Ru=u\), then there exist
scalars \(\alpha,\beta\) such that
\[
    M=\alpha uu^\top+\beta(I-uu^\top).
\]
\end{enumerate}
\end{lemma}

\begin{proof}
For the first claim, write \(v=\alpha u+w\) with \(w\perp u\).
If \(w\ne0\), the reflection
\[
    R=I-\frac{2ww^\top}{\norm{w}^2}
\]
satisfies \(Ru=u\) and \(Rv=\alpha u-w\ne v\), a contradiction.
Hence \(w=0\), so \(v\) is parallel to \(u\).

For the second claim, if \(R\in O(d)\) satisfies \(Ru=u\), then
\[
    RMu
    =
    RMR^\top Ru
    =
    Mu.
\]
By the first claim, \(Mu=\alpha u\) for some \(\alpha\in\R\).
Since \(M\) is symmetric, \(u^\perp\) is therefore invariant under \(M\).
Let \(z,y\in u^\perp\) be unit vectors. There exists \(R\in O(d)\) such that
\(Ru=u\) and \(Rz=y\); for \(z\ne y\), one may take the reflection
\[
    R
    =
    I-2hh^\top,
    \qquad
    h:=\frac{z-y}{\norm{z-y}}.
\]
Using \(RMR^\top=M\), we obtain
\[
    y^\top My
    =
    z^\top Mz.
\]
Thus the quadratic form \(z\mapsto z^\top Mz\) takes the same value,
say \(\beta\), for every unit vector \(z\in u^\perp\). By homogeneity and polarization,
\[
    z^\top My=\beta z^\top y
    \qquad
    \text{for all }z,y\in u^\perp,
\]
and hence \(M=\beta I\) on \(u^\perp\). Therefore
\[
    M
    =
    \alpha uu^\top+\beta(I-uu^\top).
\]
\end{proof}

\subsection{\texorpdfstring{Proof of \Cref{prop:inverse-moments}}{Proof of inverse-moment proposition}}
\begin{proof}
We first reduce both sketches to a common orthogonally invariant matrix.

For the Haar sketch, define
\[
    W:=\frac rd PP^\top .
\]
Then \(W^2=W\). Since
\[
    PP^\top=\frac dr W,
    \qquad
    \norm{P^\top g}^2
    =
    g^\top PP^\top g
    =
    \frac dr g^\top Wg,
\]
the ratios in \Cref{prop:inverse-moments} are unchanged if \(PP^\top\) is
replaced by \(W\).
For the Gaussian sketch, \(P=r^{-1/2}G\), and the same ratios are unchanged
if \(PP^\top\) is replaced by \(W:=GG^\top\), because the common scaling
cancels between numerator and denominator. In both cases, the distribution of
\(W\) is orthogonally invariant:
\[
    R^\top WR\stackrel{d}{=}W
    \qquad\text{for every }R\in O(d).
\]
Thus it is enough to prove the identities for such a matrix \(W\).

Define
\[
    A(g):=\E\left[\frac{Wg}{g^\top Wg}\right].
\]
For any orthogonal matrix \(R\), orthogonal invariance gives
\[
\begin{aligned}
    A(Rg)
    &=\E\left[\frac{WRg}{g^\top R^\top WRg}\right]
      =R\E\left[\frac{(R^\top WR)g}{g^\top (R^\top WR)g}\right]
      =RA(g).
\end{aligned}
\]
Now take \(R\) such that \(Rg=g\). Then \(A(g)=RA(g)\). By the vector part
of \Cref{lem:stabilizer}, applied with \(u=g/\norm{g}\), the vector \(A(g)\)
is parallel to \(g\). Therefore \(A(g)=\alpha g\). Taking the inner product
with \(g\) gives
\[
    \alpha\norm{g}^2
    =g^\top A(g)
    =\E\left[\frac{g^\top Wg}{g^\top Wg}\right]
    =1,
\]
and so \(A(g)=g/\norm{g}^2\). This proves \eqref{eq:first-moment}.

Let \(u=g/\norm{g}\), and define
\[
    M(u):=
    \E\left[
        \frac{(Wu)(Wu)^\top}{(u^\top Wu)^2}
    \right].
\]
Now fix a nonzero symmetric matrix \(B\in\R^{d\times d}\). Then
\[
    \E\left[
        \frac{(Wg)^\top B(Wg)}{(g^\top Wg)^2}
    \right]
    =
       \frac1{\norm{g}^2} \E\left[
        \frac{(Wu)^\top B(Wu)}{(u^\top Wu)^2}
    \right]
    =
    \frac1{\norm{g}^2}\tr(BM(u)).
\]
As above, if \(Ru=u\), then \(RM(u)R^\top=M(u)\). By the matrix part of
\Cref{lem:stabilizer}, this invariance gives
\[
    M(u)=\alpha uu^\top+\beta(I-uu^\top).
\]
The coefficient \(\alpha\) is fixed by
\[
    \alpha=u^\top M(u)u
    =\E\left[
        \frac{(u^\top Wu)^2}{(u^\top Wu)^2}
    \right]
    =1.
\]
Thus
\[
    M(u)=uu^\top+\beta(I-uu^\top).
\]
It remains to compute \(\beta\) and verify that \(\beta=a_r\) for each sketch.

For the Haar sketch, if \(r=d\), then \(W=I\), and immediately \(M(u)=uu^\top\), so \(\beta=0\).
This is consistent
with \(a_r=\frac{d-r}{(r-2)(d-1)}=0\). If \(3\le r<d\), then
\[
    U:=u^\top Wu\sim \operatorname{Beta}\left(\frac r2,\frac{d-r}{2}\right).
\]
Since \(r>2\), the inverse moment is finite and
\[
    \E[U^{-1}]
    =
    \frac{\frac d2-1}{\frac r2-1}
    =
    \frac{d-2}{r-2}.
\]
On the other hand, using \(W^2=W\),
\[
    \tr M(u)
    =\E\left[\frac{\norm{Wu}^2}{(u^\top Wu)^2}\right]
    =\E\left[\frac{u^\top W^2u}{(u^\top Wu)^2}\right]
    =\E[U^{-1}].
\]
Since \(\tr M(u)=1+\beta(d-1)\), we obtain
\[
    \beta
    =\frac1{d-1}\left(\frac{d-2}{r-2}-1\right)
    =\frac{d-r}{(r-2)(d-1)}.
\]

For the Gaussian sketch, we compute \(\tr M(u)\) by reducing only this scalar
quantity to the case \(e_1\). Choose \(O\in O(d)\) such that \(O^\top u=e_1\).
Since \(O^\top G\stackrel{d}{=}G\), we have
\[
\begin{aligned}
    \tr M(u)
    =
    \E\left[
        \frac{\norm{GG^\top u}^2}{(u^\top GG^\top u)^2}
    \right] 
    =
    \E\left[
        \frac{\norm{O^\top GG^\top u}^2}{(u^\top GG^\top u)^2}
    \right] 
    =
    \E\left[
        \frac{
            \norm{(O^\top G)(O^\top G)^\top e_1}^2
        }{
            (e_1^\top (O^\top G)(O^\top G)^\top e_1)^2
        }
    \right] 
    =
    \E\left[
        \frac{\norm{GG^\top e_1}^2}{(e_1^\top GG^\top e_1)^2}
    \right].
\end{aligned}
\]
Write
\[
    G=
    \begin{pmatrix}
        z^\top\\
        H
    \end{pmatrix},
    \qquad
    z\in\R^r,
    \qquad
    H\in\R^{(d-1)\times r},
\]
where \(z\sim N(0,I_r)\), \(H\) has iid \(N(0,1)\) entries, and the entries of
\(H\) are independent of the entries of \(z\). Then
\[
    GG^\top e_1
    =
    \begin{pmatrix}
        \norm{z}^2\\
        Hz
    \end{pmatrix},
    \qquad
    e_1^\top GG^\top e_1=\norm{z}^2.
\]
Hence
\[
    \tr M(u)
    =
    1+
    \E\left[
        \frac{\norm{Hz}^2}{\norm{z}^4}
    \right].
\]
Conditional on \(z\), each row of \(H\) has inner product with \(z\) of
variance \(\norm{z}^2\). Therefore
\[
    \E[\norm{Hz}^2\mid z]=(d-1)\norm{z}^2.
\]
Thus
\[
    \tr M(u)
    =
    1+(d-1)\E\left[\frac1{\norm{z}^2}\right].
\]
Since \(\norm{z}^2\sim\chi_r^2\) and \(r>2\), we have
\[
    \E\left[\frac1{\norm{z}^2}\right]
    =
    \frac1{r-2}.
\]
Therefore
\[
    \tr M(u)=1+\frac{d-1}{r-2}.
\]
Comparing this with
\[
    \tr M(u)
=
\tr\bigl(uu^\top+\beta(I-uu^\top)\bigr)
=
1+\beta(d-1),
\]
we obtain \(\beta=1/(r-2)\).

Since \(\beta=a_r\) for both sketches, we have
\[
    \tr(BM(u))
    =
    u^\top Bu+a_r\bigl(\tr(B)-u^\top Bu\bigr).
\]
Therefore,
\begin{equation}
\label{eq:second-moment-exact}
    \E\left[
        \frac{(PP^\top g)^\top B(PP^\top g)}
        {\norm{P^\top g}^4}
    \right]
    =
    \frac1{\norm{g}^2}
    \left[
        u^\top Bu+a_r\bigl(\tr(B)-u^\top Bu\bigr)
    \right].
\end{equation}
Since \(B\) is symmetric, \(u^\top Bu\le\norm{B}\). Moreover,
\(0\le a_r\le1\) for both sketches. Therefore,
\[
\begin{aligned}
    u^\top Bu+a_r\bigl(\tr(B)-u^\top Bu\bigr)
    &=
    (1-a_r)u^\top Bu+a_r\tr(B) \\
    &\le
    (1-a_r)\norm{B}+a_r\tr(B) \\
    &=
    \norm{B}\bigl(1+a_r(\tr(B)/\norm{B}-1)\bigr).
\end{aligned}
\]
Consequently,
\begin{equation}
\label{eq:second-moment-bound}
    \E\left[
        \frac{(PP^\top g)^\top B(PP^\top g)}
        {\norm{P^\top g}^4}
    \right]
    \le
    \frac{
        \norm{B}\bigl(1+a_r(\tr(B)/\norm{B}-1)\bigr)
    }{\norm{g}^2}.
\end{equation}
Taking \(B=I_d\) and \(B=\Lmat\) in
\eqref{eq:second-moment-bound} gives
\eqref{eq:C-ell-moments}.
\end{proof}

\subsection{\texorpdfstring{Proof of \Cref{lem:fejer}}{Proof of one-step distance decrease}}
\begin{proof}
For notational convenience, set
\[
    \eta:=\frac1{C_r}.
\]
Fix \(k\). If \(\nabla f(x_k)=0\), then convexity implies \(x_k\in X^\star\),
so \(\Delta(x_k)=0\), and \eqref{eq:fejer-one-step} is immediate. Assume
\(\nabla f(x_k)\ne0\). Then the skip event has probability zero, and
the exact RS--Polyak update gives
\[
    x_{k+1}-x^\star
    =
    x_k-x^\star
    -
    \eta\Delta(x_k)
    \frac{P_kP_k^\top \nabla f(x_k)}
    {\norm{P_k^\top\nabla f(x_k)}^2}.
\]
Expanding the squared norm, we obtain
\[
\begin{aligned}
    \norm{x_{k+1}-x^\star}^2
    &=
    \norm{x_k-x^\star}^2  \\
    &\quad
    -2\eta\Delta(x_k)
    \frac{(x_k-x^\star)^\top P_kP_k^\top\nabla f(x_k)}
    {\norm{P_k^\top\nabla f(x_k)}^2} \\
    &\quad
    +\eta^2\Delta(x_k)^2
    \frac{\norm{P_kP_k^\top\nabla f(x_k)}^2}
    {\norm{P_k^\top\nabla f(x_k)}^4}.
\end{aligned}
\]
Taking conditional expectation with respect to \(\F_k\), and applying \Cref{prop:inverse-moments}, we get
\[
\begin{aligned}
    \E[\norm{x_{k+1}-x^\star}^2\mid \F_k]
    &\le
    \norm{x_k-x^\star}^2  \\
    &\quad
    -2\eta\Delta(x_k)
    \frac{(x_k-x^\star)^\top\nabla f(x_k)}
    {\norm{\nabla f(x_k)}^2}
    +\eta^2 C_r
    \frac{\Delta(x_k)^2}{\norm{\nabla f(x_k)}^2}.
\end{aligned}
\]
By convexity,
\[
    f(x^\star)\ge
    f(x_k)+\ip{\nabla f(x_k)}{x^\star-x_k},
\]
and hence
\[
    (x_k-x^\star)^\top\nabla f(x_k)
    \ge
    f(x_k)-f(x^\star)
    =
    \Delta(x_k).
\]
Therefore
\[
\begin{aligned}
    \E[\norm{x_{k+1}-x^\star}^2\mid \F_k]
    &\le
    \norm{x_k-x^\star}^2
    -\left(2\eta-\eta^2C_r\right)
    \frac{\Delta(x_k)^2}{\norm{\nabla f(x_k)}^2}.
\end{aligned}
\]
With \(\eta=1/C_r\),
\[
    2\eta-\eta^2C_r
    =
    \frac1{C_r},
\]
which proves \eqref{eq:fejer-one-step}.
\end{proof}

\subsection{Limitations of coordinate Polyak steps}
The following proposition rules out an analogue of
\Cref{lem:fejer} for coordinate sketches.
\begin{proposition}[No uniform one-step distance bound for coordinate Polyak steps]
\label{prop:coordinate-instability}
Let \(d\ge2\), \(1\le r<d\), and \(\eta>0\). Suppose that
\(P_k\in\R^{d\times r}\) consists of \(r\) distinct columns sampled uniformly
from the identity matrix \(I_d\), and define
\[
    x_{k+1}
    =
    x_k
    -
    \eta
    \frac{f(x_k)-f^\star}{\norm{P_k^\top\nabla f(x_k)}^2}
    P_kP_k^\top\nabla f(x_k)
\]
whenever \(P_k^\top\nabla f(x_k)\ne0\), and set
\(x_{k+1}=x_k\) otherwise.
Even on the class of \(1\)-smooth and \(1\)-strongly convex functions, no finite
constant \(K=K(d,r,\eta)\) can guarantee
\[
    \E\norm{x_1-x^\star}^2
    \le
    K\norm{x_0-x^\star}^2
\]
for every such function \(f\) and every initial point \(x_0\).
\end{proposition}

\begin{proof}
Fix \(d\ge2\), \(1\le r<d\), and \(\eta>0\). We show that the claimed
one-step distance bound already fails for the simple quadratic
\[
    f(x)=\frac12\norm{x}^2 .
\]
For this function, \(f^\star=0\), \(x^\star=0\), and \(\nabla f(x)=x\). In
particular, \(f\) is \(1\)-smooth and \(1\)-strongly convex.

For \(\varepsilon>0\), choose
\[
    x_0=(1,\varepsilon,\ldots,\varepsilon)\in\R^d .
\]
Then
\[
    \norm{x_0-x^\star}^2
    =
    \norm{x_0}^2
    =
    1+(d-1)\varepsilon^2 .
\]
Let \(A\) be the event that the first column of \(I_d\) is not selected in
\(P_0\). Since \(P_0\) consists of \(r\) distinct columns sampled uniformly from
\(I_d\),
\[
    \mathbb{P}(A)=\frac{d-r}{d}>0.
\]
On \(A\), all selected coordinates of \(x_0\) are equal to \(\varepsilon\).
Hence
\[
    \norm{P_0^\top x_0}^2
    =
    r\varepsilon^2 .
\]

For the quadratic \(f(x)=\frac12\norm{x}^2\), the coordinate Polyak update is
\[
    x_1
    =
    x_0
    -
    \eta
    \frac{\frac12\norm{x_0}^2}{\norm{P_0^\top x_0}^2}
    P_0P_0^\top x_0 .
\]
Put
\[
    \alpha
    :=
    \eta
    \frac{\frac12\norm{x_0}^2}{\norm{P_0^\top x_0}^2}.
\]
Then
\[
    x_1=x_0-\alpha P_0P_0^\top x_0 .
\]
Since \(P_0P_0^\top\) is an orthogonal coordinate projection,
\[
    \ip{x_0}{P_0P_0^\top x_0}
    =
    \norm{P_0^\top x_0}^2,
    \qquad
    \norm{P_0P_0^\top x_0}^2
    =
    \norm{P_0^\top x_0}^2.
\]
Therefore
\[
\begin{aligned}
    \norm{x_1-x^\star}^2
    =
    \norm{x_1}^2
    &=
    \norm{x_0-\alpha P_0P_0^\top x_0}^2  \\
    &=
    \norm{x_0}^2
    -
    2\alpha\ip{x_0}{P_0P_0^\top x_0}
    +
    \alpha^2\norm{P_0P_0^\top x_0}^2        \\
    &=
    \norm{x_0}^2
    -
    \eta\norm{x_0}^2
    +
    \frac{\eta^2\norm{x_0}^4}{4\norm{P_0^\top x_0}^2}.
\end{aligned}
\]
Thus
\[
    \norm{x_1-x^\star}^2
    =
    (1-\eta)\norm{x_0}^2
    +
    \frac{\eta^2\norm{x_0}^4}{4\norm{P_0^\top x_0}^2}.
\]
On the event \(A\), this identity becomes
\[
    \norm{x_1-x^\star}^2
    =
    (1-\eta)\norm{x_0}^2
    +
    \frac{\eta^2\norm{x_0}^4}{4r\varepsilon^2}.
\]
Since \(\norm{x_1-x^\star}^2\ge0\), we obtain
\[
\begin{aligned}
    \E\norm{x_1-x^\star}^2
    &\ge
    \E\left[\norm{x_1-x^\star}^2\mathbf{1}_A\right] \\
    &=
    \frac{d-r}{d}
    \left[
        (1-\eta)\norm{x_0}^2
        +
        \frac{\eta^2\norm{x_0}^4}{4r\varepsilon^2}
    \right].
\end{aligned}
\]
As \(\varepsilon\downarrow0\), we have \(\norm{x_0}^2\to1\), and hence
\[
    \E\norm{x_1-x^\star}^2\to+\infty.
\]
On the other hand,
\[
    \norm{x_0-x^\star}^2=\norm{x_0}^2\to1.
\]

Therefore no finite constant \(K=K(d,r,\eta)\) can guarantee
\[
    \E\norm{x_1-x^\star}^2
    \le
    K\norm{x_0-x^\star}^2
\]
uniformly over all \(1\)-smooth and \(1\)-strongly convex functions and all
initial points \(x_0\). This proves the proposition.
\end{proof}

This shows that the coordinate analogue lacks the basic one-step stability property.

\subsection{\texorpdfstring{Proof of \Cref{thm:convex}}{Proof of convex rate theorem}}
\begin{proof}
For notational convenience, set
\[
    \eta:=\frac1{C_r}.
\]
Fix \(k\). If \(\nabla f(x_k)=0\), then convexity implies
\(\Delta(x_k)=0\), and the one-step bound below is immediate.
Assume
\(\nabla f(x_k)\ne0\). Then the skip event has probability zero, and hence
the exact RS--Polyak update holds almost surely. 
By matrix smoothness,
\[
\begin{aligned}
    \Delta(x_{k+1})
    &\le
    \Delta(x_k)
    +\ip{\nabla f(x_k)}{x_{k+1}-x_k}
    +\frac12 (x_{k+1}-x_k)^\top\Lmat(x_{k+1}-x_k).
\end{aligned}
\]
Using the exact RS--Polyak update, the linear term satisfies
\[
\begin{aligned}
    \ip{\nabla f(x_k)}{x_{k+1}-x_k}
    &=
    -\eta\Delta(x_k)
    \frac{
        \nabla f(x_k)^\top P_kP_k^\top\nabla f(x_k)
    }{
        \norm{P_k^\top\nabla f(x_k)}^2
    }  \\
    &=
    -\eta\Delta(x_k),
\end{aligned}
\]
and the quadratic term is
\[
    \frac12 (x_{k+1}-x_k)^\top\Lmat(x_{k+1}-x_k)
    =
    \frac{\eta^2\Delta(x_k)^2}{2}
    \frac{
        (P_kP_k^\top\nabla f(x_k))^\top
        \Lmat
        (P_kP_k^\top\nabla f(x_k))
    }{
        \norm{P_k^\top\nabla f(x_k)}^4
    }.
\]
Taking conditional expectation with respect to \(\F_k\), and applying \Cref{prop:inverse-moments}, we obtain
\begin{equation}
\label{eq:appendix-function-one-step}
    \E[\Delta(x_{k+1})\mid \F_k]
    \le
    (1-\eta)\Delta(x_k)
    +\frac{\eta^2\ell_r^{\Lmat}}2
    \frac{\Delta(x_k)^2}{\norm{\nabla f(x_k)}^2}.
\end{equation}
Define
\begin{equation}
\label{eq:polyak-potential-def}
    V_k
    :=
    \Delta(x_k)
    +
    \frac{\ell_r^{\Lmat}}{2C_r}
    \norm{x_k-x^\star}^2.
\end{equation}
Combining \eqref{eq:appendix-function-one-step} with
\eqref{eq:fejer-one-step}, and using \(\eta=1/C_r\), the
\(\Delta(x_k)^2/\norm{\nabla f(x_k)}^2\) terms cancel, yielding
\begin{equation}
\label{eq:polyak-potential-one-step}
    \E[V_{k+1}\mid\F_k]
    \le
    V_k-\frac1{C_r}\Delta(x_k).
\end{equation}
Taking total expectations and summing from \(k=0\) to \(T-1\), we obtain
\[
    \frac1{C_r}
    \sum_{k=0}^{T-1}\E[\Delta(x_k)]
    \le
    V_0.
\]
Therefore
\[
\begin{aligned}
    \min_{0\le k<T}\E[\Delta(x_k)]
    &\le
    \frac1T
    \sum_{k=0}^{T-1}\E[\Delta(x_k)] \\
    &\le
    \frac{
        C_r\Delta(x_0)
        +
        \frac12\ell_r^{\Lmat}D_0^2
    }{T},
\end{aligned}
\]
which proves \eqref{eq:convex-rate}.
\end{proof}

\subsection{\texorpdfstring{Proof of \Cref{thm:strong-convex}}
{Proof of strongly convex rate theorem}}
\begin{proof}
Let \(V_k\) be defined by \eqref{eq:polyak-potential-def}.
By \eqref{eq:sc-distance-pl} and \eqref{eq:sc-Cr-ell},
\[
    V_k
    \le
    \left(
        1+\frac{\ell_r^{\Lmat}}{\mu C_r}
    \right)\Delta(x_k)
    \le
    \frac{2\ell_r^{\Lmat}}{\mu C_r}\Delta(x_k).
\]
Hence, by \eqref{eq:polyak-potential-one-step},
\begin{equation}
\label{eq:sc-potential-contraction}
    \E[V_{k+1}\mid\F_k]
    \le
    \left(
        1-\frac{\mu}{2\ell_r^{\Lmat}}
    \right)V_k
    =
    q_{\rm sc}V_k.
\end{equation}
Moreover, matrix smoothness and \eqref{eq:sc-Cr-ell} give
\begin{equation}
\label{eq:sc-potential-initial}
    V_0
    \le
    \norm{\Lmat}\norm{x_0-x^\star}^2.
\end{equation}
Taking expectations and iterating
\eqref{eq:sc-potential-contraction}, together with
\(\Delta(x_k)\le V_k\), proves \eqref{eq:sc-polyak-rate}.
\end{proof}

\subsection{Proof of \Cref{lem:polyak-rsgd-factor-comparison}}
\begin{proof}
First consider the Gaussian sketch. In this case,
\[
    \frac{\ell_r^{\Lmat}}{\norm{\Lmat}}
    =
    \frac{r+\rho-3}{r-2},
    \qquad
    \nu_r^{\Lmat}
    =
    \frac{r+\rho+1}{r}.
\]
Hence
\[
\begin{aligned}
    \frac{
        \ell_r^{\Lmat}
    }{
        \nu_r^{\Lmat}\norm{\Lmat}
    }
    =
    \frac{r}{r-2}
    \frac{r+\rho-3}{r+\rho+1}
    \le
    \frac{r}{r-2}
    \le
    3.
\end{aligned}
\]

Next consider the Haar sketch. We have
\[
    \frac{\ell_r^{\Lmat}}{\norm{\Lmat}}
    =
    1+
    \frac{
        (d-r)(\rho-1)
    }{
        (r-2)(d-1)
    },
    \qquad
    \nu_r^{\Lmat}
    =
    \frac dr
    \left[
        1-
        \frac{
            (d-r)(d-\rho)
        }{
            (d+2)(d-1)
        }
    \right].
\]
A direct calculation shows that
\[
    \frac{\ell_r^{\Lmat}}
    {\nu_r^{\Lmat}\norm{\Lmat}}
\]
is nondecreasing in \(\rho\). Hence its maximum over \([1,d]\) is
attained at \(\rho=d\), and therefore
\[
    \frac{\ell_r^{\Lmat}}
    {\nu_r^{\Lmat}\norm{\Lmat}}
    \le
    \frac{r(d-2)}{d(r-2)}
    \le 3.
\]

Thus \eqref{eq:ell-nu-comparison} holds for both sketches.
\end{proof}

\subsection{Proof of \Cref{lem:initial-gap-Dlev}}
\begin{proof}
We first note that \(\Lmat\succ0\). Indeed, if \(v\in\ker(\Lmat)\) is a
unit vector, then for any \(x^\star\in X^\star\), matrix smoothness and
\(\nabla f(x^\star)=0\) give
\[
    f(x^\star+tv)
    \le
    f^\star+\frac{t^2}{2}v^\top\Lmat v
    =
    f^\star
    \qquad(t\in\R),
\]
so the initial sublevel set is unbounded, a contradiction.

Let \(v\) be a unit eigenvector associated with
\(\lambda_{\min}(\Lmat)>0\). By
\cref{ass:bounded-initial-sublevel}, \(X^\star\) is compact,
so choose
\[
    \hat x\in\operatorname*{argmax}_{x\in X^\star}v^\top x.
\]
Set
\[
    t:=\sqrt{\frac{2\Delta(x_0)}{\lambda_{\min}(\Lmat)}},
    \qquad
    y:=\hat x+tv.
\]
Matrix smoothness gives
\[
    f(y)
    \le
    f^\star+\frac{\lambda_{\min}(\Lmat)t^2}{2}
    =
    f(x_0),
\]
so \(y\) belongs to the initial sublevel set.
By the choice of \(\hat x\),
\[
    v^\top(\hat x-z)\ge0
    \qquad
    \forall z\in X^\star.
\]
Therefore, for every \(z\in X^\star\),
\[
    \norm{y-z}^2
    =
    t^2+\norm{\hat x-z}^2
    +2t\,v^\top(\hat x-z)
    \ge t^2,
\]
while equality holds for \(z=\hat x\). Hence
\[
    \operatorname{dist}(y,X^\star)=t,
\]
and therefore
\[
    D_{\rm lev}
    \ge
    \frac{2\Delta(x_0)}{\lambda_{\min}(\Lmat)}.
\]
This proves \eqref{eq:initial-gap-Dlev}.

Finally,
\[
\begin{aligned}
    \ell_r^{\Lmat}
    &=
    \norm{\Lmat}
    +
    a_r\bigl(\tr(\Lmat)-\norm{\Lmat}\bigr) \\
    &\ge
    \lambda_{\min}(\Lmat)
    +
    a_r(d-1)\lambda_{\min}(\Lmat)
    =
    C_r\lambda_{\min}(\Lmat),
\end{aligned}
\]
which proves \eqref{eq:Cr-lambda-min-ell}.
\end{proof}

\subsection{\texorpdfstring{Proof of \Cref{cor:convex-oracle}}
{Proof of convex oracle corollary}}
\begin{proof}
Choose \(x^\star\in X^\star\) such that
\[
    \norm{x_0-x^\star}
    =
    \operatorname{dist}(x_0,X^\star).
\]
Since \(x_0\) belongs to the initial sublevel set,
\[
    \norm{x_0-x^\star}^2
    \le
    D_{\rm lev}.
\]
Moreover, by \eqref{eq:initial-gap-Dlev} and
\eqref{eq:Cr-lambda-min-ell},
\[
    C_r\Delta(x_0)
    \le
    \frac12\ell_r^{\Lmat}D_{\rm lev}.
\]
Hence \Cref{thm:convex} gives
\[
    \min_{0\le k<T}\E[\Delta(x_k)]
    \le
    \frac{\ell_r^{\Lmat}D_{\rm lev}}{T}
    \le
    \frac{
        3\nu_r^{\Lmat}\norm{\Lmat}D_{\rm lev}
    }{T},
\]
where the last inequality follows from
\eqref{eq:ell-nu-comparison}.
Thus
\[
    T
    =
    \mathcal{O}\left(
        \frac{
            \nu_r^{\Lmat}\norm{\Lmat}D_{\rm lev}
        }{\varepsilon}
    \right)
\]
iterations suffice. Since each iteration costs \(r\) oracle calls,
\eqref{eq:convex-oracle} follows.
\end{proof}

\subsection{\texorpdfstring{Proof of \Cref{cor:sc-oracle}}
{Proof of strongly convex oracle corollary}}
\begin{proof}
By \eqref{eq:ell-nu-comparison},
\[
    \ell_r^{\Lmat}
    \le
    3\nu_r^{\Lmat}\norm{\Lmat}.
\]
Hence
\[
    \frac{\mu}{2\ell_r^{\Lmat}}
    \ge
    \frac{1}{6\nu_r^{\Lmat}\kappa},
    \qquad
    \kappa=\frac{\norm{\Lmat}}{\mu}.
\]
Therefore, \Cref{thm:strong-convex} implies that
\[
    k
    =
    \mathcal{O}\left(
        \nu_r^{\Lmat}\kappa
        \log
        \frac{1}{\varepsilon}
    \right)
\]
iterations suffice. Since each iteration costs \(r\) oracle calls,
\eqref{eq:sc-oracle} follows.
\end{proof}

\subsection{Proof of \Cref{thm:convex-hp-as}}

\begin{proof}
Let \(V_k\) be defined by \eqref{eq:polyak-potential-def}.
By \eqref{eq:polyak-potential-one-step},
\[
    Z_T
    :=
    V_T
    +
    \frac1{C_r}
    \sum_{k=0}^{T-1}\Delta(x_k)
\]
is a nonnegative supermartingale, with
\[
    Z_0
    :=
    V_0
    =
    \Delta(x_0)
    +
    \frac{\ell_r^{\Lmat}}{2C_r}D_0^2.
\]
If \(Z_0=0\), both claims are trivial. Hence assume \(Z_0>0\).

By Ville's inequality, with probability at least \(1-\delta\),
\[
    Z_T\le\frac{Z_0}{\delta}
    \qquad
    \text{for all }T\ge0.
\]
Consequently, on this event, for all \(T\ge1\),
\[
\begin{aligned}
    \min_{0\le k<T}\Delta(x_k)
    &\le
    \frac1T\sum_{k=0}^{T-1}\Delta(x_k) 
    \le
    \frac{
        C_r\Delta(x_0)
        +
        \frac12\ell_r^{\Lmat}D_0^2
    }{
        \delta T
    }.
\end{aligned}
\]
This proves the high-probability bound.

Moreover, Ville's inequality also gives
\[
    C:=\sup_{T\ge0}Z_T<\infty
    \qquad\text{almost surely},
\]
so
\[
    \min_{0\le k<T}\Delta(x_k)
    \le
    \frac{C_rC}{T}.
\]
Set
\[
    A
    :=
    C_r\Delta(x_0)
    +
    \frac12\ell_r^{\Lmat}D_0^2.
\]
Since \(A=C_rZ_0>0\) and
\(C_rC/A<\infty\) almost surely and
\[
    \log T\longrightarrow\infty,
\]
we have
\[
    C_rC\le A\log T
\]
almost surely for all sufficiently large \(T\). The result follows.
\end{proof}

\subsection{Proof of \Cref{thm:sc-hp-as}}

\begin{proof}
Define
\[
    V_k
    :=
    \Delta(x_k)
    +
    \frac{\ell_r^{\Lmat}}{2C_r}
    \norm{x_k-x^\star}^2.
\]
By \eqref{eq:sc-potential-contraction},
\[
    \E[V_{k+1}\mid\F_k]
    \le
    q_{\rm sc}V_k.
\]
Hence
\[
    Z_k
    :=
    q_{\rm sc}^{-k}V_k
\]
is a nonnegative supermartingale.

If \(V_0=0\), the claims are immediate. Otherwise, Ville's inequality
gives, for every \(\delta\in(0,1)\),
\[
    \mathbb P\left(
        \forall k\ge0,\quad
        Z_k\le\frac{V_0}{\delta}
    \right)
    \ge
    1-\delta.
\]
Thus, with probability at least \(1-\delta\),
\[
    \Delta(x_k)
    \le
    V_k
    \le
    \frac{V_0}{\delta}q_{\rm sc}^k
    \le
    \frac{
        \norm{\Lmat}\norm{x_0-x^\star}^2
    }{
        \delta
    }
    q_{\rm sc}^k
    \qquad
    \text{for all }k\ge0.
\]
This proves the high-probability statement.

Ville's inequality also implies
\[
    C
    :=
    \sup_{k\ge0}Z_k
    <
    \infty
    \qquad
    \text{almost surely}.
\]
Fix \(\bar q_{\rm sc}\in(q_{\rm sc},1)\). Since
\[
    \frac{
        Cq_{\rm sc}^k
    }{
        V_0\bar q_{\rm sc}^k
    }
    =
    \frac{C}{V_0}
    \left(
        \frac{q_{\rm sc}}{\bar q_{\rm sc}}
    \right)^k
    \longrightarrow0,
\]
almost surely there exists a finite random integer
\(K_{\bar q_{\rm sc}}\) such that
\[
    V_k
    \le
    V_0\bar q_{\rm sc}^k
    \le
    \norm{\Lmat}\norm{x_0-x^\star}^2
    \bar q_{\rm sc}^k
\]
for all \(k\ge K_{\bar q_{\rm sc}}\).
Since \(\Delta(x_k)\le V_k\), the result follows.
\end{proof}

\subsection{Proof of \Cref{lem:add-adaptive-one-epoch-truncated}}

\begin{proof}
Write \(e:=f^\star-\tilde f\).
Let \(A:=\{\tau=T+1\}\). For \(t<\tau\), we have
\[
    \Delta_t\ge e,
\]
and hence
\begin{equation}
\label{eq:add-h-between-delta-clean}
    \Delta_t\le f(x_t)-\tilde f
    =\Delta_t+e\le 2\Delta_t.
\end{equation}

We first derive the drift estimates used below.
If \(t<\tau\) and \(g_t=0\), then \(P_t^\top g_t=0\), so the update is skipped
by the definition of the one-epoch run. Moreover, by convexity, 
\(\Delta_t=0\). Since \(t<\tau\) implies \(\Delta_t\ge e\ge0\), we
also have \(e=0\), and therefore \(f(x_t)-\tilde f=0\). Thus
\[
    x_{t+1}=x_t,
    \qquad
    \Delta_{t+1}=\Delta_t=0.
\]
Consequently, all drift estimates used below are immediate in this case.

It remains to consider the case \(g_t\ne0\). Set
\[
    v_t
    :=
    \frac{M_t g_t}{\norm{P_t^\top g_t}^2}.
\]
The one-epoch update is
\[
    x_{t+1}=x_t-\frac{f(x_t)-\tilde f}{2C_r}v_t.
\]
By \Cref{prop:inverse-moments},
\[
    \E[v_t\mid\F_t]=\frac{g_t}{\norm{g_t}^2},
    \qquad
    \E[\norm{v_t}^2\mid\F_t]\le\frac{C_r}{\norm{g_t}^2},
\]
and
\[
    \E[v_t^\top\Lmat v_t\mid\F_t]
    \le
    \frac{\ell_r^{\Lmat}}{\norm{g_t}^2}.
\]
Expanding the squared distance and using convexity,
\[
    (x_t-x^\star)^\top g_t\ge\Delta_t,
\]
we get
\begin{equation}
\label{eq:add-distance-one-step-clean}
    \E[\norm{x_{t+1}-x^\star}^2\mid\F_t]
    \le
    \norm{x_t-x^\star}^2
    -
    \frac{
        (f(x_t)-\tilde f)\Delta_t
        -\frac14(f(x_t)-\tilde f)^2
    }{
        C_r\norm{g_t}^2
    }.
\end{equation}
Similarly, matrix smoothness gives
\begin{equation}
\label{eq:add-function-one-step-clean}
    \E[\Delta_{t+1}\mid\F_t]
    \le
    \Delta_t
    -
    \frac{f(x_t)-\tilde f}{2C_r}
    +
    \frac{\ell_r^{\Lmat}(f(x_t)-\tilde f)^2}
    {8C_r^2\norm{g_t}^2}.
\end{equation}

We now prove the two cases.

\emph{Convex case.}
Define
\[
    V_t
    :=
    \Delta_t
    +
    \frac{\ell_r^{\Lmat}}{2C_r}\norm{x_t-x^\star}^2.
\]
We claim that, on \(\{t<\tau\}\),
\begin{equation}
\label{eq:add-convex-drift-clean}
    \E[V_{t+1}\mid\F_t]
    \le
    V_t-\frac{\Delta_t}{2C_r}.
\end{equation}
If \(g_t=0\), then \(x_{t+1}=x_t\) and \(\Delta_t=0\), so
\eqref{eq:add-convex-drift-clean} is immediate. If \(g_t\ne0\), combining
\eqref{eq:add-distance-one-step-clean} and
\eqref{eq:add-function-one-step-clean} gives
\[
\begin{aligned}
    \E[V_{t+1}\mid\F_t]
    &\le
    V_t
    -
    \frac{f(x_t)-\tilde f}{2C_r}
    +
    \frac{\ell_r^{\Lmat}(f(x_t)-\tilde f)^2}
    {8C_r^2\norm{g_t}^2}
    -
    \frac{\ell_r^{\Lmat}}
    {2C_r^2\norm{g_t}^2}
    \left(
        (f(x_t)-\tilde f)\Delta_t
        -\frac14(f(x_t)-\tilde f)^2
    \right)\\
    &=
    V_t
    -
    \frac{f(x_t)-\tilde f}{2C_r}
    +
    \frac{\ell_r^{\Lmat}(f(x_t)-\tilde f)(f(x_t)-\tilde f-2\Delta_t)}
    {4C_r^2\norm{g_t}^2}.
\end{aligned}
\]
By \eqref{eq:add-h-between-delta-clean}, the last term is nonpositive, and
\(f(x_t)-\tilde f\ge\Delta_t\).
Hence \eqref{eq:add-convex-drift-clean} follows.

Therefore, define
\[
    Y_t
    :=
    V_{t\wedge\tau}
    +
    \frac1{2C_r}
    \sum_{s=0}^{(t\wedge\tau)-1}\Delta_s ,
\]
where \(t\wedge\tau:=\min\{t,\tau\}\).
We verify that \((Y_t)\) is a nonnegative supermartingale. Since \(\tau\) is a
stopping time, the exact value of \(\tau\) need not be known at time \(t\), but
whether \(\tau\le t\) or \(t<\tau\) is known from \(\F_t\). 
On \(\{\tau\le t\}\), the process is already stopped, and hence
\[
    Y_{t+1}=Y_t.
\]
On \(\{t<\tau\}\), we have
\[
    Y_t
    =
    V_t+\frac1{2C_r}\sum_{s=0}^{t-1}\Delta_s,
    \qquad
    Y_{t+1}
    =
    V_{t+1}+\frac1{2C_r}\sum_{s=0}^{t}\Delta_s .
\]
Using
\[
    \E[V_{t+1}\mid\F_t]
    \le
    V_t-\frac{\Delta_t}{2C_r}
    \qquad (t<\tau),
\]
and noting that
\[
    \sum_{s=0}^{t}\Delta_s
\]
is \(\F_t\)-measurable, we obtain
\[
\begin{aligned}
    \E[Y_{t+1}\mid\F_t]
    &=
    \mathbf 1_{\{\tau\le t\}}Y_t
    +
    \mathbf 1_{\{t<\tau\}}
    \E\!\left[
        V_{t+1}
        +
        \frac1{2C_r}\sum_{s=0}^{t}\Delta_s
        \,\middle|\,\F_t
    \right]                                                   \\
    &\le
    \mathbf 1_{\{\tau\le t\}}Y_t
    +
    \mathbf 1_{\{t<\tau\}}
    \left(
        V_t
        +
        \frac1{2C_r}\sum_{s=0}^{t-1}\Delta_s
    \right)                                                   \\
    &=Y_t.
\end{aligned}
\]
Thus \(Y_t\) is a nonnegative supermartingale.
Hence
\[
    \E[Y_T]\le Y_0
    =
    \Delta(x_0)
    +
    \frac{\ell_r^{\Lmat}}{2C_r}\norm{x_0-x^\star}^2.
\]
On \(A\), we have \(T\wedge\tau=T\). Therefore, pathwise,
\[
    \mathbf 1_A
    \sum_{t=0}^{T-1}\Delta_t
    \le
    2C_rY_T.
\]
Since \(\bar x\) is the best point in the epoch,
\[
\begin{aligned}
    \E[\mathbf 1_A\Delta(\bar x)]
    &\le
    \frac1T
    \E\left[
        \mathbf 1_A
        \sum_{t=0}^{T-1}\Delta_t
    \right]                                         
    \le
    \frac{2C_r}{T}\E[Y_T]                           
    \le
    \frac{
        2C_r\Delta(x_0)+\ell_r^{\Lmat}\norm{x_0-x^\star}^2
    }{T}.
\end{aligned}
\]
Therefore, by the definition of \(R_T^{\rm conv}\),
\[
    \E[\mathbf 1_A\Delta(\bar x)]
    \le
    R_T^{\rm conv}.
\]

\emph{Strongly convex case.}
Recall from the convex part that, on \(\{t<\tau\}\),
\[
    \E[V_{t+1}\mid\F_t]
    \le
    V_t-\frac{\Delta_t}{2C_r},
    \qquad
    V_t
    :=
    \Delta_t
    +
    \frac{\ell_r^{\Lmat}}{2C_r}
    \norm{x_t-x^\star}^2.
\]
As in the proof of \Cref{thm:strong-convex},
\[
    V_t
    \le
    \frac{2\ell_r^{\Lmat}}{\mu C_r}\Delta_t.
\]
Therefore, on \(\{t<\tau\}\),
\begin{equation}
\label{eq:add-sc-drift-clean}
    \E[V_{t+1}\mid\F_t]
    \le
    \left(
        1-\frac{\mu}{4\ell_r^{\Lmat}}
    \right)V_t
    =
    q_{\rm sc}^{\rm lb}V_t.
\end{equation}

By the same stopping-time argument as in the convex case,
\[
    Z_t
    :=
    \left(q_{\rm sc}^{\rm lb}\right)^{-(t\wedge\tau)}
    V_{t\wedge\tau}
\]
is a nonnegative supermartingale. Hence
\[
    \E[Z_T]
    \le
    Z_0
    =
    V_0.
\]
On \(A=\{\tau=T+1\}\), we have \(T\wedge\tau=T\), and therefore
\[
    \mathbf1_A V_T
    \le
    \left(
        q_{\rm sc}^{\rm lb}
    \right)^T Z_T.
\]
Since
\[
    \Delta(\bar x)
    \le
    \Delta(x_T)
    \le
    V_T,
\]
we obtain
\[
    \E[\mathbf1_A\Delta(\bar x)]
    \le
    \left(
        q_{\rm sc}^{\rm lb}
    \right)^T V_0.
\]
As in the proof of \Cref{thm:strong-convex},
\[
    V_0
    \le
    \norm{\Lmat}\norm{x_0-x^\star}^2.
\]
Consequently,
\[
    \E[\mathbf1_A\Delta(\bar x)]
    \le
    R_T^{\rm sc}.
\]

\end{proof}

\subsection{
Proof of \Cref{lem:add-adaptive-stage-tail}
}

\begin{proof}
For each epoch \(j\), let
\[
    \gamma_j:=f^\star-\tilde f_j.
\]
By the update rule of \Cref{alg:adaptive-rs-polyak},
\begin{equation}
\label{eq:add-adaptive-gamma-update}
    \gamma_{j+1}
    =
    \frac{\gamma_j-\Delta(\bar x_j)}{2}
    \le
    \frac{\gamma_j}{2},
\end{equation}
where the inequality follows from
\(\Delta(\bar x_j)\ge0\).

Fix \(t\ge\bar\gamma_N\) with \(t>0\), and define
\[
    J:=
    \min\left\{
        0\le j<N:
        \gamma_j\le t
        \text{ or }
        \Delta(\bar x_j)\ge\gamma_j
    \right\}.
\]
This index exists, since
\[
    \gamma_{N-1}
    \le
    \frac{\gamma_0}{2^{N-1}}
    =
    \bar\gamma_N
    \le t.
\]
Let \(\mathcal H_j\) denote the history before epoch \(j\).
On \(\{J\ge j\}\), we have \(\gamma_j\ge0\):
this holds for \(j=0\) by assumption, and for \(j\ge1\)
because \(\Delta(\bar x_{j-1})<\gamma_{j-1}\) implies
\[
    \gamma_j
    =\frac{\gamma_{j-1}-\Delta(\bar x_{j-1})}{2}>0.
\]
Moreover, both \(\{J\ge j\}\) and \(\gamma_j\) are
\(\mathcal H_j\)-measurable.
Since each epoch uses fresh independent sketches,
we may apply
\Cref{lem:add-adaptive-one-epoch-truncated}
conditionally on \(\mathcal H_j\), on the event
\(\{J\ge j\}\). This gives
\begin{equation}
\label{eq:add-adaptive-conditional-epoch}
\begin{aligned}
&\mathbf1_{\{J\ge j\}}
\E\left[
    \Delta(\bar x_j)
    \mathbf1_{\{\Delta(\bar x_j)\ge\gamma_j\}}
    \mid\mathcal H_j
\right]\\
&\qquad\le
R_T\mathbf1_{\{J\ge j\}}.
\end{aligned}
\end{equation}
Indeed,
\(\{\Delta(\bar x_j)\ge\gamma_j\}\)
is precisely the event \(\{\tau=T+1\}\)
in the one-epoch lemma.

Now suppose that \(\Delta(x_{\rm out})>t\).
Since \(x_{\rm out}\) has the smallest
function value among the epoch outputs,
\[
    \Delta(\bar x_j)
    \ge
    \Delta(x_{\rm out})
    >t
    \qquad (0\le j<N).
\]
In particular, \(\Delta(\bar x_J)>t\).
By the definition of \(J\), either
\(\gamma_J\le t\) or
\(\Delta(\bar x_J)\ge\gamma_J\).
Consequently, in both cases,
\[
    \Delta(\bar x_J)
    \ge
    \max\{\gamma_J,t\},
    \qquad
    \Delta(\bar x_J)\ge\gamma_J.
\]
It follows that, pathwise,
\[
\begin{aligned}
&\mathbf1_{\{\Delta(x_{\rm out})>t\}}\\
&\quad\le
\sum_{j=0}^{N-1}
\mathbf1_{\{J\ge j\}}
\frac{
    \Delta(\bar x_j)
    \mathbf1_{\{\Delta(\bar x_j)\ge\gamma_j\}}
}{
    \max\{\gamma_j,t\}
}.
\end{aligned}
\]
Indeed, on
\(\{\Delta(x_{\rm out})>t\}\),
the summand corresponding to \(j=J\)
is at least one.

Taking expectations, using
\eqref{eq:add-adaptive-conditional-epoch},
and noting that \(\{J\ge j\}\),
\(\gamma_j\), and
\(\max\{\gamma_j,t\}\) are
\(\mathcal H_j\)-measurable, we obtain
\[
\begin{aligned}
&\mathbb P(\Delta(x_{\rm out})>t)\\
&\quad\le
\E\left[
\sum_{j=0}^{N-1}
\mathbf1_{\{J\ge j\}}
\frac{
    \Delta(\bar x_j)
    \mathbf1_{\{\Delta(\bar x_j)\ge\gamma_j\}}
}{
    \max\{\gamma_j,t\}
}
\right]\\
&\quad\le
R_T
\E\left[
    \sum_{j=0}^{N-1}
    \frac{\mathbf1_{\{J\ge j\}}}
    {\max\{\gamma_j,t\}}
\right].
\end{aligned}
\]

It remains to bound the sum. Since \(J<N\),
\[
    \sum_{j=0}^{N-1}
    \frac{\mathbf1_{\{J\ge j\}}}
    {\max\{\gamma_j,t\}}
    =
    \sum_{j=0}^{J}
    \frac1{\max\{\gamma_j,t\}}.
\]
By the definition of \(J\), \(\gamma_j>t\) for all \(j<J\).
Thus, only the term \(j=J\) can satisfy \(\gamma_j\le t\),
contributing at most \(1/t\).
For the remaining terms, let \(\iota=J\) if \(\gamma_J>t\),
and \(\iota=J-1\) otherwise.
If \(\iota\ge0\), the indices satisfying \(\gamma_j>t\)
are exactly \(j=0,\ldots,\iota\).
By \eqref{eq:add-adaptive-gamma-update},
\[
    \gamma_i
    \ge
    2^{\iota-i}\gamma_\iota
    \qquad (0\le i\le \iota).
\]
Therefore,
\[
\begin{aligned}
\sum_{\substack{0\le j\le J\\\gamma_j>t}}
    \frac1{\gamma_j}
&=
    \sum_{i=0}^{\iota}\frac1{\gamma_i}\\
&\le
    \frac1{\gamma_\iota}
    \sum_{i=0}^{\iota}2^{-(\iota-i)}\\
&<
    \frac2t.
\end{aligned}
\]
If \(\iota=-1\), the sum is zero.
Combining the two contributions gives
\[
    \sum_{j=0}^{N-1}
    \frac{\mathbf1_{\{J\ge j\}}}
    {\max\{\gamma_j,t\}}
    \le
    \frac3t.
\]

Consequently,
\[
    \mathbb P(\Delta(x_{\rm out})>t)
    \le
    \frac{3R_T}{t}.
\]
Together with the trivial upper bound of one,
this proves \eqref{eq:add-adaptive-stage-tail}.
\end{proof}

\subsection{Auxiliary expectation bound for the parameter-free epoch schedule}

\begin{lemma}[Auxiliary expectation bound]
\label{thm:add-adaptive-exp}
Let \(N,T_1,T_2\ge1\) and \(\tilde f_0\le f^\star\).
Run \Cref{alg:adaptive-rs-polyak} independently with
epoch lengths \(T_1\) and \(T_2\), starting from
\((x_0,\tilde f_0)\) in each execution, and denote
the outputs by \(x_{\rm out}^{(1)}\) and
\(x_{\rm out}^{(2)}\), respectively.
Let \(R_{T_i}\) denote \(R_{T_i}^{\rm conv}\) or
\(R_{T_i}^{\rm sc}\) under the corresponding assumptions of
\Cref{lem:add-adaptive-one-epoch-truncated}, and set
\[
    R_{\min}:=\min\{R_{T_1},R_{T_2}\},
    \qquad
    R_{\max}:=\max\{R_{T_1},R_{T_2}\}.
\]
If \(R_{\min}>0\), then
\begin{equation}
\label{eq:add-adaptive-exp}
    \E\left[
        \min_{i=1,2}\Delta(x_{\rm out}^{(i)})
    \right]
    \le
    \bar\gamma_N+
    3R_{\min}
    \left(
        2+\log\frac{R_{\max}}{R_{\min}}
    \right).
\end{equation}
If \(R_{\min}=0\), the bound holds with the last term
interpreted as zero.
\end{lemma}

\begin{proof}[Proof of \Cref{thm:add-adaptive-exp}]

We first suppose that \(R_{\min}>0\), and set
\[
    a:=3R_{\max},
    \qquad
    b:=3R_{\min},
    \qquad a\ge b>0.
\]
Since the executions are independent,
\Cref{lem:add-adaptive-stage-tail} gives,
for every \(t\ge\bar\gamma_N\) with \(t>0\),
\[
\begin{aligned}
    \mathbb P\left(\min_{i=1,2}\Delta(x_{\rm out}^{(i)})>t\right)
    &=
    \mathbb P\left(\Delta(x_{\rm out}^{(1)})>t\right)
    \mathbb P\left(\Delta(x_{\rm out}^{(2)})>t\right)\\
    &\le
    \min\left\{1,\frac at\right\}
    \min\left\{1,\frac bt\right\}.
\end{aligned}
\]
Since \(\min_{i=1,2}\Delta(x_{\rm out}^{(i)})\ge0\),
the integrated tail formula yields
\begin{align}
    \E\left[\min_{i=1,2}\Delta(x_{\rm out}^{(i)})\right]
    &=
    \int_0^\infty
    \mathbb P\left(\min_{i=1,2}\Delta(x_{\rm out}^{(i)})>t\right)\,dt
    \notag\\
    &\le
    \bar\gamma_N+
    \int_0^\infty
    \min\left\{1,\frac at\right\}
    \min\left\{1,\frac bt\right\}\,dt
    \label{eq:add-adaptive-exp-tail-integral}\\
    &=
    \bar\gamma_N+
    \int_0^b1\,dt
    +
    \int_b^a\frac bt\,dt
    +
    \int_a^\infty\frac{ab}{t^2}\,dt
    \notag\\
    &=
    \bar\gamma_N+b+b\log\frac ab+b
    \notag\\
    &=
    \bar\gamma_N+
    3R_{\min}
    \left(
        2+\log\frac{R_{\max}}{R_{\min}}
    \right).
    \notag
\end{align}
The inequality follows by bounding the integral
over \([0,\bar\gamma_N)\) by \(\bar\gamma_N\)
and extending the tail-bound integral to \([0,\infty)\).

If \(R_{\min}=0\), the integral inequality in
\eqref{eq:add-adaptive-exp-tail-integral}
also holds. Setting \(b=0\) yields the claim.
\end{proof}

\subsection{Proof of \Cref{cor:add-adaptive-oracle}}

\begin{proof}
If \(G_0\le\varepsilon\), then
\[
    \Delta(x_0)
    \le
    f(x_0)-\tilde f_0
    =
    G_0
    \le
    \varepsilon,
\]
so no oracle call is needed. Suppose \(G_0>\varepsilon\). The stated
choice of \(N\) gives
\begin{equation}
\label{eq:add-parameter-free-N}
    \frac{f^\star-\tilde f_0}{2^{N-1}}
    \le
    \frac{G_0}{2^{N-1}}
    \le
    \frac{\varepsilon}{2},
    \qquad
    N
    =
    \mathcal{O}\left(
        \log\frac{1}{\varepsilon}
    \right).
\end{equation}

If \(\Delta(x_0)=0\), all iterates remain at \(x_0\),
and the claim is immediate. Thus assume \(\Delta(x_0)>0\).
Fix one of the two regimes and define, for \(T\ge2\),
\[
    H_T
    :=
    \begin{cases}
    \displaystyle
    3(2+\log2)R_T^{\rm conv},
    & \text{convex case},\\[0.8em]
    \displaystyle
    3R_T^{\rm sc}
    \left(
        2+\frac T2\log\frac1{q_{\rm sc}^{\rm lb}}
    \right),
    & \text{strongly convex case}.
    \end{cases}
\]
The quantity \(H_T\) is nonincreasing in \(T\).
This is immediate in the convex case. In the strongly
convex case, writing
\(s=T\log(1/q_{\rm sc}^{\rm lb})\), it follows
from
\[
    \frac{d}{ds}
    \left[e^{-s}\left(2+\frac s2\right)\right]
    =
    -e^{-s}\left(\frac32+\frac s2\right)<0.
\]
Define
\[
    T_\varepsilon
    :=
    \min\left\{
        T\ge2:
        H_T\le\frac{\varepsilon}{2}
    \right\},
    \qquad
    m_\varepsilon
    :=
    \left\lceil\log_2T_\varepsilon\right\rceil.
\]
Let \(x_{\rm best}^{(m_\varepsilon)}\) denote the point
retained by the schedule after stage \(m_\varepsilon\).
Since \(T_{m_\varepsilon}\ge T_\varepsilon\)
and \(H_T\) is nonincreasing,
\Cref{thm:add-adaptive-exp} with
\(T_1=T_{m_\varepsilon-1}\) and
\(T_2=T_{m_\varepsilon}\), together with
\eqref{eq:add-parameter-free-N}, gives
\[
\begin{aligned}
    \E[\Delta(x_{\rm best}^{(m_\varepsilon)})]
    &\le
    \bar\gamma_N+H_{T_{m_\varepsilon}}\\
    &\le
    \frac{\varepsilon}{2}
    +
    \frac{\varepsilon}{2}\\
    &=\varepsilon.
\end{aligned}
\]
Moreover,
\[
    \sum_{m=0}^{m_\varepsilon}T_m
    =
    2^{m_\varepsilon+1}-1
    <
    4T_\varepsilon.
\]
Stage \(m\) uses \(NT_m\) randomized-subspace
iterations, each costing \(r\) oracle calls.
Hence the total number of oracle calls up to stage
\(m_\varepsilon\) is less than
\begin{equation}
\label{eq:add-adaptive-oracle-count}
    4NrT_\varepsilon.
\end{equation}

Using the same estimates as in the proofs of
\Cref{cor:convex-oracle,cor:sc-oracle}, we have
\[
    R_T^{\rm conv}
    \le
    \frac{
        6\nu_r^{\Lmat}\norm{\Lmat}D_{\rm lev}
    }{T},
\]
and
\[
    R_T^{\rm sc}
    \le
    \norm{\Lmat}\norm{x_0-x^\star}^2
    \exp\left(
        -\frac{T}{12\nu_r^{\Lmat}\kappa}
    \right).
\]
Consequently, in the convex case,
\[
    H_T
    \le
    \frac{
        18(2+\log2)
        \nu_r^{\Lmat}\norm{\Lmat}D_{\rm lev}
    }{T}.
\]

In the strongly convex case, 
since
\(2+u/2\le2e^{u/4}\) for all \(u\in\mathbb R\),
substituting \(u=s\) yields
\[
\begin{aligned}
    H_T
    &=
    3\norm{\Lmat}\norm{x_0-x^\star}^2e^{-s}\left(2+\frac s2\right)\\
    &\le
    6\norm{\Lmat}\norm{x_0-x^\star}^2e^{-3s/4}.
\end{aligned}
\]
Furthermore,
\[
    \log\frac{1}{q_{\rm sc}^{\rm lb}}
    \ge
    \frac{\mu}{4\ell_r^{\Lmat}}
    \ge
    \frac1{12\nu_r^{\Lmat}\kappa},
\]
where the first inequality follows from
\(-\log(1-z)\ge z\), and the second from
\Cref{lem:polyak-rsgd-factor-comparison}.
Therefore,
\[
    H_T
    \le
    6\norm{\Lmat}\norm{x_0-x^\star}^2
    \exp\left(
        -\frac{T}{16\nu_r^{\Lmat}\kappa}
    \right).
\]

Hence, in the convex and strongly convex cases, respectively,
\[
    T_\varepsilon
    =
    \mathcal{O}\left(
        \frac{
            \nu_r^{\Lmat}\norm{\Lmat}D_{\rm lev}
        }{\varepsilon}
    \right),
\]
and
\[
    T_\varepsilon
    =
    \mathcal{O}\left(
        \nu_r^{\Lmat}\kappa
        \log
        \frac{1
        }{\varepsilon}
    \right).
\]
Combining these estimates with
\eqref{eq:add-parameter-free-N} and
\eqref{eq:add-adaptive-oracle-count}
proves all claims.
\end{proof}

\subsection{Proof of
\Cref{cor:add-adaptive-hp}}

\begin{proof}
Set
\[
    \bar\gamma_N:=
    \frac{f^\star-\tilde f_0}{2^{N-1}}.
\]
If \(R_T=0\), \Cref{lem:add-adaptive-stage-tail}
implies that
\(\Delta(x_{\rm out})\le\bar\gamma_N\) almost surely,
and the claim is immediate.

Suppose \(R_T>0\), and set
\[
    s:=\bar\gamma_N+\frac{3R_T}{\delta}.
\]
Then \(s\ge\bar\gamma_N\) and \(s>0\).
By \Cref{lem:add-adaptive-stage-tail},
\[
\begin{aligned}
    \mathbb P(\Delta(x_{\rm out})>s)
    &\le
    \min\left\{1,\frac{3R_T}{s}\right\}\\
    &\le
    \delta.
\end{aligned}
\]
This proves the claim.
\end{proof}

\section{Proofs of the results on sketch dimension and distribution}
\label{app:sketch-comparison}

\subsection{Proof of \Cref{prop:ls-sketch-optimal-r}}

\begin{proof}
For every positive semidefinite matrix \(B\), the smallest scalar \(c\)
satisfying
\[
    B\preceq cI_d
\]
is \(c=\norm{B}\). Therefore, the smallest admissible constant is
\[
    \nu_r^{\Lmat}
    =
    \frac{
        \norm{\E[PP^\top\Lmat PP^\top]}
    }{
        \norm{\Lmat}
    }.
\]

Using the exact moment identities in
\citep{flynn2024,omiya2026rsnag}, we obtain
\begin{equation}
\label{eq:sketch-constants}
\begin{aligned}
    \nu_{r,\mathrm H}^{\Lmat}
    &=
    \frac dr
    \left[
        1-
        \frac{(d-r)(d-\rho)}
        {(d+2)(d-1)}
    \right],
    \\
    \nu_{r,\mathrm C}^{\Lmat}
    &=
    \frac{d}{r(d-1)\norm{\Lmat}}
    \norm{
        (r-1)\Lmat+(d-r)\diag(\Lmat)
    },
    \\
    \nu_{r,\mathrm G}^{\Lmat}
    &=
    \frac{r+1+\rho}{r}
\end{aligned}
\end{equation}
for the Haar, coordinate, and Gaussian sketches, respectively.

For the Haar sketch,
\[
    r\nu_{r,\mathrm H}^{\Lmat}
    =
    d
    \left[
        1-
        \frac{(d-r)(d-\rho)}
        {(d+2)(d-1)}
    \right].
\]
Since \(d-\rho\ge0\), this expression is nondecreasing in \(r\). Hence
the minimum is attained at \(r=1\), with value
\[
    \nu_{1,\mathrm H}^{\Lmat}
    =
    \frac{d(\rho+2)}{d+2}.
\]

For the coordinate sketch, for every \(i\),
\[
    e_i^\top
    \left[
        (r-1)\Lmat+(d-r)\diag(\Lmat)
    \right]
    e_i
    =
    (d-1)\Lmat_{ii}.
\]
Thus
\[
    \norm{
        (r-1)\Lmat+(d-r)\diag(\Lmat)
    }
    \ge
    (d-1)\norm{\diag(\Lmat)},
\]
and hence
\[
    r\nu_{r,\mathrm C}^{\Lmat}
    \ge
    \frac{d\norm{\diag(\Lmat)}}{\norm{\Lmat}}.
\]
Equality holds at \(r=1\), so the minimum is attained at \(r=1\), with
value
\[
    \nu_{1,\mathrm C}^{\Lmat}
    =
    \frac{d\norm{\diag(\Lmat)}}{\norm{\Lmat}}.
\]

For the Gaussian sketch,
\[
    r\nu_{r,\mathrm G}^{\Lmat}
    =
    r+1+\rho,
\]
which is increasing in \(r\). Hence the minimum is attained at \(r=1\),
with value
\[
    \nu_{1,\mathrm G}^{\Lmat}
    =
    \rho+2.
\]
\end{proof}

\subsection{Proof of \Cref{prop:ls-optimized-sketch-comparison}}

\begin{proof}
By \Cref{prop:ls-sketch-optimal-r},
\[
    \nu_{1,\mathrm H}^{\Lmat}
    =
    \frac{d(\rho+2)}{d+2},
    \qquad
    \nu_{1,\mathrm G}^{\Lmat}
    =
    \rho+2.
\]
Therefore,
\[
    \nu_{1,\mathrm G}^{\Lmat}
    =
    \left(1+\frac2d\right)
    \nu_{1,\mathrm H}^{\Lmat},
\]
which proves \eqref{eq:ls-haar-gaussian-comparison}.

Since \(\Lmat\succeq0\),
\[
    \norm{\diag(\Lmat)}
    \ge
    \frac{\tr(\Lmat)}d
    =
    \frac{\rho}{d}\norm{\Lmat}.
\]
Therefore,
\[
\begin{aligned}
    \frac{
        \nu_{1,\mathrm H}^{\Lmat}
    }{
        \nu_{1,\mathrm C}^{\Lmat}
    }
    \le
    \frac{d(\rho+2)}{\rho(d+2)}
    \le
    \frac{3d}{d+2}
    <
    3,
\end{aligned}
\]
where the second inequality follows from \(\rho\ge1\). This proves
\eqref{eq:ls-haar-coordinate-comparison}.

Finally, if
\[
    \Lmat=e_1e_1^\top,
\]
then
\[
    \rho=1,
    \qquad
    \norm{\diag(\Lmat)}=\norm{\Lmat}=1.
\]
Hence
\[
    \nu_{1,\mathrm H}^{\Lmat}
    =
    \frac{3d}{d+2}
    =
    \frac{3}{d+2}
    \nu_{1,\mathrm C}^{\Lmat},
\]
which proves \eqref{eq:ls-haar-coordinate-separation}.
\end{proof}

\subsection{Proof of \Cref{prop:polyak-sketch-optimal-r}}

\begin{proof}
As shown in the proof of \Cref{prop:ls-sketch-optimal-r},
\(r\nu_{r,\mathrm H}^{\Lmat}\) is nondecreasing in \(r\), while
\(
    r\nu_{r,\mathrm G}^{\Lmat}
\)
is increasing in \(r\). Therefore, over the admissible range
\(3\le r\le d\), the minimum is attained at \(r=3\) for both sketches.
This proves \eqref{eq:polyak-r3-optimal}.

For the Haar sketch,
\[
    \frac{3\nu_{3,\mathrm H}^{\Lmat}}
         {\nu_{1,\mathrm H}^{\Lmat}}
    =
    1+
    \frac{2(d-\rho)}
         {(d-1)(\rho+2)}.
\]
Since \(1\le\rho\le d\),
\[
    0
    \le
    \frac{2(d-\rho)}
         {(d-1)(\rho+2)}
    \le
    \frac23,
\]
and hence
\[
    \nu_{1,\mathrm H}^{\Lmat}
    \le
    3\nu_{3,\mathrm H}^{\Lmat}
    \le
    \frac53\nu_{1,\mathrm H}^{\Lmat}.
\]

For the Gaussian sketch,
\[
    \frac{3\nu_{3,\mathrm G}^{\Lmat}}
         {\nu_{1,\mathrm G}^{\Lmat}}
    =
    1+\frac{2}{\rho+2},
\]
so \(\rho\ge1\) yields the same bounds. This proves
\eqref{eq:polyak-r3-vs-r1}.

Finally,
\[
    3\nu_{3,\mathrm G}^{\Lmat}
    -
    3\nu_{3,\mathrm H}^{\Lmat}
    =
    \frac{
        2\bigl((2d-1)\rho+3d-4\bigr)
    }{
        (d-1)(d+2)
    }
    \ge0,
\]
while
\[
    \left(1+\frac4d\right)
    3\nu_{3,\mathrm H}^{\Lmat}
    -
    3\nu_{3,\mathrm G}^{\Lmat}
    =
    \frac{10(d-\rho)}
         {(d+2)(d-1)}
    \ge0.
\]
Thus \eqref{eq:polyak-r3-haar-gaussian} follows.
\end{proof}

\section{Parameter-known fixed step with rejection}
\label{sec:fixed-step-rejection-convex}

Finally, we give a parameter-known benchmark. Set
\[
    \eta
    :=
    \frac{1}{2\nu_r^{\Lmat}\norm{\Lmat}}.
\]
At iteration \(k\), define
\[
    y_k:=x_k-\eta M_kg_k.
\]
We accept \(y_k\) if
\[
    f(y_k)
    \le
    f(x_k)-\frac{\eta}{2}g_k^\top M_kg_k,
\]
and otherwise set \(x_{k+1}:=x_k\).

In the convex fixed-step RS--GD analysis of \citet{omiya2026rsnag},
\(\omega\) satisfies \(\E[(PP^\top)^2]\preceq\omega I_d\) and
\(r\omega\ge d\), so the resulting oracle factor \(r\omega\)
cannot improve on the full-gradient factor \(d\).
In contrast, the rejection rule ensures nonincreasing objective
values and keeps the iterates in the initial sublevel set,
while retaining the potentially smaller oracle factor
\(r\nu_r^{\Lmat}\).
\begin{theorem}[Fixed-step rejection RS--GD under convexity]
\label{thm:fixed-reject-convex}
Suppose
\Cref{ass:smooth,ass:convex,ass:bounded-initial-sublevel}
hold, \(P_k\) are independent copies of \(P\), and
\Cref{ass:ls-sketch-moments} holds. Then, for every \(N\ge1\),
\[
    \E[\Delta_N]
    \le
    \frac{
        8\nu_r^{\Lmat}\norm{\Lmat}D_{\rm lev}
    }{N}.
\]
Consequently,
\[
    Q_\varepsilon
    =
    \mathcal{O}\left(
        r\,
        \frac{
            \nu_r^{\Lmat}\norm{\Lmat}D_{\rm lev}
        }{\varepsilon}
    \right).
\]
\end{theorem}

\begin{proof}
The rejection rule gives \(f(x_{k+1})\le f(x_k)\) pathwise, and hence
\[
    \operatorname{dist}(x_k,X^\star)^2\le D_{\rm lev}.
\]

Define the good-sketch event
\[
    \mathcal G_k
    :=
    \left\{
        g_k^\top M_k\Lmat M_kg_k
        \le
        \frac{g_k^\top M_kg_k}{\eta}
    \right\}.
\]
On \(\mathcal G_k\), matrix smoothness gives
\[
\begin{aligned}
    f(y_k)
    &=
    f(x_k-\eta M_kg_k) 
    \le
    f(x_k)
    -\eta g_k^\top M_kg_k
    +\frac{\eta^2}{2}
        g_k^\top M_k\Lmat M_kg_k 
    \le
    f(x_k)
    -\frac{\eta}{2}g_k^\top M_kg_k.
\end{aligned}
\]
Together with the pathwise monotonicity of the rejection update, this yields
\[
    \E[\Delta_{k+1}\mid\F_k]
    \le
    \Delta_k
    -
    \frac{\eta}{2}
    \E\!\left[
        g_k^\top M_kg_k\,
        \mathbf 1_{\mathcal G_k}
        \mid\F_k
    \right].
\]
\Cref{ass:ls-sketch-moments} gives
\[
    \E[M_k\mid\F_k]=I_d,
    \qquad
    \E[M_k\Lmat M_k\mid\F_k]
    \preceq
    \nu_r^{\Lmat}\norm{\Lmat}I_d.
\]
Moreover, on \(\mathcal G_k^c\),
\[
    g_k^\top M_kg_k
    <
    \eta\,g_k^\top M_k\Lmat M_kg_k,
\]
so
\[
\begin{aligned}
    \E\!\left[
        g_k^\top M_kg_k\,
        \mathbf 1_{\mathcal G_k^c}
        \mid\F_k
    \right]
    &\le
    \eta\,
    g_k^\top
    \E[M_k\Lmat M_k\mid\F_k]
    g_k 
    \le
    \frac12\norm{g_k}^2.
\end{aligned}
\]
On the other hand,
\[
    \E[g_k^\top M_kg_k\mid\F_k]
    =
    \norm{g_k}^2.
\]
Thus,
\[
\begin{aligned}
    \E\!\left[
        g_k^\top M_kg_k\,
        \mathbf 1_{\mathcal G_k}
        \mid\F_k
    \right]
    &=
    \E[g_k^\top M_kg_k\mid\F_k]
    -
    \E\!\left[
        g_k^\top M_kg_k\,
        \mathbf 1_{\mathcal G_k^c}
        \mid\F_k
    \right] 
    \ge
    \frac12\norm{g_k}^2.
\end{aligned}
\]
Substituting this bound and
\(
\eta=1/(2\nu_r^{\Lmat}\norm{\Lmat})
\)
yields
\[
    \E[\Delta_{k+1}\mid\F_k]
    \le
    \Delta_k
    -
    \frac{
        \norm{g_k}^2
    }{
        8\nu_r^{\Lmat}\norm{\Lmat}
    }.
\]

The remainder follows as in the proof of
\Cref{thm:exact-ls-convex}. 
\end{proof}

\end{document}